\documentclass[11pt,reqno]{amsart}

\usepackage[T1]{fontenc}
\usepackage{times,amssymb,mathtools,microtype,enumitem,tikz,esint}
\usetikzlibrary{arrows.meta}
\usepackage{mathrsfs,booktabs}
\usepackage[margin=1in]{geometry}
\usepackage[colorlinks,allcolors=blue,hypertexnames=false]{hyperref}
\usepackage[figure]{hypcap}
\hypersetup{bookmarksdepth=3,
  pdftitle={Finite-time blowup for three-dimensional ideal magnetohydrodynamics with toroidal magnetic data},
  pdfauthor={Mimi Dai and Xiaotong (Dawson) Yang},
  pdfsubject={Incompressible ideal magnetohydrodynamics in three dimensions},
  pdfkeywords={Ideal MHD, finite-time blowup, toroidal magnetic fields, current density}}

\DeclareMicrotypeSet[expansion]{roman}{encoding=T1}
\UseMicrotypeSet[expansion]{roman}
\DeclareMathSizes{9.4}{9.4}{7}{5}
\numberwithin{equation}{section}
\newtheorem{theorem}{Theorem}[section]
\newtheorem{lemma}[theorem]{Lemma}
\newtheorem{corollary}[theorem]{Corollary}
\newtheorem{proposition}[theorem]{Proposition}
\theoremstyle{remark}
\newtheorem{remark}[theorem]{Remark}

\newcommand{\R}{\mathbb{R}}
\newcommand{\T}{\mathbb{T}}
\newcommand{\PP}{\mathbb{P}}
\newcommand{\dt}{D_t}
\newcommand{\id}{\mathrm{id}}
\newcommand{\LL}{\mathscr L}
\newcommand{\dd}{\,\mathrm d}
\newcommand{\av}[1]{\langle #1\rangle}
\newcommand{\poly}{\mathcal P}
\newcommand{\arx}[1]{\href{https://arxiv.org/abs/#1}{arXiv:#1}}
\DeclareMathOperator{\sym}{sym}
\DeclareMathOperator{\Div}{div}
\DeclareMathOperator{\curl}{curl}
\DeclareMathOperator{\cof}{cof}
\DeclareMathOperator{\dist}{dist}
\DeclareMathOperator{\tr}{tr}
\setlist[enumerate]{label=\textup{(\roman*)},leftmargin=2em}
\allowdisplaybreaks
\title[Finite-time blowup for ideal MHD]{Finite-time blowup for 3D ideal magnetohydrodynamics system}
\author[Mimi Dai]{Mimi Dai}
\address{Department of Mathematics, Statistics and Computer Science,
University of Illinois Chicago, Chicago, IL 60607, USA}
\email{mdai@uic.edu}
\author[Xiaotong (Dawson) Yang]{Xiaotong (Dawson) Yang}
\address{Department of Mathematics, Statistics and Computer Science,
University of Illinois Chicago, Chicago, IL 60607, USA}
\email{xyang212@uic.edu}

\thanks{The authors acknowledge support from NSF grant DMS--2308208. M. Dai also acknowledges support from the Simons Foundation.}
\date{}

\begin{document}
\begin{abstract}
We construct a finite-time blowup solution for incompressible axisymmetric
ideal MHD in $\R^3$. The fluid velocity starts from zero with a smooth
toroidal magnetic field compactly supported away from the axis.
As $t\to T<\infty$ and $x$ approaches the limiting material
circle, the axial current tends to $+\infty$. Both velocity $u(t)$ and magnetic field $B(t)$
remain in $H^1\cap C^\alpha$ for $0<\alpha<1$ up to time $T$.
\end{abstract}
\maketitle

\section{Introduction}\label{sec:intro}

Consider ideal incompressible magnetohydrodynamics (MHD) system on $\R^3$,
\begin{equation}\label{eq:mhd}\tag{MHD}
 \begin{cases}
 \partial_t u+u\cdot\nabla u+\nabla P=B\cdot\nabla B,\\
 \partial_t B+u\cdot\nabla B=B\cdot\nabla u,\\
 \Div u=0
 \end{cases}
\end{equation}
where $u,B,P$ denote velocity, magnetic field and total pressure. Denote the vorticity $\omega=\curl u$ and current density $\mathbf j=\curl B$.
We seek axisymmetric solutions in the form
\[
 u=u^r e_r+u^z e_z,\qquad B=B^\theta e_\theta=rf e_\theta,\qquad
 x_h=(x_1,x_2,0),\quad r=|x_h|,\quad z=x_3 
\]
with $e_r=(\cos \theta, \sin\theta, 0)$, $e_\theta=(-\sin \theta, \cos\theta, 0)$ and $e_z=(0,0,1)$. The corresponding vorticity and current density are 
\[\omega=(\partial_zu^r-\partial_r u^z)e_\theta, \qquad \mathbf j=-r\partial_z fe_r+(2f+r\partial_r f)e_z.\] 
In particular, we have 
\[
\omega\cdot\mathbf j=0,\qquad u\cdot B=0.
\]
Denoting the material derivative by $\dt=\partial_t+u\cdot\nabla$, we obtain the reduced MHD system for $r>0$
\begin{equation}\label{eq:axisym}
 \begin{aligned}
  &\dt u^r+\partial_r P=-rf^2,\qquad &&\dt u^z+\partial_z P=0,\\
  &\dt f=0, &&\frac1r\partial_r(ru^r)+\partial_z u^z=0 .
 \end{aligned}
\end{equation}

\subsection{Main result}

When $B\equiv0$, \eqref{eq:mhd} reduces to the incompressible Euler equations.
For finite-time blowup from smooth initial data, see the recent Euler
constructions in $\R^3$~\cite{OpenAI,SWZ}, on $\T^3$~\cite{ABC} and in
cylindrical domains~\cite{CH1,CH2,BCH}. In view of these results, we ask a dramatic question:
can the current blow up in finite time if $u(0)=0$ for the MHD system?
Dai, Qing and Schonbek~\cite[Theorem~5.1]{DQS} proved norm inflation of the
velocity for zero initial velocity data in viscous resistive MHD. It indicates that magnetic field can drive the dynamics even if the fluid component starts at rest. Inspired by this feature, we construct a
solution of the ideal system~\eqref{eq:axisym} with $u(0)=0$ whose axial
current $j^z$ blows up on a circle away from the axis.

Vishik and Friedlander~\cite[eqs.~(9.1)--(9.2)]{VF98} use geometric optics
to study ideal MHD linearized about an equilibrium $(U,H)$. For phases
$\Phi$ with $H\cdot\nabla\Phi=0$, the leading amplitudes obey coupled
transport equations (PDEs) with velocities $U\pm H$. In our swirl-free flow with
a toroidal field, $B\cdot\nabla=f\partial_\theta$ annihilates axisymmetric
scalars. Thus the wave vector and amplitudes satisfy the
ODEs~\eqref{eq:phase-amplitude} along fluid trajectories. It is more feasible to analyze an ODE system of the leading phase-amplitude dynamics. This is the motivation that we identify the particular ansatz of velocity without swirl and magnetic field with only swirl component to work with the reduced axisymmetric system \eqref{eq:axisym}.

Let $y_*=(4,0,0)$ be a point in the Cartesian coordinates and let $x_*$ be the trajectory satisfying 
\[\dot x_*=u(t,x_*), \qquad x_*(0)=y_*.\]
We prove the following main result.
\begin{theorem}\label{thm:main}
There exists an axisymmetric scalar $f(0,\cdot)\in C_c^\infty(\R^3)$ supported away from the axis, such that 
for some $0<T<\infty$, system \eqref{eq:axisym} has a smooth
solution $(u^r,u^z,f,P)$ for $0\le t<T$, $r>0$ and $z\in\R$,
with initial velocity $u^r(0)=u^z(0)=0$ and $f(0)$. 
Then $(u,B,P)$ is smooth and solves \eqref{eq:mhd} on $[0,T)\times\R^3$, satisfying the following properties.
\begin{enumerate}
\item For every $0\le t\le T$,
\[
 \begin{split}
 u^\theta(t,r,z)&=0, r>0,\\
 \operatorname{supp} B(t,\cdot)&\subset\{x\in\R^3:3<r<5,\ |z|<1\},\\
\int_{\R^3}\bigl(|u(t,x)|^2+|B(t,x)|^2\bigr)\dd x
 &=\|B(0)\|_2^2<\infty,
 \end{split}
\]
\[
 u,B\in C([0,T];H^1(\R^3))\cap C([0,T];C^\alpha(\R^3)), \qquad 0<\alpha<1.
\]
\item The reference trajectory $x_*(t)$ converges to a point $x_\infty$ off the
axis as $t\to T$, and 
\begin{equation}\label{eq:joint}
 \lim_{\substack{t\to T\\ \dist(x,\mathcal C_*)\to0}}
 j^z(t,x)=+\infty
\end{equation}
where $\mathcal C_*$ be the circle obtained by
rotating $x_\infty$ about the $z$-axis.
\item The current density and vorticity satisfy
\[
 \int_0^T\|\mathbf j(t)\|_\infty\dd t
 =\int_0^T\|\omega(t)\|_\infty\dd t=+\infty .
\]
\end{enumerate}
\end{theorem}

We emphasize the significance of the blowup phenomenon shown in the theorem. It follows from \eqref{eq:axisym} that
\[
 \dt(\omega^\theta/r)=-\partial_z(f^2),\qquad
 \dt\nabla f=-(Du)^T\nabla f .
\]
For $B=0$, conservation of $\omega^\theta/r$ underlies global
regularity without swirl~\cite{UY,SY} for the Euler equation. However, when $B\neq 0$, the term $-\partial_z(f^2)$ can 
generate shear. We also observe from \eqref{eq:axisym} that, although $f=\frac{B^\theta}{r}$ is being transported, $j^z=2f+r\partial_r f$ can grow when the deformation $-(Du)^T$ causes growth of $\nabla f$. These are the main mechanisms of the blowup construction below.

\subsection{Relevant prior work}\label{sec:prior}
Hattori and Moffatt~\cite{HM} studied toroidal MHD eddies released
from rest, with an initial current sheet produced by jumps in $f$.
In our construction $f$ remains smooth for $t<T$.
Llewellyn Smith and Hattori~\cite{LSH} studied axisymmetric ideal MHD
with velocity swirl and a purely toroidal magnetic field.

There is a vast literature on conditional regularity and local well-posedness theory for the MHD system \eqref{eq:mhd}. Without the intention to provide a complete list, we mention the following works.  Cobb and Fanelli proved local well-posedness in
$L^2\cap B^1_{\infty,1}$~\cite{CF23} and continuation under
$\nabla^2u\in L^1_tL^\infty_x$~\cite{CF21}.
For $H^s$ data, $s\ge3$, the MHD extension~\cite{CKS}
of the Beale--Kato--Majda criterion~\cite{BKM} forces at least one
integral in Theorem~\ref{thm:main}\textup{(iii)} to diverge at blowup time.
Near a nonzero constant field, we refer the reader to \cite{BSS} for small localized
perturbations, \cite{HXY} for stability of Alfv\'en waves and~\cite{CL} for global well-posedness through weighted Sobolev estimates. In the symmetry class, the MHD system with viscosity alone~\cite{Lei} or magnetic
diffusion alone~\cite{Has} has global regularity for smooth compactly
supported data.

Regarding current growth and singularity formation, simulations show current growth in linked flux rings~\cite{KB}
and sheets~\cite{GM}, steepening at a wall~\cite{KP} and possible blowup in stretched flows of infinite energy~\cite{GO}.
For the viscous resistive MHD on $\T^d$ with $d\ge2$, Dai~\cite{DaiMHD} constructed solutions with instantaneous blowup at the critical rate prescribed at time $T_*>0$. In particular, for a time sequence $t_n\to T_*^+$,
$\|\omega(t_n)\|_\infty\sim\|\mathbf j(t_n)\|_\infty\sim(t_n-T_*)^{-1}$.
In \cite{DY} we proved blowup in a one-dimensional model by dynamical
rescaling. Chae~\cite{Cha} excluded self-similar ideal
MHD blowup under decay and integrability hypotheses.

Blowup constructions have emerged recently for several related fluid equations. 
For the Navier-Stokes equations on $\T^d$ with $d\ge2$, Cheskidov, Dai and
Palasek~\cite{CDP} constructed solutions with
instantaneous Type~I blowup along a time sequence $t_n\to T_*$.
For finite-time blowup from rest in $\R^3$, see~\cite{OpenAINS} for smooth forcing
and~\cite{LRNS} for Gevrey forcing.
Alp\"oge and Buckmaster~\cite{ABNS} propose an unforced construction
based on a backward discretely self-similar profile.

For Euler equation, Luo and Hou~\cite{LuoHou} found numerical evidence of boundary blowup
in axisymmetric flow. J.~Chen and T.~Y.~Hou~\cite{CH1,CH2}
studied boundary blowup for the Euler and Boussinesq equations.
For interior singularity formation from $C^{1,\alpha}$ data, see Elgindi and Pasqualotto~\cite{EP}.
We draw on multiscale Euler constructions in $\R^3$~\cite{OpenAI}
and on $\T^3$~\cite{ABC}. See also X.~Chen, H.~Hou and Xiang~\cite{CHX} for the blowup construction for the 
2D Boussinesq equation.
For axisymmetric Euler, two groups of Shao, Wei and Zhang~\cite{SWZ} and Bang, Cheskidov and
Hou~\cite{BCH} both construct finite-time blowup solutions recently.

In unforced two-dimensional incompressible porous media flow (IPM),
the density $\varrho$ is constant along particle paths, as is $f$
in \eqref{eq:axisym}. Dai~\cite{DaiIPM} constructed smooth initial
densities on $\T^2$ for which $\partial_2\varrho(t,0)\to+\infty$ in
finite time. See also \cite{ZhengIPM} and earlier constructions in \cite{CMIPM,ABCIPM} with
forcing. In \S\ref{sec:ipm} we compare the growth of $\nabla\varrho$ with that of $\nabla f$.
For the inviscid surface quasi-geostrophic (SQG) equation, 
Silvestre~\cite{SilSQG} reports an example on $\T^2$
with smooth initial data for which the solution blows up in finite time.

\smallskip\noindent\textbf{Organization of the paper.}
We explain the mechanism in
Sections \ref{sec:positions}--\ref{sec:mechanisms}. In Section \ref{sec:wave} we construct the principal solution that realizes the amplification
along one trajectory. In Section \ref{sec:iterative} we construct a perturbation to correct the principal approximating solution to a solution of the MHD system.  We complete the proof of Theorem \ref{thm:main} in Section \ref{sec:induct}.

\smallskip\noindent\textbf{Notations.}
We use $\|\cdot\|_p$ for the norm of $L^p(\R^3)$. Dots and primes denote differentiation
in time at fixed labels unless specified. Denote the identity
matrix and map by $I$ and $\id$. General constants denoted by $c,C>0$ may vary from line to line.

\section{Local theory and elementary identities}\label{sec:positions}

\subsection{Local solutions and the magnetic scalar}
\label{sec:local}
\begin{lemma}\label{lem:local}
For any integer $m\ge3$, there exists a unique local solution $(u,B, P)$ of \eqref{eq:mhd} with
$u,B\in C_tH^m\cap C_t^1H^{m-1}$, $\nabla P\in C_tH^{m-1}$
and constant energy starting from initial data $u_0,B_0\in H^m(\R^3)$. For two solutions $(u,B,\nabla P)$ and $(\widetilde u,\widetilde B,\widetilde P)$ on a common interval,
$E=\|\widetilde u-u\|_2^2+\|\widetilde B-B\|_2^2$ satisfies
\begin{equation}\label{eq:localcomparison}
 E'\le C\|(\nabla u,\nabla B)\|_\infty E .
\end{equation}
If the initial data are axisymmetric and satisfy \(u_0^\theta=B_0^r=B_0^z=0\), then the solution remains axisymmetric and satisfies \(u^\theta=B^r=B^z=0\).
\end{lemma}

\begin{proof}
The existence and uniqueness assertion follows from Theorem~2.1 of \cite{CFsob} by taking zero density fluctuation and
$p=r=2$, $s=m>5/2$. 
The Els\"asser fields $w_\pm=u\pm B$ satisfy
$(\partial_t+w_\mp\cdot\nabla)w_\pm=-\nabla P$.
Due to $\Div u=0$, both $\|w_{\pm}\|_2$ are conserved and hence the energy.
For $h_\pm=\widetilde w_\pm-w_\pm$, we have
\[
 \tfrac12\partial_t\|h_\pm\|_2^2
 =-\int_{\R^3} h_\pm\cdot ((h_\mp\cdot\nabla)w_\pm)\dd x 
\]
which together with $\|h_+\|_2^2+\|h_-\|_2^2=2E$ implies \eqref{eq:localcomparison}.

By uniqueness, the solution remains axisymmetric. For every
meridional reflection $Q$, it is invariant under
\[
 (u(t,x),B(t,x))\mapsto\bigl(Qu(t,Qx),-QB(t,Qx)\bigr).
\]
These symmetries imply $u^\theta=B^r=B^z=0$.
\end{proof}

Assume the symmetries of Lemma~\ref{lem:local} and
$\operatorname{supp}B(0)\Subset\{3<r<5\}$. This inclusion persists for a short time since $\dt B=(D_xu)B$.
Thus $f=B^\theta/r$, extended by zero near the axis, belongs to $C_tH^m$.

Since 
\[[u,re_\theta]=(u\cdot\nabla)(re_\theta)-(re_\theta\cdot\nabla)u=0,\] 
the induction equation of $B$ is equivalent to $\dt f=0$.
Choose a smooth cutoff $\eta(r)$ equal to one for $r\le7$ and zero for
$r\ge8$. Then $a=\eta(r)x_h=\nabla\int_0^r s\eta(s)\dd s$ and $af^2=x_hf^2$. Hence
\begin{equation}\label{eq:reduction}
 \dt u+\nabla P=-a f^2,\qquad \dt f=0,\qquad \Div u=0 .
\end{equation}
In $(z,r)$ coordinates set
\[
 D_{z,r}u=D_{z,r}(u^z,u^r),\qquad
 g=(g^z,g^r)=-r\nabla_{z,r}(f^2)=-2rf\nabla_{z,r}f .
\]
For $r>0$, it follows from \eqref{eq:axisym} that
\begin{equation}\label{eq:current}
 \dt\left(\frac{\omega^\theta}{r}\right)=-\partial_z(f^2)=\frac{g^z}{r},
 \qquad \curl(-a f^2)=g^z e_\theta,\qquad 2f(j^z-2f)=-g^r .
\end{equation}

\subsection{The projected equation and the effective pressure tensor}
Take a bi-Lipschitz flow $X$ preserving volume and azimuth with
$X-\id\in C_t^2 H^s(\R^3)$ for $s>5/2$. We allow $X(0)\ne\id$.
With $DX=D_yX$, we have
\[
 u\circ X=X_t,\qquad (\dt u)\circ X=X_{tt},\qquad  f\circ X=f^0=f(0)\circ X(0).
\]
It follows
\begin{equation}\label{eq:transportjets}
 \begin{gathered}
 DX_t=(D_xu\circ X)DX,\qquad
 \partial_t\det DX=(\Div u\circ X)\det DX,\\
 (\nabla_x f^2)\circ X=(DX)^{-T}\nabla_y(f^0)^2 .
 \end{gathered}
\end{equation}
The Leray projection $\PP$ annihilates
$(DX)^T(\nabla P\circ X)=\nabla_y(P\circ X)$.
For an exact solution, differentiating
$X_{tt}+(\nabla P)\circ X+a(X)(f^0)^2=0$ in $y$ yields
\[
DX_{tt}+\big[(D_x^2P+f^2D_xa)\circ X\big]DX=-a(X)\otimes\nabla_y(f^0)^2.
\]
We define the coefficient of $DX$ to be the effective pressure tensor
$\Pi$ in terms of $X$ and $f^0$ alone.
Thus for any trial flow with $a(X)(f^0)^2\in L^2$ we set
\begin{equation}\label{eq:defR}
 \begin{aligned}
 R_X&=\PP\big[(DX)^T\big(X_{tt}+a(X)(f^0)^2\big)\big],\\
 \Pi\circ X&=-\big(DX_{tt}+a(X)\otimes\nabla_y(f^0)^2\big)(DX)^{-1}.
 \end{aligned}
\end{equation}
Here $(Dv)_{ij}=\partial_jv_i$, $v\otimes w=vw^T$.
Both $\PP$ and its physical counterpart $\PP_x$ have symbol
$I-\xi\otimes\xi/|\xi|^2$.
In physical coordinates, we have
\begin{equation}\label{eq:pi}
 \Pi=-D_x(\dt u)-a\otimes\nabla_x(f^2)
    =-D_x(\dt u+a f^2)+f^2Da .
\end{equation}
For exact solutions $\Pi=D_x^2P+f^2\operatorname{diag}(1,1,0)$.
For any $X$, we have
\begin{equation}\label{eq:jacobiF}
 DX_{tt}+(\Pi\circ X)DX=-a(X)\otimes\nabla_y(f^0)^2 .
\end{equation}
Denote $\Pi$ at stage $i$ by $\Pi_i$. For the comparison arguments in Lemma~\ref{lem:d} and Lemma~\ref{lem:forcebound} we require
\begin{equation}\label{eq:curvature}
 DX_t(0)=0,\qquad \sym\Pi\le I 
\end{equation}
where $\sym\Pi=(\Pi+\Pi^T)/2$.
The coercivity estimate in Lemma~\ref{lem:linear} also uses only an upper bound on $\sym\Pi$.

\begin{lemma}\label{lem:pull}
For bi-Lipschitz $\Gamma:\R^3\to\R^3$ and $v\in L^2(\R^3;\R^3)$, we have
\begin{equation}\label{eq:pull}
 \begin{aligned}
 \PP\big[(D\Gamma)^T(v\circ\Gamma)\big]
 &=\PP\big[(D\Gamma)^T((\PP v)\circ\Gamma)\big],\\
 \PP\big[(D\Gamma)^T(v\circ\Gamma)\big]=0
 &\quad\Longleftrightarrow\quad \PP v=0 .
 \end{aligned}
\end{equation}
Hence $R_X=0$ is equivalent to the momentum equation of \eqref{eq:reduction} for some pressure $P$.
\end{lemma}
\begin{proof}
The pullback by $\Gamma$ maps $\nabla p$ to $\nabla(p\circ\Gamma)$.
Both $\Gamma$ and $\Gamma^{-1}$ are bounded on $L^2$, so they preserve
$\ker\PP$ by density, which implies \eqref{eq:pull}.
The last assertion follows from applying \eqref{eq:pull} to $v=\dt u+a f^2$ with $\Gamma=X$.
\end{proof}

\subsection{Coordinates and norms}
\label{sec:charts}
Set $z=y_3$, $r_y^2=y_1^2+y_2^2$, $\sigma(r_y)=r_y^2/2-8$.
Note $\dd y=\dd z\,\dd\sigma\,\dd\theta$ and the point $y_*$ has
$(z,\sigma)=(0,0)$. Denote the tubes by
\[
 \mathcal D_j=\{y:z^2+\sigma(r_y)^2<(j/32)^2\},\qquad 1\le j\le8 .
\]
For $\alpha_i\in[-\pi,\pi]$ and a fixed smooth cutoff $\chi_\Gamma$, set
\[
 \beta_i=\alpha_i\chi_\Gamma(z^2+\sigma^2),\qquad
 \chi_\Gamma(s)=
 \begin{cases}
  1,& s\le (2/32)^2,\\
  0,& s\ge (3/32)^2.
 \end{cases}
\]
The chart $\Gamma_i=X_i(0)$ and its inverse satisfy
\[
 \begin{pmatrix} z\\ \sigma\end{pmatrix}\circ\Gamma_i^{\pm1}
 =\begin{pmatrix}
  \cos\beta_i & \mp\sin\beta_i\\
  \pm\sin\beta_i & \cos\beta_i
 \end{pmatrix}
 \begin{pmatrix} z\\ \sigma\end{pmatrix},
 \qquad \theta\circ\Gamma_i^{\pm1}=\theta .
\]
Thus $\Gamma_i(y_*)=y_*$, $\det D\Gamma_i=1$ and
$\sup_i\|D^d\Gamma_i^{\pm1}\|_\infty<\infty$ for $d\ge1$.

Since $\partial_z$ annihilates radial phases, we assign a separate scale to the additional axial derivatives. For $K,H\ge1$, define the scaled anisotropic Sobolev norm
\begin{equation}\label{eq:norms}
 |v|_{d,b;p}^{K,H}
 =\sum_{l=0}^b\sum_{|\alpha|\le d}
   \frac{\|\partial_y^\alpha\partial_z^l v\|_{L^p}}{K^{|\alpha|}H^l}.
\end{equation}
We suppress fixed scales, taking $H=K$ when $b=0$. The space $C_t^j E$ is equipped with the norm
$\sum_{l=0}^j\sup_t\|\partial_t^l v(t)\|_E$.

\section{Heuristics of the construction}\label{sec:mechanisms}
We describe the main mechanisms of the blowup construction in this section.
Along the reference trajectory $f>0$, in view of \eqref{eq:current}
\[
 j^z=2f-\frac{g^r}{2f},\qquad
 \dt\left(\frac{\omega^\theta}{r}\right)=\frac{g^z}{r},
\]
we observe that a large negative $g^r$ drives the current, and a large $g^z$ (smaller compared to $g^r$)
generates the shear amplifying the next wave. We will construct oscillatory perturbations starting at $t=0$ near where $f>0$ such that the corresponding $g^r$ and $g^z$ are large.

\subsection{The principal oscillation}\label{sec:principal}
Along a background flow $X$, take $\Phi\circ X=\phi(y)$,
$k=\nabla_{z,r}\Phi\circ X$ and $k^\perp=(-k_r,k_z)$.
Let $\psi_m$ be odd $2\pi$-periodic oscillatory profile function satisfying $\psi_m'(0)=1$.
Following geometric optics approach~\cite{CC,FV91, LH, VF93}, we take the frequency parameter $M\gg1$ and a slow
cutoff $\chi(y)$. We choose the leading increments of $f^2$ and $(u^z,u^r)$ in the form
\[
 -\frac{\chi A}{M}\psi_m(M\phi),\qquad
 \frac{\chi rZ}{M}\frac{k^\perp}{|k|^2}\psi_m(M\phi)
\]
where $A$ and $Z$ are amplitude functions.
Thanks to $k^\perp\cdot k=0$, fast self-advection cancels. 
Plugging these increments in the linearized equations of \eqref{eq:reduction} and \eqref{eq:current} around the background flow and balancing the coefficients of the terms without the large parameter $M$, we obtain the leading order phase-amplitude system along $X$,
\begin{equation}\label{eq:phase-amplitude}
 \dot k=-(D_{z,r}u)^Tk,\qquad
 \dot Z=k_z A,\qquad
 \dot A=-\frac{g\cdot k^\perp}{|k|^2}Z.
\end{equation}

\begin{figure}[ht]
\centering
\colorlet{waveink}{teal!72!black}
\begin{tikzpicture}[x=1cm,y=1cm,font=\small,
    axis/.style={-{Stealth[length=4pt]},thin},
    front/.style={draw=waveink!54,line width=.49pt},
    normal/.style={-{Stealth[length=6pt,width=5pt]},line width=1.05pt,
                   preaction={draw=white,line width=2.6pt}}]
 \draw[axis] (-3.56,-.36) -- (-2.79,-.36) node[right] {$z$};
 \draw[axis] (-3.56,-.36) -- (-3.56,.41) node[above] {$r$};
 \foreach \shiftx/\gam/\anglek/\knorm in
       {0/0/0/1,4.7/{\sqrt{2}}/-90/2,9.4/2/{-90-atan(1/4)}/{sqrt(17)}}{
   \begin{scope}[shift={(\shiftx,0)}]
     \node[anchor=base] at (0,1.47) {$\gamma=\gam$};
     \begin{scope}
       \clip (-2.03,-1.22) rectangle (2.03,1.22);
       \begin{scope}[rotate=\anglek]
         \foreach \n in {-12,...,12}
           \draw[front] ({.64*\n/(\knorm)},-2.6) -- ({.64*\n/(\knorm)},2.6);
         \draw[waveink,line width=.9pt] (0,-2.6) -- (0,2.6);
         \draw[normal] (0,0) -- (1.06,0);
         \fill (0,0) circle (1.55pt);
       \end{scope}
     \end{scope}
   \end{scope}
 }
\end{tikzpicture}
\caption{Phase fronts near the reference particle. Adjacent lines differ in
phase by $2\pi$. The arrows show the leading direction of $k$.
We enlarge $\delta_i$ to show the tilt.}
\label{fig:fronts}
\end{figure}
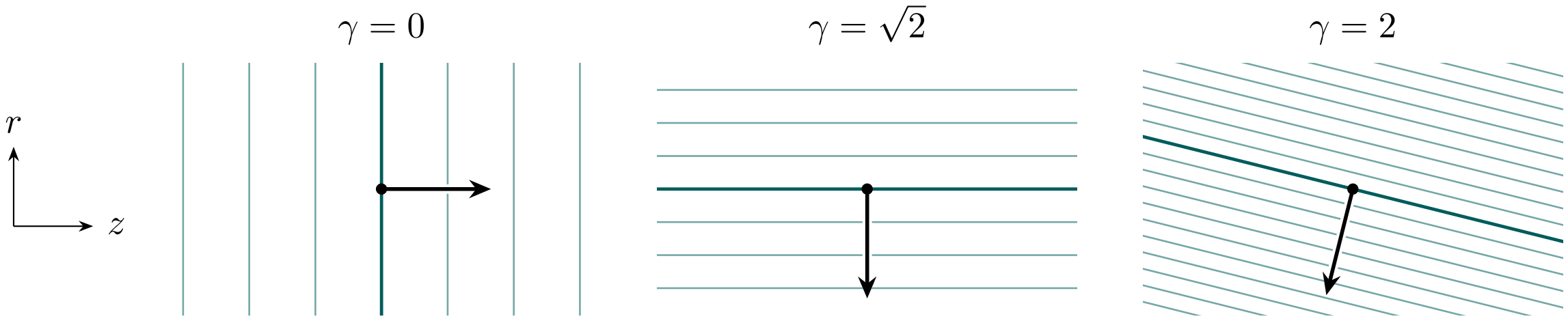

\smallskip\noindent\textbf{Amplification.}
Suppose $g(t_i)\approx-G_i(\delta_i,1)$ with $G_i\gg1$ and
$0<\delta_i\ll1$. Choosing $k(t_i)=e_z$, we obtain
\[
 \dot A=-g^r(t_i)\left(\frac{r(t)}{r(t_i)}\right)^2
         \frac{Z}{|k|^2}\approx\frac{G_i}{|k|^2}Z .
\]
If we freeze $k$ and $r$ at $t_i$, then $\ddot A\approx G_iA$,
so the frozen equation has an exponentially growing solution.
To estimate the duration of growth, we let $k$ evolve with $g$ fixed.
The axial component of $g$ generates the shear
$D_{z,r}u\approx-\delta_i(t-t_i)g^\perp\otimes g/G_i$.
Since $g^\perp\cdot k\approx G_i$, we have
$\dot k\approx\delta_i(t-t_i)g$ (Figure~\ref{fig:fronts}). Thus
\[
 (k_z,k_r)\approx\left(1-\frac{\gamma^2}{2},-\frac{\gamma^2}{2\delta_i}\right), \qquad  \gamma\approx\delta_i\sqrt{G_i}\,(t-t_i).
\]

\ifdim\dimexpr\pagegoal-\pagetotal\relax<12\baselineskip\newpage\fi

Zero initial velocity yields $Z(0)=0$. 
For $A(0)>0$, Lemmas~\ref{lem:d} and~\ref{lem:return}
imply $A>0$, $Z(t_i+G_i^{-1/2})>0$.
Set $\tau_i=t_i+(\delta_iG_i)^{-1/2}$.
On $[t_i,2\tau_i-t_i]$, $k_z\ge1/2$ and $|k|\approx1$.
Since $Z(\tau_i)>0$, comparison on $[\tau_i,2\tau_i-t_i]$
with $\dot Z=cA$, $\dot A=cG_i Z$ shows
\[
 A(2\tau_i-t_i)\ge \cosh(c/\sqrt{\delta_i}) A(\tau_i)
\]
which indicates the amplification of $A$ on the time interval $[\tau_i,2\tau_i-t_i]$.

\begin{figure}[ht]
\centering
\begin{tikzpicture}[x=4.15cm,y=11.5cm,>=stealth,font=\small]
 \draw[->] (0,0) -- (2.65,0) node[right] {$\gamma$};
 \draw[->] (0,-.025) -- (0,.218);
 \node[below left] at (0,0) {$0$};
 \draw[thin,densely dotted] ({sqrt(2)},0) -- ({sqrt(2)},{sqrt(2)*(2-sqrt(2))*exp(-sqrt(2))/4});
 \draw[thin,densely dotted] (2,0) -- (2,{exp(-1)/2});
 \draw[thick] (0,0) -- plot[domain=.13:2.4,samples=135]
      (\x,{exp(-2/\x)/\x}) node[right] {amplitude};
 \draw[thick,dashed] (0,0) -- plot[domain=.13:2.4,samples=135]
      (\x,{\x*(2-\x)*exp(-2/\x)/4}) node[right] {flux};
 \fill ({sqrt(2)},{sqrt(2)*(2-sqrt(2))*exp(-sqrt(2))/4}) circle (1.4pt);
 \fill (2,{exp(-1)/2}) circle (1.4pt);
 \fill (2,0) circle (1.4pt);
 \node[below] at ({sqrt(2)},0) {$\sqrt{2}$};
 \node[below left,inner sep=2.5pt] at (2,0) {$2$};
\end{tikzpicture}
\caption{The solid curve shows the model amplitude $A=e^{-2/\gamma}/\gamma$.
The dashed curve shows the scaled flux
$\delta_i\sqrt{G_i}Z=\gamma(2-\gamma)e^{-2/\gamma}/4$.}\label{fig:return}
\end{figure}
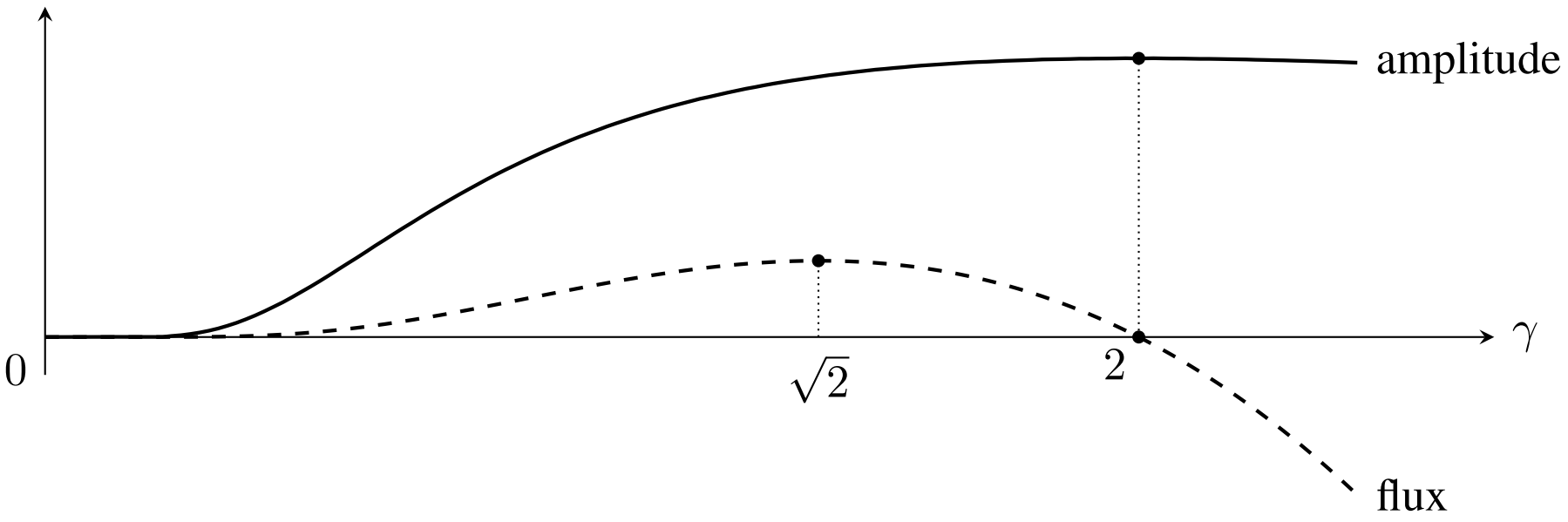

\smallskip\noindent\textbf{The return.}
At $\gamma\approx\sqrt2$, $k_z$ changes sign and $Z$ peaks.
For fixed $\gamma>0$, applying $\delta_i^2|k|^2\approx\gamma^4/4$ in
\eqref{eq:phase-amplitude}, we obtain
\[
 \delta_i\sqrt{G_i}Z=\frac{\gamma^4}{4}A',\qquad
 \left(\frac{\gamma^4}{4}A'\right)'=(1-\gamma^2/2)A ,
\]
with primes denoting $\gamma$ derivatives. The model solution
$A=e^{-2/\gamma}/\gamma$ peaks later, when $Z=0$
(Figure~\ref{fig:return}).

At the return when $\gamma\approx2$ at time $t_{i+1}$, we have $k\approx(-1,-2/\delta_i)$.
Denote
\[
 \nu_{i+1}=-k(t_{i+1})/|k(t_{i+1})|,\qquad
 \delta_{i+1}=(\nu_{i+1})_z,\qquad G_{i+1}=G_i^{11/10}.
\]
At $\phi=0$, $\chi=1$, the new shear coefficient satisfies
\[
 (rZ)(t_{i+1})=0,\qquad
 \partial_t(rZ)(t_{i+1})=(rA k_z)(t_{i+1})
                         =-\delta_{i+1}G_{i+1}.
\]
Since $\delta_{i+1}G_{i+1}\gg\delta_iG_i$, the new shear grows
faster from zero, which turns the phase direction of the next perturbation.

\subsection{Perturbations}\label{sec:perturbation}
We now explain how to realize the amplified oscillation of Subsection \ref{sec:principal} to obtain a solution of the nonlinear MHD system. The main difficulty is to produce a large magnetic gradient at the return time while keeping the initial magnetic perturbation sufficiently small in high Sobolev norms. Moreover, each perturbed solution must preserve the zero initial velocity condition. To achieve these objectives, we first construct a high-order approximate solution and then correct it to obtain an exact solution.
\[
 \underbrace{(u_i,B_i)}_{\text{exact solution}}
 \xrightarrow{\quad\text{add oscillations}\quad}
 \underbrace{(u^a,B^a)}_{\text{approximate solution}}
 \xrightarrow{\quad\text{correction}\quad}
 \underbrace{(u_{i+1},B_{i+1})}_{\text{exact solution}}.
\]

\smallskip\noindent\textbf{From $f^2$ to $f$.}
In \S\ref{sec:principal} we prescribed the leading oscillation of $f^2$,
which enters the momentum equation. To construct $B^a=rf^a e_\theta$,
we need the corresponding perturbation of $f$.
For the $i$-th stage magnetic field $B_i(t,x)=r f_i(t,x)e_\theta$,
we mollify $u_i(t)$ and $f_i(0)$ in physical coordinates to obtain
$\bar u(t)$ and $\bar f(0)$. Let $X$ be the flow of $\bar u$ with
$X(0)=\Gamma_i$. In particle labels $y$, the initial scalars and their mollifications are
\[
 f_i^0(y)=f_i(0,\Gamma_i(y)),\qquad
 \bar f_i(y)=\bar f(0,\Gamma_i(y))=\bar f(t,X(t,y)).
\]
We use $\bar f_i$ as the background for the step $i\to i+1$ and seek
\[
 f^a(t,X(t,y))\approx \bar f_i(y)+\rho(t,y,M\phi(y)),\qquad
 \rho(t,y,\zeta)=\sum_{j=1}^J M^{-j}\rho_j(t,y,\zeta).
\]
Matching the coefficient of $M^{-1}$ in $(\bar f_i+\rho)^2$ requires
$2\bar f_i\rho_1=-\chi A\psi_m(\zeta)$. Since $\bar f_i>0$ on
$\operatorname{supp}\chi$, we set $\rho_1=-\chi A\psi_m(\zeta)/(2\bar f_i)$
there and extend it by zero.

\smallskip\noindent\textbf{The mean generated by the wave.}
At fixed $(t,y)$, let $\av{\cdot}$ denote the average over one period
in $\zeta$. Since $\psi_m$ is odd, $\av{\rho_1}=0$, whereas
$\av{\rho_1^2}>0$ wherever $\chi A\ne0$.
The coefficient of $M^{-2}$ in the average of $(\bar f_i+\rho)^2$ is
\[
 \av{2\bar f_i\rho_2+\rho_1^2}=2\bar f_i\av{\rho_2}+\av{\rho_1^2}.
\]
The term $\av{\rho_1^2}$ contributes to the forcing of the mean
perturbation $W_2$. We impose $W_2'(0)=0$ so that the mean velocity
perturbation vanishes initially. The initial scalar correction depends
on $W_2$ through $\av{\rho_2}(0)=-\nabla_y \bar f_i\cdot W_2(0)$.

The step ends at $t_{i+1}+L_{i+1}$, after the new shear has begun
to grow. If we imposed $W_2(t_{i+1}+L_{i+1})=0$, the strong forcing
near the return could make $W_2(0)$ large. To keep the initial magnetic
perturbation small, we let the forcing determine the terminal displacement
as in Lemma~\ref{lem:mean}.

\smallskip\noindent\textbf{Higher-order corrections.}
At each order $M^{-j}$, $j\ge2$, we first solve for the mean.
Averaging eliminates the $\zeta$-derivatives, and only lower-order
profiles enter the forcing of the mean equation. For the oscillatory
part we then solve a forced version of the amplitude equations
in \eqref{eq:phase-amplitude} with zero initial data.
We use stream functions so that the truncated velocity remains
divergence-free after we set $\zeta=M\phi(y)$.

\smallskip\noindent\textbf{Correction of the trial flow to an exact solution.}
Let $\Psi$ be the flow generated by the velocity perturbation in
label coordinates, with $\Psi(0)=\id$. The trial flow $X^a=X\circ\Psi$
preserves volume. We define $f^a$ by transporting the perturbed
initial scalar exactly along $X^a$,
\[
 f^a(t,X^a(t,y))=\bar f_i(y)+\rho(0,y,M\phi(y)).
\]
The only remaining error is the momentum residual $R_{X^a}$.
The higher-order profiles make $R_{X^a}$ small enough to apply
Proposition~\ref{prop:correct} under the bound $\sym\Pi^a\le I$.
Keeping the scalar attached to each particle fixed, we seek
\[
 X^c=X^a\circ S,\quad R_{X^c}=0,\quad \det DS=1,\quad
 S_t(0)=0,\quad S(t_{i+1}+L_{i+1})=\id .
\]
The last two conditions preserve zero initial velocity and the terminal
position of each particle, respectively. The exact solution
$(u_{i+1},B_{i+1})$ thus obtained exists on $[0,t_{i+1}+L_{i+1}]$.

\subsection{Iteration mechanism}\label{sec:iteration}
\begin{figure}[ht]
\centering
\begin{tikzpicture}[x=1cm,y=.96cm,>=stealth,font=\small]
 \draw[->] (-.18,0)--(13.4,0) node[right] {$t$};
 \foreach \a/\b in {0/0,4.1/t_i,5.95/\tau_i,8.4/t_{i+1},10.3/{t_{i+1}+L_{i+1}},12.6/{t_i+L_i}}{
   \draw[black!40,dashed] (\a,.12)--(\a,3.55);
   \draw (\a,.07)--(\a,-.07) node[below,font=\footnotesize] {$\b$};}
 \draw[|-|] (0,3.13)--(12.6,3.13);
 \draw[|-|] (0,2.05)--(10.3,2.05);
 \node[left] at (-.16,3.13) {Stage $i$};
 \node[left] at (-.16,2.05) {Stage $i+1$};
 \draw[fill=black!15] (4.1,3.00) rectangle (12.6,3.26);
 \draw[fill=black!15] (8.4,1.92) rectangle (10.3,2.18);
 \node[above] at (8.35,3.26) {$L_i$};
 \node[above] at (9.35,2.18) {$L_{i+1}$};
 \draw[|-|] (0,1.28)--(5.95,1.28)
   node[midway,fill=white,inner xsep=5pt] {$H^d$ estimate};
 \draw[|-|] (0,.55)--(10.3,.55)
   node[midway,fill=white,inner xsep=5pt] {One-sided estimates at fixed physical points};
\end{tikzpicture}
\caption{Comparison of consecutive solutions. The shaded intervals
correspond to the two shears. Both solutions start at rest at $t=0$.
We enlarge the second shear interval for clarity.}\label{fig:times}
\end{figure}
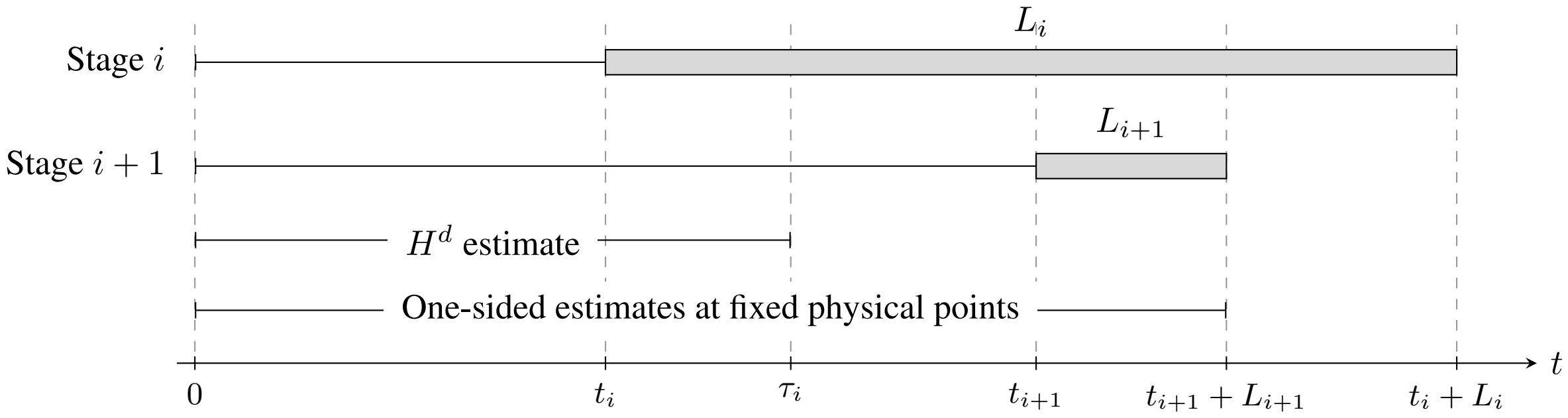

At stage $i$ the velocity gradient along the reference trajectory
has leading term
\[
 D_{z,r}u_i(t,X_i(t,y_*))\approx
 -\delta_iG_i(t-t_i)\nu_i^\perp\otimes\nu_i,\qquad t_i\le t\le t_i+L_i,
\]
where
\begin{equation}\label{eq:time}
 \nu_i=(\delta_i,\nu_{i,r}),\quad \nu_{i,r}=\sqrt{1-\delta_i^2},\quad
 L_i=\frac{3}{\delta_i\sqrt{G_i\nu_{i,r}}},\quad
 \tau_i=t_i+\frac1{\sqrt{\delta_iG_i}} .
\end{equation}
With $\gamma(t)=\delta_i\sqrt{G_i\nu_{i,r}}(t-t_i)$, we have
$\gamma(\tau_i)=\sqrt{\delta_i\nu_{i,r}}$. The time intervals at stages $i$
and $i+1$ are nested since $t_{i+1}+L_{i+1}<t_i+L_i$ (Figure~\ref{fig:times}).

Three estimates govern the successive time intervals.
\begin{enumerate}
\item Up to $t_i$, the pressure estimate keeps the new gradient
exponentially small relative to $G_{i+1}$.
\item From $t_i$ to $t_{i+1}$ the old shear amplifies the wave.
High Sobolev increments remain small through $\tau_i$, long
enough to estimate the vorticity integral.
\item From $t_{i+1}$ to $t_{i+1}+L_{i+1}$, $g\approx-G_{i+1}\nu_{i+1}$ along
the reference trajectory and the next shear grows almost linearly.
\end{enumerate}
Since $\delta_{i+1}/\delta_i\to1/2$ and $G_{i+1}=G_i^{11/10}$,
we have $L_{i+1}/L_i\to0$. Thus $\sum_i L_i<\infty$ and
$t_i\to T<\infty$.

\smallskip\noindent\textbf{Gradient size and frequency.}
The wave with frequency parameter $N_i$ contributes a term of size
$G_i$ to $g$ at $X_i(t_i,y_*)$. Differentiating its periodic profile
cancels the factor $N_i^{-1}$ in the oscillation of $f^2$.
By \eqref{eq:scales}, $G_0=\delta_0^{-400}$,
$N_0=\lceil\exp((\log\delta_0)^2)\rceil$ and
$N_i^{1.398}\le N_{i+1}\le N_i^{1.402}$. Hence
\[
 0<\frac{\log G_i}{\log N_i}
 \le \frac{\log G_0}{\log N_0}
       \left(\frac{1.1}{1.398}\right)^i\to0,
 \qquad G_i=N_i^{o(1)} .
\]
Since $1.402<\sqrt2$, \eqref{eq:growth} implies
$\sqrt{\delta_i}\log N_{i+1}\to0$. Thus
$G_i^p\ll M=N_{i+1}\ll\exp(c/\sqrt{\delta_i})$ for all fixed $p,c>0$.

\smallskip\noindent
\raisebox{1em}[0pt][0pt]{%
  \pdfbookmark[3]{Initial data in physical coordinates}{initialdata}}%
\textbf{Initial data in physical coordinates.}
For $i\ge0$, the $i$-th stage solution $(u_i,B_i)$ on $[0,t_i+L_i]$
starts from
\[
 \begin{aligned}
 u_i(0,x)&=0,\qquad B_i(0,x)=(-x_2,x_1,0)\,f_i(0,x),\\
 f_i(0)&=f_0(0)+\sum_{j=0}^{i-1}\big(f_{j+1}(0)-f_j(0)\big).
 \end{aligned}
\]
The sum is empty when $i=0$. In \S\ref{sec:seed} we construct $f_0(0)$
by adding the first wave and its corrections to $c_*b$, where
$c_*=\delta_0^{1000}/16$ and $b$ is a smooth axisymmetric cutoff
supported in $\mathcal D_8$ and equal to one near
$\overline{\mathcal D_6}$. The limiting data in Theorem~\ref{thm:main} are
\begin{equation}\label{eq:initialdata}
 \begin{aligned}
 u(0,x)&=0,\qquad B(0,x)=(-x_2,x_1,0)\,f(0,x),\\
 f(0)&=\lim_{i\to\infty} f_i(0)
      =f_0(0)+\sum_{j=0}^\infty\big(f_{j+1}(0)-f_j(0)\big).
 \end{aligned}
\end{equation}

For the step $i\to i+1$ take $M=N_{i+1}$ and
$\bar f_i=(\eta_K*f_i(0))\circ\Gamma_i$, with $\eta_K$ as in
\S\ref{sec:mollification}. In particular, we obtain $\bar f_0$
from the corrected $f_0(0)$ and use it to construct $f_1(0)$.
By \eqref{eq:initialroot} and \eqref{eq:reset},
\[
 f_{i+1}(0)=\left(\bar f_i-\frac{\chi A(0)}{2M\bar f_i}\psi_m(M\phi)
       -\sum_{j=2}^J M^{-j}\nabla_y\bar f_i\cdot W_j(0)\right)
       \circ S(0)^{-1}\circ\Gamma_i^{-1}.
\]
By \eqref{eq:jointcost} the series in \eqref{eq:initialdata} converges
in $H^d$ for every fixed $d>0$. By \eqref{eq:margins}, $f(0)$ has
compact support away from the axis and $f(0,y_*)\ge c_*/2$
(\S\ref{sec:limit}).

\begin{figure}[ht]
\centering
\colorlet{ringink}{teal!72!black}
\begin{tikzpicture}[x=1cm,y=1cm,font=\small,
    axis/.style={thin,-{Stealth[length=4pt]}},
    tube/.style={draw=ringink!#1},
    bound/.style={fill=ringink!#1,draw=none}]
 \draw[thin] (0,-1.92) -- (0,-1.43);
 \foreach \width/\tone in {.90/11,.60/26,.30/44}
   \draw[tube=\tone,line width=\width cm] (0,0) ellipse (2.81 and .98);
 \draw[axis] (0,-.53) -- (0,1.78) node[above] {$z$};
 \draw[ringink,line width=1.05pt] (0,0) ellipse (2.81 and .98);
 \draw[densely dashed] (0,0) -- (2.81,0)
   node[midway,above] {$r_\infty$};
 \fill (0,0) circle (1pt);
 \fill (2.81,0) circle (1.65pt) node[right=12pt] {$x_\infty$};
 \draw[thin] (-1.405,.849) -- (-1.88,1.54)
    node[above] {$\mathcal C_*$};
 \begin{scope}[shift={(4.9,-1.48)}]
   \draw[bound=11] (.77,0) rectangle (6.62,2.76);
   \draw[bound=26] (2.08,0) rectangle (6.62,1.84);
   \draw[bound=44] (3.83,0) rectangle (6.62,.92);
   \node at (1.85,2.30) {$j^z\ge L$};
   \node at (3.29,1.38) {$j^z\ge 2L$};
   \node at (5.22,.46) {$j^z\ge 4L$};
   \draw[axis] (0,0) -- (7.08,0) node[right] {$t$};
   \draw[axis] (0,0) -- (0,3.16) node[right] {$\dist(x,\mathcal C_*)$};
   \draw[thin] (.77,0) -- (.77,-.07) node[below] {$T-h$};
   \draw[thin] (0,2.76) -- (-.07,2.76) node[left] {$\rho$};
   \draw[densely dashed] (6.62,2.98) -- (6.62,0);
   \draw[thin] (6.62,0) -- (6.62,-.07) node[below] {$T$};
 \end{scope}
\end{tikzpicture}
\caption{Lower estimates for the axial current in tubes about
$\mathcal C_*$. Each rectangle indicates a radius and a time
interval on which the displayed inequality holds.}
\label{fig:circle}
\end{figure}
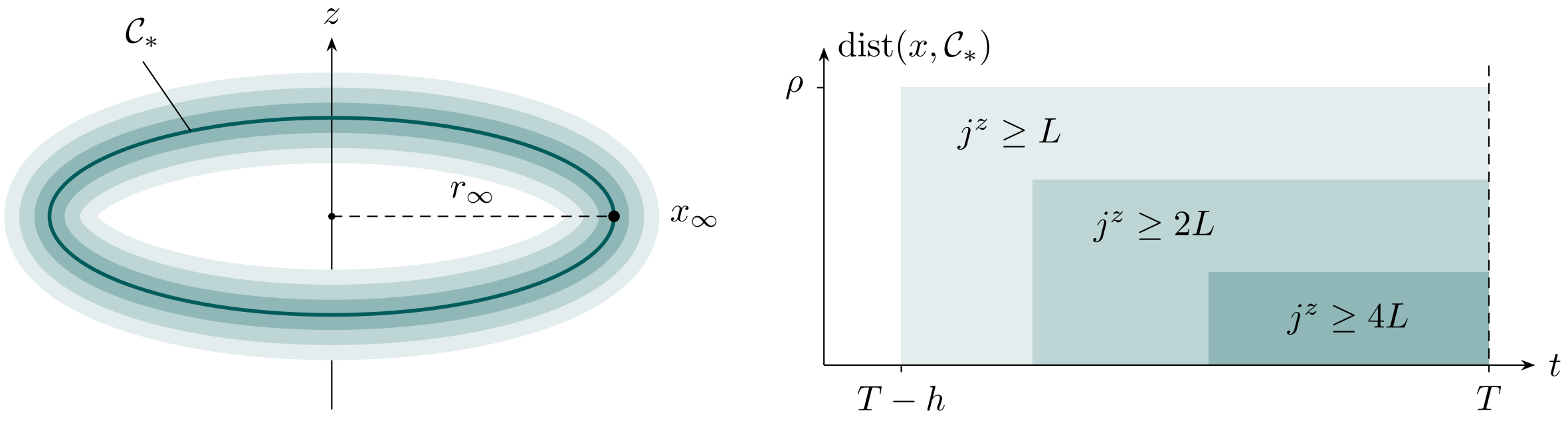

\smallskip\noindent\textbf{From one particle to a circle.}
For each large $i$, continuity and symmetry imply $g_i^r<-G_i/2$
near $\mathcal C_*$ at times near $T$.
Each radial increment has a narrow negative peak and a shallow
positive part. The positive parts are summable by \eqref{eq:onesided},
so $g^r\to-\infty$ and \eqref{eq:joint} follows (Figure~\ref{fig:circle}).

\subsection{Comparison with the unforced IPM equation}\label{sec:ipm}
The current work for the MHD system is inspired by the blowup construction of Dai \cite{DaiIPM} for 
unforced two-dimensional IPM, but with significant differences due to the different geometry structures of the two systems.
Following \cite{DaiIPM} , we also use the leading-order phase-amplitude system \eqref{eq:phase-amplitude}
to identify a background flow for \eqref{eq:axisym} that amplifies a
suitably chosen oscillation. In both constructions, the amplified
gradient of the transported scalar generates the shear for the next wave. However the amplification mechanisms are different as described below.

In the IPM model~\cite[Sections~3 and~4]{DaiIPM}, the background density gradient
is nearly vertical (the gravitation direction). Its horizontal component determines the shear,
while its much larger vertical component sets the initial logarithmic
growth rate of the perturbation gradient. The smaller the tilt of the phase direction, the
greater the amplification as the shear turns the phase gradient from
nearly horizontal toward the vertical. Successive amplified gradients approach
the vertical from alternating sides.

In axisymmetric MHD, \eqref{eq:current} relates the axial derivative
of $f^2$ to the rate of change of $\omega^\theta/r$ along flow map
trajectories. While the wave vector is nearly axial, the magnetic perturbation
generates vorticity. The induced radial velocity advects the steep
background profile of $f^2$ and thereby amplifies the perturbation.
The flux $Z$ peaks as the shear turns the wave vector through the radial
direction. The magnetic amplitude $A$ peaks later, when $Z$ returns to
zero. The amplified gradient of $f$ is then closer to the radial direction,
with the same sign of tilt as before. Its axial component drives the
rapid growth of the new shear from zero.

Both constructions use one-sided pressure estimates to keep each perturbation small before amplification.
In IPM, Dai prescribes the phase gradient and amplitude at the end
of the amplification interval and solves backward to time zero.
Here the fluid starts at rest, so $Z(0)=0$. We solve the amplitude
equations forward and choose $A(0)$ to attain the prescribed magnetic
gradient at the return.

The mean corrections also enter the initial data. In IPM, Dai solves
a first-order equation for the auxiliary displacement with zero terminal
value~\cite[Section~5.2.2]{DaiIPM}. In MHD, even a mean-zero oscillation
in $f$ contributes to the mean force through its square. Imposing zero
terminal displacement could then require a large correction to the
initial magnetic field. We therefore solve the second-order equation
for the mean displacement with zero initial velocity and let the forcing
determine its terminal value.

Another technical difference is on how to control initial data. In \cite{DaiIPM} high derivatives are controlled by Gevrey estimates of order two.
In the present paper, we mollify the preceding solution and gradually increase the number of derivatives to be controlled.

\section{Principal amplification and persistence}\label{sec:wave}

\subsection{The phase, amplitude and pressure along a trajectory}\label{sec:ray}
Let $G_i>1$, $0<\delta_i<1/10$ and $t_i\ge0$. With $L_i$ defined by
\eqref{eq:time}, assume $t_i+L_i\le1/4$. On $[0,t_i+L_i]$ we take a
volume-preserving flow $X$ as in \S\ref{sec:positions}, smooth in
the labels and $C^2$ in time. We denote the background fields by
$\bar u,\bar f,\bar g,\bar\Pi$ and write
$\bar u\circ X=X_t$ and $\bar f(t,X(t,y))=\bar f_i(y)$.

Along the reference trajectory $X(t,y_*)$, we assume
\eqref{eq:curvature} and
\begin{equation}\label{eq:raybasic}
 3<r<5,\qquad |D_{z,r}\bar u|\le C G_i .
\end{equation}
Throughout this section, $\poly$ denotes a polynomial, which may vary
from line to line, in $G_i$, $\delta_i^{-1}$ and
\[
 \sup_{0\le t\le t_i+L_i}
 \big(|DX(t,y_*)|+|(DX(t,y_*))^{-1}|\big)
 +|\nabla_y(\bar f_i)^2(y_*)| .
\]

Let $\phi$ be a smooth axisymmetric phase with $\phi(y_*)=0$ and
$\nabla_y\phi(y_*)=DX(t_i,y_*)^T e_z$. Wherever $3<r<5$ and
$\nabla_y\phi\ne0$, we define
\begin{equation}\label{eq:k}
 k=(DX)^{-T}\nabla_y\phi,\qquad
 \ell=\nabla_y\theta\times\nabla_y\phi
      =(\nabla_y\phi)^\perp/r_y .
\end{equation}
Here $\theta$ is the azimuth of the label $y$. Since the meridional
Jacobian of $X$ is $r_y/r$ and $(DX)^Tk=\nabla_y\phi$, we obtain
\begin{equation}\label{eq:Kidentity}
 DX\,\ell=k^\perp/r,\qquad a(X)\cdot DX\,\ell=k_z,\qquad
 \dot k=-(D_{z,r}\bar u)^T k,\qquad k(t_i,y_*)=e_z .
\end{equation}
In these identities $a(X)=re_r$ and all physical fields are evaluated
at $x=X(t,y)$. In particular, $|k|+|k|^{-1}\le\poly$ at $y=y_*$.

\smallskip\noindent\textbf{Amplitude and pressure.}
The identity $\ell\cdot\nabla_y(\bar f_i)^2=-\bar g\cdot k^\perp/r^2$
allows us to write the last two equations of \eqref{eq:phase-amplitude} as
\begin{equation}\label{eq:ray}
 \dot Z=k_z A,\qquad
 \dot A=\frac{r^2}{|k|^2}\big(\ell\cdot\nabla_y(\bar f_i)^2\big)Z .
\end{equation}
We prescribe $Z(0)=0$ and $A(0)>0$. By linearity, changing $A(0)$
rescales both $Z$ and $A$ without changing the zeros of $Z$.

Let $n=k/|k|$. At $x=X(t,y)$, write $\Delta_{\rm pr}$ for the
leading increment obtained by differentiating the rapid oscillation
in \S\ref{sec:principal}. With $\chi$ and $\phi$ evaluated at $y$, we have
\begin{equation}\label{eq:YQ}
 \begin{aligned}
 \Delta_{\rm pr}g
   &=\chi\psi_m'(M\phi)\,rA k,\\
 \Delta_{\rm pr}(D_xu)
   &=\chi\psi_m'(M\phi)\,rZ\,n^\perp\otimes n,\\
 \Delta_{\rm pr}\Pi
   &=\chi\psi_m'(M\phi)
     \big(rA k_r-2rZ\,n\cdot(D_{z,r}\bar u)n^\perp\big)\,n\otimes n .
 \end{aligned}
\end{equation}
The matrices have zero angular row and column. We extend all three
increments by zero outside the image of $\operatorname{supp}\chi$.

The first two identities follow from $g=-r\nabla_{z,r}(f^2)$ and
$\nabla_{z,r}\Phi\circ X=k$. For the third, let
$V=DX\,\ell=k^\perp/r$ and $w=V/|V|^2=rk^\perp/|k|^2$.
Since $\dot V=(D_{z,r}\bar u)V$ and $I-w\otimes V=n\otimes n$
in the meridional plane,
\[
 \dot w+(D_{z,r}\bar u)w
 =2(I-w\otimes V)(D_{z,r}\bar u)w
 =2\big(n\cdot(D_{z,r}\bar u)w\big)n .
\]
The phase is constant along $X$ and $w\cdot k=0$. Thus the
velocity wave has no leading self-advection, and its contribution
to the acceleration has amplitude
$\partial_t(Zw)+(D_{z,r}\bar u)Zw$. By \eqref{eq:pi}, the tensor
multiplying $\chi\psi_m'(M\phi)$ in $\Delta_{\rm pr}\Pi$ is
\[
 \begin{aligned}
 &\quad\big(Aa(X)-\partial_t(Zw)-(D_{z,r}\bar u)Zw\big)\otimes k\\
 &=\big(A(a(X)-k_z w)-2Z\big(n\cdot(D_{z,r}\bar u)w\big)n\big)
       \otimes k\\
 &=\big(rA k_r-2rZ\,n\cdot(D_{z,r}\bar u)n^\perp\big)n\otimes n ,
 \end{aligned}
\]
where we used $\dot Z=k_zA$ and $a(X)-k_z w=r k_r k/|k|^2$.

\begin{lemma}\label{lem:d}
Along $X(t,y_*)$ the weight
\[
 d_*(t)=\frac{|k(t)|A(t)}{r(t)A(0)}
\]
is positive, independent of $A(0)$ and satisfies
\begin{equation}\label{eq:Jacobi}
 d_*''=\left(\left|\partial_t\frac{k}{|k|}\right|^2
       -\frac{k^\perp\cdot(\bar\Pi\circ X)k^\perp}{|k|^2}\right)d_*,
 \qquad d_*'(0)=0 .
\end{equation}
Let $\mathcal S_*(t,v)$ map $(Z,A)(v)$ to $(Z,A)(t)$ for
\eqref{eq:ray} at $y_*$. For $0\le v\le t\le t_i+L_i$,
\[
 \frac{d_*'(t)}{d_*(t)}\ge-\tan t,\qquad
 d_*(v)\le2d_*(t),\qquad
 \|\mathcal S_*(t,v)\|_{\mathrm{op}}
 \le\poly\,\frac{d_*(t)}{d_*(v)} .
\]
\end{lemma}
\begin{proof}
Set $e=V/|V|$. The scalar $b=\ell\cdot\nabla_y(\bar f_i)^2$ is time independent.
By \eqref{eq:jacobiF} and \eqref{eq:ray},
$V''=-b\,a(X)-(\bar\Pi\circ X)V$ and
$(|V|^2A')'=b(a(X)\cdot V)A$. Thus
\[
 V\cdot(AV)''=A V\cdot V''+(|V|^2 A')'
             =-A V\cdot(\bar\Pi\circ X)V .
\]
Since $AV=A(0)d_*e$, $e\cdot e''=-|e'|^2$ and
$V'(0)=Z(0)=0$, we obtain \eqref{eq:Jacobi}. Up to a first zero of
$d_*$, \eqref{eq:curvature} implies
\[
 \big(\cos^2t\,(d_*/\cos t)'\big)'=(d_*''+d_*)\cos t\ge0 .
\]
Thus $d_*/\cos t$ is nondecreasing from its positive initial value.
This proves positivity and the first two inequalities.

To estimate $\mathcal S_*$, we normalize $A(0)=1$. Then
\[
 A(t)=\frac{r(t)d_*(t)}{|k(t)|},\qquad
 |Z(t)|\le\int_0^t r(s)d_*(s)\dd s\le10t\,d_*(t).
\]
Let $(\widetilde Z,\widetilde A)$ be a second solution of unit norm
at $v$. The matrix in \eqref{eq:ray} has trace zero, so
\[
 W=\widetilde Z A-Z\widetilde A,\qquad W'=0,\qquad
 |W|\le |A(v)|+|Z(v)|\le\poly d_*(v).
\]
For $v\le s\le t$, we have
\[
 \left|\left(\frac{\widetilde A}{A}\right)'(s)\right|
 =\frac{|bW|}{d_*(s)^2}
 \le\poly\,\frac{d_*(v)}{d_*(s)^2}\le\frac{\poly}{d_*(v)}.
\]
Integration from $v$ yields $|\widetilde A(t)/A(t)|\le\poly/d_*(v)$.
Consequently,
\[
 \begin{aligned}
 |\widetilde A(t)|+|\widetilde Z(t)|
 &\le (A(t)+|Z(t)|)\left|\frac{\widetilde A(t)}{A(t)}\right|
       +\frac{|W|}{A(t)}\\
 &\le\poly\left(\frac{d_*(t)}{d_*(v)}+\frac{d_*(v)}{d_*(t)}\right)
 \le\poly\,\frac{d_*(t)}{d_*(v)} ,
 \end{aligned}
\]
where the last inequality uses $d_*(v)\le2d_*(t)$.
\end{proof}

\smallskip\noindent\textbf{The model shear.}
On $[t_i,t_i+L_i]$ we use the scaled time
$\gamma=\delta_i\sqrt{G_i\nu_{i,r}}(t-t_i)$. For the model coefficients
\[
 \bar g=-G_i\nu_i,\qquad r=r(t_i),\qquad
 D_{z,r}\bar u=-\delta_iG_i(t-t_i)\,\nu_i^\perp\otimes\nu_i ,
\]
$\dot k$ is parallel to $\nu_i$, so $\nu_i^\perp\cdot k=-\nu_{i,r}$
is constant. Integrating \eqref{eq:Kidentity}, we obtain
\begin{equation}\label{eq:modelshear}
 k=e_z-\frac{\gamma^2}{2\delta_i}\nu_i,\qquad
 \delta_i^2|k|^2=\frac{\gamma^4}{4}+\delta_i^2(1-\gamma^2).
\end{equation}
Eliminating $Z$ from \eqref{eq:ray} yields
\[
 \partial_\gamma\big(\delta_i^2|k|^2\partial_\gamma A\big)
            =(1-\gamma^2/2)A .
\]
For fixed $\gamma>0$, the coefficient $\delta_i^2|k|^2$ converges to
$\gamma^4/4$ as $\delta_i\to0$. The limiting equation has the solution
$A_{\rm mod}(\gamma)=e^{-2/\gamma}/\gamma$, whose derivative vanishes at
$\gamma=2$.

\subsection{Stability of amplification and the return of the flux}\label{sec:stability}
The flux $Z$ reaches a maximum when $k_z$ changes sign and vanishes later.

\begin{lemma}\label{lem:return}
Along $X(t,y_*)$, assume that $G_i^{-1/2}\le\delta_i^2$,
that $\delta_i$ is sufficiently small and that
\begin{equation}\label{eq:rayinput}
 \left|\frac{D_{z,r}\bar u}{\sqrt{G_i}}
         +\frac{\gamma}{\sqrt{\nu_{i,r}}}\,\nu_i^\perp\otimes\nu_i\right|
       +|\bar g/G_i+\nu_i|\le\delta_i^{10},
              \qquad 0\leq\gamma\leq 3.
\end{equation}
On $[t_i+1/\sqrt{G_i},t_i+L_i]$ the unique zero $t_{i+1}$ of $Z$
satisfies $\dot Z(t_{i+1})<0$ and
\begin{equation}\label{eq:return}
 \begin{aligned}
 \gamma(t_{i+1})&=2+O(\delta_i^2),&
 |k(t_{i+1})|&=(2/\delta_i)(1+O(\delta_i^2)),\\
 \nu_{i+1}&=-\frac{k(t_{i+1})}{|k(t_{i+1})|},&
 \delta_{i+1}&=\delta_i/2+O(\delta_i^3).
 \end{aligned}
\end{equation}
With $\nu_{i+1}=(\delta_{i+1},\sqrt{1-\delta_{i+1}^2})$
and absolute $C,c>0$, we have
\begin{equation}\label{eq:weight}
 \sup_{0\le t\le t_i+L_i}\frac{d_*(t)}{d_*(t_{i+1})}\le C,\qquad
 \sup_{0\le t\le \tau_i}\frac{d_*(t)}{d_*(t_{i+1})}
 \le C e^{-c/\sqrt{\delta_i}} .
\end{equation}
On $[t_i+1/\sqrt{G_i},t_i+L_i]$ the radial gradient and pressure
coefficients in \eqref{eq:YQ} satisfy
\[
 rA k_r<0,\qquad
 rA k_r-2rZ\,n\cdot(D_{z,r}\bar u)n^\perp\le0 .
\]
\end{lemma}

\begin{proof}
Since $k(t_i)=e_z$, we have
$r(t_i)^2\ell\cdot\nabla_y(\bar f_i)^2=-\bar g^r(t_i)
=G_i(\nu_{i,r}+O(\delta_i^{10}))$.
Incompressibility and \eqref{eq:rayinput} imply
$\partial_t\log r=-\tr D_{z,r}\bar u=O(\sqrt{G_i}\delta_i^{10})$,
so $r/r(t_i)=1+O_{C^1_\gamma}(\delta_i^9)$.
We can now write \eqref{eq:ray} as
\begin{equation}\label{eq:BH}
 \begin{aligned}
 \frac{1}{\sqrt{G_i}}\partial_t A
      &=\frac{-\bar g^r(t_i)}{G_i}
          \left(\frac{r}{r(t_i)}\right)^2\frac{\sqrt{G_i}Z}{|k|^2},\\
 \frac{1}{\sqrt{G_i}}\partial_t(\sqrt{G_i}Z)&=k_z A .
 \end{aligned}
\end{equation}
By \eqref{eq:Kidentity} and \eqref{eq:rayinput},
\[
 \partial_\gamma k=
 \left(\frac{\gamma}{\delta_i\nu_{i,r}}\nu_i\otimes\nu_i^\perp
       +E(\gamma)\right)k,\qquad
 \sup_{0\le\gamma\le3}|E(\gamma)|\le C\delta_i^9 .
\]
Since $(\nu_i\otimes\nu_i^\perp)^2=0$, the propagator for $E=0$ is
\[
 \mathcal S_0(\gamma,\eta)
 =I+\frac{\gamma^2-\eta^2}{2\delta_i\nu_{i,r}}\nu_i\otimes\nu_i^\perp,
 \qquad \|\mathcal S_0(\gamma,\eta)\|_{\mathrm{op}}\le C/\delta_i,
 \quad 0\leq\eta\leq\gamma\leq 3.
\]
With $k_{\rm mod}(\gamma)=\mathcal S_0(\gamma,0)e_z$ as in
\eqref{eq:modelshear}, Duhamel's formula yields
\[
 k(\gamma)-k_{\rm mod}(\gamma)
 =\int_0^\gamma\mathcal S_0(\gamma,\eta)E(\eta)k(\eta)\dd\eta .
\]
Taking suprema on $[0,3]$, we obtain
\[
 \|k-k_{\rm mod}\|_\infty\le C\delta_i^8\|k\|_\infty,\qquad
 (1-C\delta_i^8)\|k\|_\infty\le\|k_{\rm mod}\|_\infty\le C/\delta_i .
\]
Thus $\|k-k_{\rm mod}\|_\infty\le C\delta_i^7$. The differential
equation for the difference then implies
\begin{equation}\label{eq:kapprox}
 k=e_z-\frac{\gamma^2}{2\delta_i}\nu_i+O(\delta_i^7),\qquad
 \partial_\gamma(k-k_{\rm mod})
 =\frac{\gamma}{\delta_i\nu_{i,r}}(\nu_i\otimes\nu_i^\perp)(k-k_{\rm mod})
   +Ek=O(\delta_i^6).
\end{equation}
In the remainder of this proof primes denote differentiation in
$\gamma$. We write $t(x)=t_i+x/(\delta_i\sqrt{G_i\nu_{i,r}})$ for
the time at which $\gamma=x$. We define
\[
 p=\frac{G_i\nu_{i,r}}{-\bar g^r(t_i)}
 \delta_i^2\left(\frac{r(t_i)}r\right)^2|k|^2 .
\]
It follows from \eqref{eq:BH} and the definition of $d_*$ that
\begin{equation}\label{eq:flux}
 \begin{aligned}
 p A'&=\delta_i\sqrt{G_i\nu_{i,r}}\,Z,
           & (p A')'&=k_z A,\\
 \sqrt p\,A&=\delta_i r(t_i)\sqrt{\frac{G_i\nu_{i,r}}{-\bar g^r(t_i)}}
                   \,A(0)d_*(t).
 \end{aligned}
\end{equation}
By \eqref{eq:kapprox},
\[
 p=\gamma^4/4+\delta_i^2(1-\gamma^2)+O_{C^1}(\delta_i^7),
 \qquad k_z=1-\gamma^2/2+O(\delta_i^7).
\]
On $[0,1/2]$ we have $1-\gamma^2\ge3/4$, and on $[1/2,3]$ the
term $\gamma^4/4$ dominates the error of order $\delta_i^2$.
Hence $p\approx\delta_i^2+\gamma^4$ on $[0,3]$.

\smallskip\noindent\textbf{Initial sign and growth.}
At $t_i$, $G_i^{-1/2}\partial_t\log(|k|/r)=O(\delta_i^{10})$.
By Lemma~\ref{lem:d} and \eqref{eq:BH},
\[
 \frac{\sqrt{G_i}Z(t_i)}{A(t_i)}
 =\frac{\sqrt{G_i}}{-\bar g^r(t_i)}
   \left.\partial_t\log A\right|_{t=t_i}
 \ge-C(G_i^{-1/2}+\delta_i^{10})\ge-C'\delta_i^2 .
\]
On $[t_i,t_i+1/\sqrt{G_i}]$ we have $k_z\ge1/2$ and $|k|\approx 1$.
By Lemma~\ref{lem:d}, $A>0$, so $Z$ increases. Substituting the
lower estimate for $Z(t_i)$ into \eqref{eq:BH} and integrating, we obtain
\[
 A(t)\ge(1-C\delta_i^2)A(t_i),\qquad
 \dot Z(t)\ge A(t_i)/4,\qquad
 Z(t_i+1/\sqrt{G_i})\ge
 \frac{A(t_i)}{\sqrt{G_i}}\big(\tfrac14-C'\delta_i^2\big)>0 .
\]
Since $k_z>0$ through $\gamma=1$, the flux remains positive from
$t_i+1/\sqrt{G_i}$ until $\gamma=1$.

On $[\tau_i,2\tau_i-t_i]$ we have $k_z\ge1/2$ and $|k|\le4$.
In the variable $s=\sqrt{G_i}(t-\tau_i)$ the positive pair
$(A,\sqrt{G_i}Z)$ therefore satisfies the componentwise inequality
\[
 \frac{\mathrm d}{\mathrm ds}\binom{A}{\sqrt{G_i}Z}
 \ge c\begin{pmatrix}0&1\\1&0\end{pmatrix}\binom{A}{\sqrt{G_i}Z}.
\]
The exponential of this constant matrix has nonnegative entries for
$s\ge0$. Comparison at $s=1/\sqrt{\delta_i}$ yields
\[
 A(2\tau_i-t_i)\ge\cosh(c/\sqrt{\delta_i})\,A(\tau_i).
\]

\smallskip\noindent\textbf{Location of the zero.}
Extend $A_{\rm mod}$ by zero at $\gamma=0$. Then
\[
 \begin{aligned}
  (\gamma^4 A_{\rm mod}'/4)'&=(1-\gamma^2/2)A_{\rm mod},\\
  \big[p(A'A_{\rm mod}-A A_{\rm mod}')\big]'
        &=A\big[k_z A_{\rm mod}-(p A_{\rm mod}')'\big].
 \end{aligned}
\]
By \eqref{eq:flux} and Lemma~\ref{lem:d}, we have
\[
 \frac{A(t(x))}{A(t(\gamma))}
 \le 2\sqrt{\frac{p(\gamma)}{p(x)}}\le Cx^{-2},
 \qquad 0<x\leq\gamma\leq 3.
\]
For $1\le\gamma\le3$, $p(\gamma)A_{\rm mod}(\gamma)\ge c>0$.
The factor $e^{-2/x}$ makes $A_{\rm mod}$ and all its derivatives
vanish to every order at zero. Integrating the second identity from
$0$ to $\gamma$ and using the expansions of $p$ and $k_z$, we obtain
\[
 \left|\frac{A'}{A}-\frac{A_{\rm mod}'}{A_{\rm mod}}\right|
 \le C\delta_i^2\int_0^3 x^{-2}
       \big(|A_{\rm mod}|+|A_{\rm mod}'|+|A_{\rm mod}''|\big)(x)\dd x
 \le C'\delta_i^2 .
\]
Consequently
\begin{equation}\label{eq:logray}
 A'/A=(2-\gamma)/\gamma^2+O(\delta_i^2),
                     \qquad 1\leq\gamma\leq 3.
\end{equation}
On $[1,3]$, $pA'$ has the sign of $2-\gamma$ outside
$|\gamma-2|\le C\delta_i^2$. Inside this interval
$(pA')'=k_z A<0$. By \eqref{eq:flux}, $Z$ therefore has a unique
zero $t_{i+1}$ there, with $\dot Z(t_{i+1})<0$. At this zero,
$\gamma=2+O(\delta_i^2)$, so \eqref{eq:kapprox} implies
$k_z=-1+O(\delta_i^2)$ and $k_r=-2/\delta_i+O(\delta_i)$.
Hence $|k|=(2/\delta_i)(1+O(\delta_i^2))$ and
$\delta_{i+1}=-k_z/|k|=\delta_i/2+O(\delta_i^3)$, proving \eqref{eq:return}.

\smallskip\noindent\textbf{Size of the weight.}
For small $\delta_i$, $2\tau_i-t_i<t_{i+1}$ and $|k|/r\approx1$ on
$[\tau_i,2\tau_i-t_i]$. By Lemma~\ref{lem:d} and the growth estimate,
\[
 \sup_{0\le t\le\tau_i}\frac{d_*(t)}{d_*(t_{i+1})}
 \le 4\,\frac{d_*(\tau_i)}{d_*(2\tau_i-t_i)}
 \le \frac{C}{\cosh(c/\sqrt{\delta_i})}
 \le C'e^{-c/\sqrt{\delta_i}} .
\]
The same lemma implies $d_*(t)\le2d_*(t_{i+1})$ for $t\le t_{i+1}$.
After the return $Z<0$, so $A$ decreases by \eqref{eq:flux}.
Writing $\gamma_*=\gamma(t_{i+1})$, we have $p\approx1$ on $[\gamma_*,3]$
and hence
\[
 \frac{d_*(t)}{d_*(t_{i+1})}
 =\sqrt{\frac{p(\gamma)}{p(\gamma_*)}}\,
   \frac{A(t)}{A(t_{i+1})}\le C,\qquad t_{i+1}\le t\le t_i+L_i .
\]
This proves both estimates in \eqref{eq:weight}.

\smallskip\noindent\textbf{Signs of the two coefficients.}
For $t\ge t_i+1/\sqrt{G_i}$, \eqref{eq:kapprox} implies $k_r<0$,
since $\gamma\ge\delta_i\sqrt{\nu_{i,r}}$. Moreover,
\[
 \frac{k\cdot(D_{z,r}\bar u)k^\perp}{\sqrt{G_i}}
 =\frac{\gamma}{\sqrt{\nu_{i,r}}}(k\cdot\nu_i^\perp)^2
     +O(\delta_i^{10}|k|^2)>0 ,
\]
because $k\cdot\nu_i^\perp=-\nu_{i,r}+O(\delta_i^7)$ and
$|k|\le C/\delta_i$. Through $t_{i+1}$, both terms of the pressure
coefficient in \eqref{eq:YQ} are nonpositive since $A>0$ and $Z\ge0$.
After the return, $|k|\approx-k_r\approx\delta_i^{-1}$ and
\eqref{eq:flux}--\eqref{eq:logray} imply
$|rZ|\le CA/(\delta_i\sqrt{G_i})$. Consequently,
\[
 rAk_r-2rZ\,n\cdot(D_{z,r}\bar u)n^\perp
 \le -\frac{cA}{\delta_i}
      +C\frac{A}{\delta_i\sqrt{G_i}}\,\delta_i^2\sqrt{G_i}
 \le -\frac{cA}{\delta_i}+C\delta_i A<0 .\qedhere
\]
\end{proof}

\smallskip\noindent\textbf{The next interval and normalization.}
We choose $G_{i+1}=G_i^{11/10}$ and define $L_{i+1}$ by
\eqref{eq:time} with the tilt from \eqref{eq:return}. Since
$(t_{i+1}-t_i)/L_i=\gamma(t_{i+1})/3$ and
$L_{i+1}/L_i\le C G_i^{-1/20}$, for sufficiently small $\delta_i$ we have
\begin{equation}\label{eq:nesting}
 \begin{gathered}
 .66 L_i<t_{i+1}-t_i<.67 L_i,\qquad L_{i+1}\le L_i/8,\\
 \delta_{i+1}=\delta_i/2+O(\delta_i^3).
 \end{gathered}
\end{equation}
Thus the endpoint of the next interval is $U=t_{i+1}+L_{i+1}<t_i+L_i$.
Also $\tau_i<t_{i+1}$ since $(\tau_i-t_i)/L_i=\sqrt{\delta_i\nu_{i,r}}/3$.

Along the reference trajectory $rA|k|=A(0)r^2d_*$. To obtain a
gradient of size $G_{i+1}$ at the return, we prescribe the same data
at every label, using $r$ and $d_*$ at $y_*$,
\begin{equation}\label{eq:blaunch}
 Z(0,y)=0,\qquad A(0,y)=A(0)=\frac{G_{i+1}}{r(t_{i+1})^2d_*(t_{i+1})} .
\end{equation}
Then $A(0)d_*(t_{i+1})/d_*(0)\le\poly$. At $y_*$ we have
\begin{equation}\label{eq:normalized}
 \begin{aligned}
 (rAk)(t_{i+1})&=-G_{i+1}\nu_{i+1},& Z(t_{i+1})&=0,\\
 rA|k|&=G_{i+1}\left(\frac{r}{r(t_{i+1})}\right)^2
                 \frac{d_*(t)}{d_*(t_{i+1})},&
 Z(t)&=\int_0^t k_z(v) A(v)\dd v .
 \end{aligned}
\end{equation}
Using $|k_z|\le|k|$, $3<r<5$ and $d_*(v)\le2d_*(t)$ for $v\le t$
in \eqref{eq:normalized}, we obtain
\[
 \begin{aligned}
 rA|k|+|rZ|&\le C G_{i+1}\frac{d_*(t)}{d_*(t_{i+1})},\\
 \big|rAk_r-2rZ\,n\cdot(D_{z,r}\bar u)n^\perp\big|
 &\le rA|k|+2|rZ|\,|D_{z,r}\bar u|
 \le C(1+G_i)G_{i+1}\frac{d_*(t)}{d_*(t_{i+1})}.
 \end{aligned}
\]
By \eqref{eq:weight}, both right-hand sides are at most
$C(1+G_i)G_{i+1}e^{-c/\sqrt{\delta_i}}$ through $\tau_i$.
On $[\tau_i,U]$, Lemma~\ref{lem:return} implies that $rAk_r$ and
the pressure coefficient are nonpositive, since
$\tau_i\ge t_i+1/\sqrt{G_i}$.

\subsection{Choice of the periodic profile}\label{sec:periodic}
To preserve the one-sided estimates, we need $\psi_m'(0)=1$ and
a small negative part of $\psi_m'$. For each integer $m\ge2$,
let $\psi_m$ be the mean-zero primitive on $\T=\R/(2\pi\mathbb Z)$ of
\begin{equation}\label{eq:Fejer}
 \psi_m'(\zeta)=\frac{m^{-1}|\sum_{j=0}^{m-1}e^{\mathrm{i}j\zeta}|^2-1}{m-1}.
\end{equation}
Thus $\psi_m$ is odd, $-1/(m-1)\le\psi_m'\le1=\psi_m'(0)$.
The nonzero Fourier coefficients of $\psi_m'$ are
$(1-|j|/m)/(m-1)$ for $0<|j|<m$. They sum to one, so
$\|\partial^l\psi_m'\|_\infty\le m^l$. Their first absolute moment
and the sum of their squares yield
\begin{equation}\label{eq:Fejer2}
 \|\psi_m''\|_\infty\le(m+1)/3,\qquad
 \av{(\psi_m')^2}=\frac{2m-1}{3m(m-1)}\le\frac1{m-1}.
\end{equation}
For $-B\le Q\le\epsilon$, $B,\epsilon\ge0$, $0\le\chi\le1$,
\[
 \chi\,\psi_m' Q\le\epsilon+B/(m-1).
\]

\subsection{Persistence on the next interval}\label{sec:persistence}
We next estimate the change in the direction of $k$ and in the shear
during the interval of length $L_{i+1}$ following the return.

\begin{proposition}\label{prop:persistence}
Under the hypotheses of Lemma~\ref{lem:return}, take
\eqref{eq:blaunch} and suppose $G_i^{-1/20}\le\delta_{i+1}^2$.
Along $X(t,y_*)$, for $t_{i+1}\le t\le U$, we have
\begin{equation}\label{eq:principalpersist}
 \begin{aligned}
 &\left|\frac{rA k}{G_{i+1}}+\nu_{i+1}\right|
 +\left|\frac{rZ}{\sqrt{G_{i+1}}}\frac{k^\perp\otimes k}{|k|^2}
    +\delta_{i+1}\sqrt{G_{i+1}}(t-t_{i+1})\,
                  \nu_{i+1}^\perp\otimes\nu_{i+1}\right|
 \le C G_i^{-1/20}/\delta_{i+1}^2 .
 \end{aligned}
\end{equation}
In particular $|rZ|\le C\sqrt{G_{i+1}}$.
\end{proposition}

\begin{proof}
Differentiating $rAk$, $rZ$ and $k/|k|$ using
\eqref{eq:ray} and \eqref{eq:Kidentity}, we obtain
\begin{equation}\label{eq:Ydot}
 \begin{aligned}
 \partial_t(rAk)&=(\partial_t\log r)\,rAk-(D_{z,r}\bar u)^T(rAk)
                     -rZ\frac{(\bar g\cdot k^\perp)k}{|k|^2},\\
 \partial_t(rZ)&=rA k_z+(\partial_t\log r)rZ,\\
 \partial_t\frac{k}{|k|}&=-\left(I-\frac{k\otimes k}{|k|^2}\right)
                              (D_{z,r}\bar u)^T\frac{k}{|k|}.
 \end{aligned}
\end{equation}
For $h=t-t_{i+1}\in[0,L_{i+1}]$, \eqref{eq:normalized} and
\eqref{eq:weight} imply $rA|k|\le CG_{i+1}$. Integrating
$\dot Z=k_z A$ from $Z(t_{i+1})=0$ yields $|rZ|\le CG_{i+1}h$.
Since $\sqrt{G_i}L_{i+1}\le4G_i^{-1/20}/\delta_{i+1}\ll1$,
\eqref{eq:rayinput} and \eqref{eq:Ydot} imply
\[
 \frac{|\partial_t(rAk)|}{G_{i+1}}+
 \left|\partial_t\frac{k}{|k|}\right|
 \le C(\sqrt{G_i}+G_i h)\le C'\sqrt{G_i}.
\]
The vectors $rAk/G_{i+1}$ and $k/|k|$ both start at $-\nu_{i+1}$.
The second identity in \eqref{eq:Ydot} therefore implies
$\partial_t(rZ)/G_{i+1}=-\delta_{i+1}+O(\sqrt{G_i}h)$.
Integrating for $h\le4/(\delta_{i+1}\sqrt{G_{i+1}})$, we obtain
\begin{equation}\label{eq:outgoing}
 \begin{aligned}
 \left|\frac{rAk}{G_{i+1}}+\nu_{i+1}\right|
  +\left|\frac{k}{|k|}+\nu_{i+1}\right|
 &\le C G_i^{-1/20}/\delta_{i+1},\\
 \left|\frac{rZ}{\sqrt{G_{i+1}}}+\delta_{i+1}\sqrt{G_{i+1}}(t-t_{i+1})\right|
 &\le C G_i^{-1/20}/\delta_{i+1}^2 .
 \end{aligned}
\end{equation}
Thus \eqref{eq:principalpersist} follows from $|n^\perp\otimes n-\nu_{i+1}^\perp\otimes\nu_{i+1}|
\le2|n+\nu_{i+1}|$ for $n=k/|k|$ and
$\delta_{i+1}\sqrt{G_{i+1}}h\le4$.
\end{proof}

\section{The main iterative theorem}\label{sec:iterative}

\subsection{The iterative perturbation theorem}\label{sec:step}
Fix $i\ge0$, $0<\delta_i\le\delta_0<1/10$, $G_i\ge\delta_0^{-400}$
and $N_i>1$. As in \S\ref{sec:wave}, assume $0\le t_i<t_i+L_i\le1/4$.
For the next wave we choose
\begin{gather}
 G_{i+1}=G_i^{11/10},\quad
 N_i^{1.398}\le M=N_{i+1}\le N_i^{1.402},\quad
 m=\lceil G_{i+1}^{16}\rceil,\label{eq:stepparam}\\
 K=N_i^{1.04}\quad\text{in }r_y,\qquad
 H=N_i^{.94}\quad\text{in }z .\label{eq:widths}
\end{gather}
For an integer $\lambda_i\ge8$, the next order, the regularity of the
correction and the degree in $M^{-1}$ are
\begin{equation}\label{eq:orders}
 \lambda_{i+1}\in\{\lambda_i,\lambda_i+1\},\qquad
 s=50\lambda_{i+1}+10,\qquad
 J=\lceil 5\lambda_{i+1}/2\rceil .
\end{equation}

\smallskip\noindent\textbf{Hypotheses on the given solution.}
On $[0,t_i+L_i]$ let $X_i$ be the bi-Lipschitz flow of $u_i$
starting at $\Gamma_i$ from \S\ref{sec:charts}. Set
$B_i=rf_i e_\theta$, $f_i\circ X_i=f_i^0=f_i(0)\circ\Gamma_i$. 

\begin{enumerate}[label=\textup{(H\arabic*)},leftmargin=2.7em]
\item\label{h:regular}
With the symmetries of \S\ref{sec:positions}, we assume
\[
 \begin{gathered}
 X_i(0)=\Gamma_i,\qquad (X_i)_t(0)=0,\qquad R_{X_i}=0,\qquad \det DX_i=1,\\
 X_i-\id\in C_t^2H^{50\lambda_i+2},\qquad f_i^0\in H^{50\lambda_i+2}.
 \end{gathered}
\]

The support of $B_i$ lies in $\{3<r<5,\ |z|<1\}$, initially in
$\{3.5<r<4.5,\ |z|<1/2\}$, with $f_i(0)\ge\delta_0^{1000}/32$
on $\mathcal D_4$.
\item\label{h:low}
Assume $\|u_i\|_\infty\le1/4$ and a fixed
polynomial bound in $\delta_0^{-1}$ for $\|u_i\|_{H^1}$,
$\|f_i(0)\|_2$, $\|f_i(0)\|_{W^{1,\infty}}$.
Moreover, with $C_0$ independent of $i$ and the orders,
\begin{equation}\label{eq:bounds}
 \begin{aligned}
 \|\nabla u_i\|_\infty+\|\nabla(f_i^2)\|_\infty&\le C_0G_i
                    &&\text{on }[0,t_i+L_i],\\
 \|\nabla u_i\|_\infty&\le C_0\sqrt{G_i}&&\text{on }[t_i,t_i+L_i],\\
 \Pi_i&\le\Big(\tfrac14+\sum_{j<i}2^{-j-4}\Big)I
                    &&\text{on }[0,t_i+L_i].
 \end{aligned}
\end{equation}
\item\label{h:marker}
 At $X_i(t,y_*)$ for $t_i\le t\le t_i+L_i$,
\begin{equation}\label{eq:marker}
 \left|\frac{D_{z,r}u_i}{\sqrt{G_i}}
   +\delta_i\sqrt{G_i}(t-t_i)\,\nu_i^\perp\otimes\nu_i\right|
       +|g_i/G_i+\nu_i|\le \delta_i^{10}/2 .
\end{equation}
\item\label{h:der}
\begin{equation}\label{eq:high}
 \begin{aligned}
 \sum_{p\in\{2,\infty\}}
 \|D^{50\lambda_i}(DX_i-I,(DX_i)_t,\nabla_y f_i^0)\|_p
 &\le N_i^{50\lambda_i+1},\\
 \|\partial_z^{\lambda_i+1}(DX_i-I,(DX_i)_t,\nabla_y f_i^0)\|_\infty
 &\le N_i^{.92(\lambda_i+1)} .
 \end{aligned}
\end{equation}
\item\label{h:band}
 For every divergence-free $\mathbf v\in L^2(\R^3;\R^3)$
whose cylindrical components in these labels have axial frequencies
$|\xi_z|\le N_i$ and angular modes $|j|\le N_i$, on $[t_i,t_i+L_i]$,
\begin{equation}\label{eq:bandinput}
 L_i\|(DX_i)_t\,\mathbf v\|_2+
 L_i^2\|a(X_i)(\nabla_y(f_i^0)^2\cdot\mathbf v)\|_2
 \le\tfrac1{16}\|DX_i\,\mathbf v\|_2 .
\end{equation}

\end{enumerate}

\smallskip\noindent\textbf{Phase and initial amplitude.}
Let $X$ be the flow of the mollified velocity $\bar u$ with
$X(0)=\Gamma_i$ as in \S\ref{sec:mollification}. We take
$\chi(y)=\chi_0(K(r_y-4),Hz)$, where $0\le\chi_0\le1$ is smooth,
supported in a fixed rectangle and equal to one near the origin.
On $\mathcal D_2$ we define
\begin{equation}\label{eq:phase}
 \phi(y)=\partial_z X^z(t_i,y_*)\,z
        +\partial_{r_y}X^z(t_i,y_*)\,\frac{\sigma(r_y)}4 .
\end{equation}
We extend $\phi$ by a smooth axisymmetric cutoff in $\mathcal D_3$.
Linearity in $(z,\sigma)$ allows the rotation in \S\ref{sec:reset}.
Since $\sigma'(4)=4$, we have $\nabla_y\phi(y_*)=DX(t_i,y_*)^Te_z$,
so $k(t_i,y_*)=e_z$ by \eqref{eq:k}.

We first solve \eqref{eq:ray} at $y_*$ with $(Z,A)(0)=(0,1)$.
At the zero $t_{i+1}$ of $Z$ in Lemma~\ref{lem:return}, we set
$\nu_{i+1}=-k/|k|$. We then solve \eqref{eq:ray} throughout the
rectangle with the common initial amplitude \eqref{eq:blaunch}
computed at $y_*$. This preserves $t_{i+1}$ and ensures
$(rAk)(t_{i+1},y_*)=-G_{i+1}\nu_{i+1}$.

\smallskip\noindent\textbf{Notation for the step.}
We write $\Delta_i h=h_{i+1}-h_i$ for increments at fixed physical
points and $\Phi=\phi\circ X^{-1}$. The symbol $\poly$ denotes a
polynomial with nonnegative coefficients in
\begin{equation}\label{eq:slow}
 G_{i+1},\qquad \delta_i^{-1},\qquad 2^i .
\end{equation}
It can vary from line to line and absorb powers of $\delta_0^{-1}$.
Fix $C_0$, the polynomial in \ref{h:low}, the cutoffs and the radial
kernel $\varrho$ in \S\ref{sec:mollification}. For each pair of orders
we use one polynomial $\poly_*$, depending on these data, to dominate
all such factors.

\begin{theorem}[Iterative perturbation]\label{thm:step}
There is an $\varepsilon>0$ independent of $i$ and the orders such that
for each pair in \eqref{eq:orders} there exist $\poly_*$ and $c>0$
with the following property. Assume \ref{h:regular}--\ref{h:band} and
\begin{gather}
 \delta_i+G_i^{-1/20}(.4\delta_i)^{-12}+2^iG_{i+1}^{-14}
 \le\varepsilon,\label{eq:geotest}\\
 \poly_*\le N_i^{.001},\qquad e^{-c/\sqrt{\delta_i}}\le N_i^{-20\lambda_i},
 \qquad 66\lambda_{i+1}+28<N_i .\label{eq:smallpoly}
\end{gather}
Then the return exists and satisfies \eqref{eq:nesting}.
On $[0,U]$, $U=t_{i+1}+L_{i+1}$, \eqref{eq:mhd} admits a solution
$(u_{i+1},B_{i+1})$ with the same symmetries, $B_{i+1}=rf_{i+1}e_\theta$
and a chart as in \S\ref{sec:charts} such that
\[
 X_{i+1}(0)=\Gamma_{i+1},\quad (X_{i+1})_t(0)=0,\quad
 X_{i+1}-\id\in C_t^2H^s,\quad f_{i+1}^0\in H^s .
\]
Estimate \eqref{eq:high} holds at stage $i+1$. The magnetic support stays
in $\{3<r<5,\ |z|<1\}$ and initially expands by at most $2/K$.

The leading terms in \eqref{eq:YQ} approximate the increments uniformly
on $[0,U]\times\R^3$,
\begin{equation}\label{eq:exactleading}
 \Delta_i(g,D_xu,\Pi)=\Delta_{\rm pr}(g,D_xu,\Pi)+O(\poly N_i^{-.19}).
\end{equation}

For some $\kappa\ne0$, $\phi\circ\Gamma_i^{-1}\circ\Gamma_{i+1}
=\kappa\sigma$ on $\mathcal D_2$. Near
$\operatorname{supp}(\chi\circ X^{-1}\circ X_{i+1})$, we have
\begin{equation}\label{eq:phaseerror}
 M\|\Phi\circ X_{i+1}-\kappa\sigma\|_\infty+
 \|\nabla_y(\Phi\circ X_{i+1}-\kappa\sigma)\|_\infty
 \le\poly(K/M+N_i^{-1.113}).
\end{equation}

On $[0,U]$ we have
\begin{gather}
 \Delta_i\Pi\le 2^{-i-4}I,\qquad \Delta_i g^r\le 2^{-i-4},\label{eq:onesided}\\
 \begin{aligned}
 \|\Delta_i(u,f,B)\|_\infty+
 \|X_{i+1}\circ\Gamma_{i+1}^{-1}-X_i\circ\Gamma_i^{-1}\|_\infty
 &\le N_i^{-1.23},\\
 \|\Delta_i(u,f,B)\|_{H^1}&\le N_i^{-.98}.
 \end{aligned}\label{eq:fulllow}
\end{gather}
For $3\le d\le3+\lfloor .03(\lambda_i-8)\rfloor$,
\begin{equation}\label{eq:jointcost}
 \begin{aligned}
 &\|\Delta_i(u,f,B)\|_{C([0,\tau_i];H^d)}\\
 &\quad+M^{-.92(\lambda_{i+1}+1)}
 \big\|\partial_z^{\lambda_{i+1}+1}
 (DX_{i+1}-I,(DX_{i+1})_t,\nabla_y f_{i+1}^0)
 \big\|_{C([0,U];L^\infty)}
 \le N_i^{-.10}.
 \end{aligned}
\end{equation}
\end{theorem}
In \S\ref{sec:approximate} we construct the approximate flow.
In \S\ref{sec:trial} we correct it and choose new labels to complete
the proof. The successive maps are
\[
 X_i\xrightarrow{\text{mollify}} X
    \xrightarrow{\text{add the wave}} X^a=X\circ\Psi
    \xrightarrow{\text{correct}} X^c=X^a\circ S
    \xrightarrow{\text{relabel}} X_{i+1}.
\]

\subsection{The approximate solution}\label{sec:approximate}

\subsubsection{Linear estimates for displacements}\label{sec:map}\label{sec:linear}
For the correction we impose $w(U)=0$. For the mean we choose the
terminal value so as to keep $w(0)$ small. We treat both problems
on a general interval $[0,U]$ with $0<U\le1/4$.

Let $X,f^0$ be as in \S\ref{sec:positions} and assume
\eqref{eq:curvature} and $DX_{tt}\in L^\infty$. In the mean equation
$f^0=\bar f_i$. To allow for the dilation in \S\ref{sec:dilated},
here and in \S\ref{sec:correct} we allow any time-independent $a$
satisfying the indicated estimates.

The linear part of the perturbation is
\begin{equation}\label{eq:linear}
 \LL w=\PP\Big[(DX)^T\big(DX\,w''+2DX_t\,w'
                 -a(X)(\nabla_y(f^0)^2\cdot w)\big)\Big].
\end{equation}
Assume
\[
 |(DX,(DX)^{-1},DX_t,a(X),\nabla_y(f^0)^2)|_{d,b;\infty}
 \le\mathfrak B,\qquad \mathfrak B\ge2 .
\]

\begin{lemma}\label{lem:linear}
For divergence-free $p$ continuous in $|\cdot|_{d,b;2}$,
\[
 \LL w=p,\qquad \Div w=0,\qquad w'(0)=0,\qquad w(U)=0
\]
has a unique $C^2$ solution $w=\LL^{-1}p$ in this norm, with
\begin{equation}\label{eq:inverse}
 \sum_{j=0}^2 U^{j-2}\sup_t|\partial_t^j w|_{d,b;2}
 \le C_{d,b}\mathfrak B^{9+12(d+b)}\sup_t |p|_{d,b;2}.
\end{equation}
The inverse $\LL^{-1}$ preserves horizontal rotation and reflection symmetries
of the coefficients and data.
\end{lemma}

\begin{proof}
Let $Y=DX\,w$. By \eqref{eq:jacobiF},
\[
 Y''+(\Pi\circ X)Y
 =DX\,w''+2DX_t\,w'-a(X)\big(\nabla_y(f^0)^2\cdot w\big).
\]
For divergence-free $v,w\in H^1((0,U);L^2)$ vanishing at $U$,
integration by parts leads to the weak formulation
\begin{equation}\label{eq:form}
\int_0^U\int_{\R^3}
  \big[(DX\,v)'\cdot(DX\,w)'-DX\,v\cdot(\Pi\circ X)DX\,w\big]\dd y\dd t
=-\int_0^U\int_{\R^3}v\cdot p\dd y\dd t .
\end{equation}

We write $\|\cdot\|$ for the $L^2_tL^2$ norm. The inequalities
\[
 \|Y\|\le U\|Y'\|/\sqrt2,\qquad
 \|w\|\le\mathfrak B\|Y\|,\qquad
 \|w'\|\le\mathfrak B(\|Y'\|+\mathfrak B\|w\|)
\]
show that $\|Y'\|$ is an equivalent norm on this space.
By $DX_{tt}\in L^\infty$ and \eqref{eq:curvature}, the form in
\eqref{eq:form} is bounded and coercive. The Lax--Milgram theorem
therefore provides a unique weak solution. Taking $v=w$ yields
\[
 (1-U^2/2)\|Y'\|^2\le\|w\|\|p\| \le\mathfrak B U\|Y'\|\|p\|.
\]
Hence $\|w\|\le C\mathfrak B^2 U^2\|p\|$ and
$\|w'\|\le C\mathfrak B^4 U\|p\|$.

On solenoidal $L^2$, $Q=\PP(DX)^TDX\ge\mathfrak B^{-2}I$
is self-adjoint and $C^1$ in time. Testing \eqref{eq:form} in the
interior yields $\LL w=p$ in distributions. Thus $(Qw')'\in L^2_tL^2$
and $w'\in H^1_tL^2$. Since $DX_t(0)=0$, the boundary term at zero
reduces to $Q(0)w'(0)=0$, so $w'(0)=0$. Equation~\eqref{eq:linear}
now implies $w''\in C_tL^2$. Testing it against $w''$ yields
\[
 \|w''\|_2\le \mathfrak B^2\|p\|_2+2\mathfrak B^2\|w'\|_2
             +\mathfrak B^3\|w\|_2 .
\]
Consequently $\|w''\|\le C\mathfrak B^6\|p\|$. Substituting
$U^{-2}\|w\|_{C_tL^2}\le U^{-1}\|w'\|_{C_tL^2}
\le U^{-1/2}\|w''\|$ into the preceding pointwise inequality proves
\eqref{eq:inverse} at order zero.

For translations $T_h$, $m\in C_tL^\infty$, $v\in C_tL^2$, we have
\[
 \|(T_hm-m)v\|_2\le\|T_h(mv)-mv\|_2+\|m\|_\infty\|T_hv-v\|_2\to 0
\]
uniformly. Since $T_h$ commutes with $\PP$, the order-zero estimate
justifies successive differentiation. Applying the order-zero bound with a factor $C_{d,b}\mathfrak B^{3+9}$ per step proves \eqref{eq:inverse}.
Symmetry follows by uniqueness.
\end{proof}

\subsubsection{Choice of the terminal position for the phase average}
In the model equation $w''=p$, the conditions $w'(0)=w(U)=0$
force $w(0)=-\int_0^U(U-t)p(t)\dd t$. To keep the large forcing
after $t_i$ from determining the initial displacement, we solve
forward from $t_i$ for the low axial frequencies of $p(t)-p(t_i)$.

For $0\le t_i<U$ and $\mathbf v$ in \ref{h:band}, assume on $[t_i,U]$
\begin{equation}\label{eq:bandlin}
 (U-t_i)\|DX_t\,\mathbf v\|_2+
 (U-t_i)^2\|a(X)(\nabla_y(f^0)^2\cdot\mathbf v)\|_2
 \le \tfrac18\|DX\,\mathbf v\|_2 .
\end{equation}

\begin{lemma}\label{lem:mean}
Assume \eqref{eq:curvature}, \eqref{eq:bandlin}, $N_i>H$, $b\ge1$,
$N_i\ge d+b$. Let the coefficients and $p$ be horizontally equivariant,
$p$ continuous in $|\cdot|_{d,b;2}$. There is a linear choice of
divergence-free solution of $\LL w=\PP p$, $w'(0)=0$, satisfying for $t_i\le\tau\le U$
\begin{equation}\label{eq:earlysolve}
 \begin{aligned}
 \sum_{j=0}^2\sup_{[0,U]}|\partial_t^j w|_{d,b;2}
 &\le C_{d,b}\mathfrak B^{14+17(d+b)}
                  \sup_{[0,U]} |p|_{d,b;2},\\
 \sum_{j=0}^2\sup_{[0,\tau]}|\partial_t^j w|_{d,1;2}
 &\le C_{d,b}\mathfrak B^{14+17(d+b)}
        \bigg(\sup_{[0,\tau]}|p|_{d,1;2}+
       (H/N_i)^{b-1}\sup_{[0,U]}|p|_{d,b;2}\bigg)
 \end{aligned}
\end{equation}
where $w,w',w''$ are continuous in time in the indicated norms.
\end{lemma}

\begin{proof}
Let $P_i$ project onto $|\xi_z|\le N_i$.
Set $p_0(t)=p(\min\{t,t_i\})$. On $[t_i,U]$ we solve
\[
 P_i\LL w_c=P_i\PP(p(t)-p(t_i)),\qquad
 w_c(t_i)=w_c'(t_i)=0
\]
on solenoidal fields in $\operatorname{ran}P_i$.
The leading coefficient $P_i Q$ has quadratic form
$\|DX\,v\|_2^2\ge\mathfrak B^{-2}\|v\|_2^2$, so the ODE has a
unique equivariant solution. Continuous dependence on this band
justifies difference quotients as in Lemma~\ref{lem:linear}.

Let $L=U-t_i$. For any admissible $\mathbf v\ne0$,
\eqref{eq:bandlin} implies
$|\partial_t\log\|DX(t)\mathbf v\|_2|\le1/(8L)$.
Since $w_c(t_i)=w_c'(t_i)=0$, we have
$w_c'(t)=\int_{t_i}^t w_c''(s)\dd s$ and
$w_c(t)=\int_{t_i}^t(t-s)w_c''(s)\dd s$.
Applying \eqref{eq:bandlin} to $w_c''(s)$ at time $t\le\tau$, we obtain
\[
 \|2DX_t w_c'-a(X)(\nabla_y(f^0)^2\cdot w_c)\|_2
 \le\frac1{4L}\int_{t_i}^t\|DX(t)w_c''(s)\|_2\dd s
 \le\tfrac14 e^{1/8}\sup_{t_i\le s\le\tau}\|DX(s)w_c''(s)\|_2 .
\]
Testing with $w_c''$ we obtain
$\sup_{[t_i,\tau]}\|w_c''\|_2\le2\mathfrak B^2
\sup_{[t_i,\tau]}\|p(t)-p(t_i)\|_2$.
The derivative $\partial_y^\alpha\partial_z^l w_c''$ retains axial
frequencies $|\xi_z|\le N_i$ and has angular modes $|j|\le|\alpha|\le N_i$.
Applying the same estimate to the differentiated equation and iterating
over the lower derivatives in the commutators, we obtain for $1\le b'\le b$
\[
 \sum_{j=0}^2\sup_{[0,\tau]}|\partial_t^j w_c|_{d,b';2}
 \le C_{d,b}\mathfrak B^{2+5(d+b')}\sup_{[0,\tau]}|p|_{d,b';2}.
\]
The zero extension through $t_i$ is $C^2$ since $w_c''(t_i)=0$. Set
\begin{equation}\label{eq:freechoice}
 w=w_c+\LL^{-1}(\PP p-\LL w_c).
\end{equation}
Then $\LL w=\PP p$, $w'(0)=0$ and $w(U)=w_c(U)$.
The remaining forcing $q=\PP(p-p_0)-\LL w_c$ satisfies $P_iq=0$.
Plancherel's identity therefore implies
\[
 |q|_{d,1;2}\le (H/N_i)^{b-1}|q|_{d,b;2}.
\]
In \eqref{eq:freechoice} we have $\PP p-\LL w_c=\PP p_0+q$.
Since $p_0$ uses only values of $p$ up to $t_i$, applying
\eqref{eq:inverse} at $(d,b)$ and $(d,1)$ proves \eqref{eq:earlysolve}.
\end{proof}

\subsubsection{Mollification of the preceding solution}\label{sec:mollification}
We mollify $u_i(t)$ and $f_i(0)$ in physical coordinates and then
transport the smoothed scalar by the new flow. The only residual is in
the momentum equation. We first estimate the deformation using
\ref{h:regular}, \ref{h:low} and \ref{h:der} alone, so the estimate
also applies to the first solution before we verify \ref{h:band}.

\begin{lemma}\label{lem:forcebound}
We have
\begin{equation}\label{eq:deform}
 \begin{aligned}
 \|DX_i\|_\infty+\|(DX_i)^{-1}\|_\infty&\le C(1+G_i),\\
 \|(DX_i-I,(DX_i)_t,\nabla_y f_i^0)\|_p&\le\poly,
      \qquad p=2,\infty,
 \end{aligned}
\end{equation}
and moreover, for $0\le j\le50\lambda_i$ and $p=2,\infty$,
\begin{equation}\label{eq:physorder}
 \begin{aligned}
 \|D^j(DX_i-I,(DX_i)_t,\nabla_y f_i^0)\|_p
   +\|D^j\nabla_x(u_i,f_i)\|_p&\le\poly N_i^{(1+1/(50\lambda_i))j},\\
 \|(u_i)_t\|_{H^{50\lambda_i}}&\le\poly N_i^{50\lambda_i+1}.
 \end{aligned}
\end{equation}
\end{lemma}
\begin{proof}
Let $F(t,x)=X_i(t,\Gamma_i^{-1}(x))$ and $q(t)=|D_xF(t,x)v|$ for
$|v|=1$. Since $F(0)=\id$, $F_t(0)=0$ and $\Pi_i\le I$,
convexity of the norm and \eqref{eq:jacobiF} imply
\[
 q''+q\ge-\|a\|_\infty|\partial_v(f_i(0,x)^2)|,\qquad
 q(0)=1,\quad q'(0)=0 .
\]
By transport, $\partial_v(f_i(0,x)^2)=
\nabla_x(f_i^2)(t,F(t,x))\cdot D_xF(t,x)v$. Integrating the
differential inequality against $\sin(t-s)\ge0$ for $0\le s\le t$ yields
\[
 \cos t\le q(t)+(1-\cos t)\|a\|_\infty|\partial_v(f_i(0,x)^2)|
 \le (1+C\|\nabla_x(f_i^2)(t)\|_\infty)q(t).
\]
Outside the initial magnetic support, $q(t)\ge\cos t$ for every
unit vector $v$. Since $\det D_xF=1$, the largest singular value is
at most $(\cos t)^{-2}$. On the support, the angular stretch is
$r(t)/r(0)\approx1$. The two meridional singular values
$\mu_1\le\mu_2$ therefore satisfy
\[
 \mu_1\ge\frac{c}{1+G_i},\qquad
 \mu_1\mu_2=\frac{r(0)}{r(t)},\qquad
 \mu_2\le C(1+G_i).
\]
Using $X_i=F\circ\Gamma_i$ and the chart estimates in
\S\ref{sec:charts}, we conclude that
\[
 \|DX_i\|_\infty+\|(DX_i)^{-1}\|_\infty
 \le C\big(\|D_xF\|_\infty+\|(D_xF)^{-1}\|_\infty\big)
 \le C'(1+G_i).
\]

For $p=2,\infty$, volume preservation, \ref{h:low} and the compact
support of the initial scalar imply
\[
 \begin{aligned}
 \|(DX_i)_t\|_p
 &\le\|D_xu_i\|_p\|DX_i\|_\infty\le\poly,\\
 \|DX_i(t)-I\|_p
 &\le\|D\Gamma_i-I\|_p+\int_0^t\|(DX_i)_t(s)\|_p\dd s\le\poly,\\
 \|\nabla_y f_i^0\|_p
 &\le\|D\Gamma_i\|_\infty\|\nabla_x f_i(0)\|_p\le\poly .
 \end{aligned}
\]
This proves \eqref{eq:deform}. For $n=50\lambda_i$ and
$0\le j\le n$, interpolation with \eqref{eq:high} yields
\[
 \|D^j(DX_i-I,(DX_i)_t,\nabla_y f_i^0)\|_p
 \le\poly\,(N_i^{n+1})^{j/n}=\poly N_i^{(1+1/n)j}.
\]
The same estimate holds for $D^j\nabla_x(u_i,f_i)$, since
\[
 D_xu_i\circ X_i=(DX_i)_t(DX_i)^{-1},\qquad
 \nabla_x f_i\circ X_i=(DX_i)^{-T}\nabla_y f_i^0 .
\]
Indeed, each physical derivative acts in the labels by
$(DX_i)^{-T}\nabla_y$, and $(DX_i)^{-1}=(\cof DX_i)^T$.
In each product the derivative orders sum to $j$. For $p=2$ we
estimate one differentiated factor in $L^2$ and the others in
$L^\infty$. Applying the same product estimate to the projected
momentum equation, we obtain
\[
 \|(u_i)_t\|_{H^n}
 =\|\PP_x(af_i^2+u_i\cdot\nabla u_i)\|_{H^n}
 \le\poly N_i^{(1+1/n)n}=\poly N_i^{n+1}.\qedhere
\]
\end{proof}

\smallskip\noindent\textbf{Low-order estimates for mollification.}
Let $n=50\lambda_i$ and let $\varrho$ be a smooth radial function of
integral one supported in the unit ball. For $h_j=j/(n+1)$, define
\[
 \eta^{(n)}(x)=\sum_{j=1}^{n}(-1)^{j-1}\binom nj h_j^{-3}\varrho(x/h_j),
 \qquad \eta_K(x)=K^3\eta^{(n)}(Kx).
\]
The $n$th finite difference of a polynomial of degree less than $n$
vanishes. Applying this identity to $j^{|\alpha|}$ shows that
\[
 \int_{\R^3}\eta^{(n)}(x)\dd x=1,\qquad
 \int_{\R^3}x^\alpha\eta^{(n)}(x)\dd x=0,
 \quad 1\leq|\alpha|<n.
\]
The kernel $\eta_K$ is supported in $|x|\le K^{-1}$. We set
\[
 \bar u(t)=\eta_K*u_i(t),\qquad \bar f(0)=\eta_K*f_i(0),\qquad
 X_t=\bar u\circ X,\qquad X(0)=\Gamma_i .
\]
Transport along $X$ determines
$\bar f(t,X(t,y))=\bar f_i(y)=\bar f(0,\Gamma_i(y))$.
We denote the corresponding fields by $\bar g$ and $\bar\Pi$.
The powers of $N_i$ in the next estimates follow from
\begin{equation}\label{eq:mollification-scale}
 N_i^{50\lambda_i+1}K^{-50\lambda_i}=N_i^{1-2\lambda_i},
 \qquad K^3 N_i^{1-2\lambda_i}=N_i^{4.12-2\lambda_i}.
\end{equation}

\begin{lemma}\label{lem:mollification-low}
The change of labels satisfies
\begin{equation}\label{eq:mollified-labels}
 \begin{aligned}
 \|X_i^{-1}\circ X-\id\|_2
   +K^{-1}\|D(X_i^{-1}\circ X)-I\|_2
       &\le\poly N_i^{1-2\lambda_i},\\
 \|X_i^{-1}\circ X-\id\|_\infty
   +K^{-1}\|D(X_i^{-1}\circ X)-I\|_\infty
       &\le\poly K^2 N_i^{1-2\lambda_i}.
 \end{aligned}
\end{equation}
In addition, we have
\begin{equation}\label{eq:mollification-error}
 \begin{aligned}
 \|(\bar u-u_i,\bar f-f_i)\|_{C^1\cap H^1}
       +\|\bar\Pi-\Pi_i\|_\infty&\le\poly N_i^{4.12-2\lambda_i},\\
 \|(DX-DX_i,DX_t-(DX_i)_t,\nabla_y(\bar f_i-f_i^0))\|_\infty+K\|X-X_i\|_\infty&\le\poly N_i^{4.12-2\lambda_i},\\
 \|R_X\|_2&\le\poly N_i^{1-2\lambda_i}.
 \end{aligned}
\end{equation}
\end{lemma}
\begin{proof}
Let $\varepsilon=N_i^{1-2\lambda_i}$ and $e_u=\bar u-u_i$.
By the moment identities and Taylor's formula,
$|1-\widehat{\eta^{(n)}}(\xi/K)|\le C_n\min\{1,(|\xi|/K)^n\}$.
Thus for $0\le j\le n$, Plancherel's identity implies
\[
 \|D^j(\eta_K*v-v)\|_2\le C_n K^{j-n}\|D^nv\|_2 .
\]
Applying this estimate to the fields in \eqref{eq:physorder}, we obtain
\[
 \|D^j(e_u,\nabla e_u,\partial_t e_u,
             (\bar f-f_i)(0),\nabla(\bar f-f_i)(0))\|_2
 \le\poly K^j\varepsilon.
\]
For $j\le n-2$, Sobolev embedding yields the corresponding $L^\infty$
estimate with $\poly K^{j+2}\varepsilon$ on the right.

Differentiating $X_i\circ Y=X$ with $Y=X_i^{-1}\circ X$ cancels
the transport by $u_i$. In the original labels we obtain
\[
 Y_t=v\circ Y,\qquad Y(0)=\id,\qquad
 v=(DX_i)^{-1}(e_u\circ X_i).
\]
By \eqref{eq:deform}--\eqref{eq:physorder},
$\|D[(DX_i)^{-1}]\|_\infty\le\poly N_i^{1+1/n}\le\poly K$.
The chain rule and $\det DX_i=1$ therefore imply
\[
 \begin{aligned}
 \|v\|_p+K^{-1}\|Dv\|_p
 &\le\poly\big(\|e_u\|_p+K^{-1}\|D e_u\|_p\big)\\
 &\le\poly\begin{cases}
   \varepsilon,&p=2,\\
   K^2\varepsilon,&p=\infty .
 \end{cases}
 \end{aligned}
\]
Since $\partial_t DY=(Dv\circ Y)DY$, we have
$\|DY\|_\infty\le\exp(\poly K^3\varepsilon)\le2$ by
\eqref{eq:mollification-scale} and \eqref{eq:smallpoly}.
Using $\det DY=1$ and integrating in time, we conclude that
\[
 \|Y(t)-\id\|_p+K^{-1}\|DY(t)-I\|_p
 \le\int_0^t\big(\|v(s)\|_p+2K^{-1}\|Dv(s)\|_p\big)\dd s ,
\]
which proves \eqref{eq:mollified-labels}.

For $h=X_i$ or $f_i^0$, the mean value theorem and
\eqref{eq:physorder} imply
\[
 \begin{aligned}
 |h\circ Y-h|&\le\poly|Y-\id|,\\
 |D(h\circ Y-h)|
 &\le |Dh\circ Y|\,|DY-I|+|Dh\circ Y-Dh|\\
 &\le\poly\big(|DY-I|+K|Y-\id|\big).
 \end{aligned}
\]
For $h=X_i$ this controls $X-X_i$ and its derivative. Since
$DX_t=(D_x\bar u\circ X)DX$, we also have
\[
 \begin{aligned}
 \|DX_t-(DX_i)_t\|_\infty
 &\le\poly\big(\|D_x e_u\|_\infty+K\|X-X_i\|_\infty
                       +\|DX-DX_i\|_\infty\big)
 \le\poly K^3\varepsilon .
 \end{aligned}
\]
For the scalar we use
\[
 (\bar f-f_i)\circ X
 =(\bar f-f_i)(0)\circ\Gamma_i+f_i^0-f_i^0\circ Y .
\]
Since $X$ preserves volume and $\|(DX)^{-1}\|_\infty\le\poly$,
the preceding estimates with $h=f_i^0$ yield
\[
 \|(\bar f-f_i,\bar f^2-f_i^2)\|_2\le\poly\varepsilon,\qquad
 \|(\bar f-f_i,\bar f^2-f_i^2)\|_{C^1\cap H^1}\le\poly K^3\varepsilon .
\]
Here we used $\bar f^2-f_i^2=(\bar f+f_i)(\bar f-f_i)$ and
$\|\bar f+f_i\|_{C^1}\le\poly$.

At a fixed physical point the change in the sum of the acceleration
and the magnetic force term is
\[
 F=\partial_t e_u+(D_x e_u)\bar u+(D_xu_i)e_u+a(\bar f^2-f_i^2).
\]
The estimates above imply $\|F\|_2\le\poly\varepsilon$ and
$\|F\|_{C^1}\le\poly K^3\varepsilon$. The original sum is a gradient,
so Lemma~\ref{lem:pull} implies
\[
 R_X=\PP\big[(DX)^T(F\circ X)\big],\qquad
 \|R_X\|_2\le\|DX\|_\infty\|F\|_2\le\poly\varepsilon .
\]
Finally, by \eqref{eq:pi},
\begin{equation}\label{eq:mollified-tensor}
 \bar\Pi-\Pi_i=-D_xF+(\bar f^2-f_i^2)D_xa ,
\end{equation}
so $\|\bar\Pi-\Pi_i\|_\infty\le\poly K^3\varepsilon$.
This proves \eqref{eq:mollification-error} by \eqref{eq:mollification-scale}.
\end{proof}

\smallskip\noindent\textbf{High derivatives and the axial scale.}
Although we mollify at the same scale $K^{-1}$ in all directions,
the second estimate in \eqref{eq:high} allows us to retain the smaller
axial frequency $H<N_i$ needed in \eqref{eq:earlysolve}.

\begin{lemma}\label{lem:mollification-high}
For every integer $j\ge0$ and $p=2,\infty$,
\begin{equation}\label{eq:slowhigh}
 \|D^j(DX-I,DX_t,\nabla_y \bar f_i)\|_p+\|D^jR_X\|_2\le\poly K^j .
\end{equation}
At frequency $M$ the residual satisfies
\begin{equation}\label{eq:mollified-residual}
 |R_X|_{s+1,0;2}^{M,M}\le\poly N_i^{1-2\lambda_i}.
\end{equation}
For every integer $d\ge0$,
\begin{equation}\label{eq:mollified-axial}
 |(DX,(DX)^{-1},DX_t,a(X),\nabla_y \bar f_i,\nabla_y(\bar f_i)^2)|_{d,\lambda_i+1;\infty}
 \le\poly .
\end{equation}
On $|r_y-4|\le C/K$, $|z|\le C/H$, the cylindrical components
of these fields differ from their values at $y_*$ by at most
$\poly N_i^{-.02}$.
\end{lemma}

\begin{proof}
Let $n=50\lambda_i$. By \ref{h:low} and the projected momentum equation,
$\|(u_i)_t\|_2\le\poly$. Differentiating the convolution kernel and
using $\|D^j\eta_K\|_1\le C_{j,n}K^j$, we obtain, for $q=2,\infty$,
\[
 \|D^j\nabla_x(\bar u,\bar f(0))\|_q+\|D^j\bar u_t\|_2\le\poly K^j .
\]
The chain rule for $\bar f_i=\bar f(0)\circ\Gamma_i$ and the uniform
chart estimates imply $\|D^j\nabla_y\bar f_i\|_q\le\poly K^j$.
For the flow, Lemmas~\ref{lem:forcebound} and~\ref{lem:mollification-low}
imply $\|DX\|_\infty+\|(DX)^{-1}\|_\infty\le\poly$.
Since $\det DX=1$,
\[
 \|DX_t\|_q\le\|D_x\bar u\|_q\|DX\|_\infty\le\poly,\qquad
 \|DX(t)-I\|_q\le\|D\Gamma_i-I\|_q+\int_0^t\|DX_t(v)\|_q\dd v\le\poly .
\]

For $j\ge1$, the equation for $D^{j+1}X$ has linear part
$(D_x\bar u\circ X)D^{j+1}X$ and propagator $DX(t)(DX(v))^{-1}$.
Each remaining term has $2\le p\le j+1$ factors involving derivatives
of $X$, of orders $\alpha_l\ge1$ with $\sum_l\alpha_l=j+1$.
By induction on $j$,
\[
 \|D_x^p\bar u\circ X\|_q\prod_{l=1}^p\|D^{\alpha_l}X\|_\infty
 \le\poly K^{p-1+\sum_l(\alpha_l-1)}=\poly K^j .
\]
The propagator has norm at most $\poly$. Integration from
$D^{j+1}\Gamma_i$ and substitution in the differentiated flow
equation therefore yield
$\|D^{j+1}X\|_q+\|D^{j+1}X_t\|_q\le\poly K^j$.

Since $X_{tt}=(\bar u_t+\bar u\cdot\nabla_x\bar u)\circ X$,
the same chain rule with one factor in $L^2$ yields
\[
 \|D^j X_{tt}\|_2+\|D^j(a(X)(\bar f_i)^2)\|_2\le\poly K^j .
\]
For the magnetic term we use $\|\bar f_i\|_2\le\poly$ and the
estimates for $\nabla_y\bar f_i$ above. The projection in
\eqref{eq:defR} commutes with derivatives, so
\[
 \|D^jR_X\|_2
 \le C_j\sum_{h=0}^j\|D^h DX\|_\infty
          \|D^{j-h}(X_{tt}+a(X)(\bar f_i)^2)\|_2
 \le\poly K^j .
\]
This proves \eqref{eq:slowhigh}. Interpolating between
\eqref{eq:mollification-error} at order zero and \eqref{eq:slowhigh}
at order $s+1$, we obtain
\[
 |R_X|_{s+1,0;2}^{M,M}
 \le\poly\big(N_i^{1-2\lambda_i}+(K/M)^{s+1}\big)
 \le\poly N_i^{1-2\lambda_i},
\]
since $K/M\le N_i^{-.358}$ and $s+1\ge50\lambda_i+11$.

For $0\le l\le\lambda_i+1$, interpolation in \eqref{eq:high} yields
$\|\partial_z^l(DX_i-I,(DX_i)_t,\nabla_y f_i^0)\|_\infty\le\poly N_i^{.92l}$.
For the difference between this triple and its mollified counterpart,
we interpolate \eqref{eq:mollification-error} with the estimates
at order $50\lambda_i$ in \eqref{eq:high} and \eqref{eq:slowhigh}.
After division by $N_i^{.92l}$ the resulting estimate is
\[
 \poly N_i^{.12l}(N_i^{4.12-2\lambda_i})^{1-l/(50\lambda_i)}
 \le\poly N_i^{.12(\lambda_i+1)+2.06-\lambda_i}\le\poly .
\]
Thus the mollified triple retains the axial factor $N_i^{.92l}$.
For fixed $l$ and $j\ge1$, interpolation between ordinary orders
zero and $6j$ yields
\[
 \|D^j\partial_z^l(DX-I,DX_t,\nabla_y \bar f_i)\|_\infty
 \le\poly(N_i^{.92l})^{5/6}(K^{6j+l})^{1/6}=\poly K^jH^l ,
\]
since $(5\cdot .92+1.04)/6=.94$. Cofactors, products and the chain rule now yield \eqref{eq:mollified-axial}.

To estimate the variation across the rectangle, we first compare the
original fields at the two labels along radial and axial segments.
The radial derivative costs at most $\poly N_i^{1+1/(50\lambda_i)}$ by
\eqref{eq:physorder}, and the axial derivative costs at most
$\poly N_i^{.92}$. Adding the mollification errors at both endpoints
and using $\lambda_i\ge8$, we obtain
\[
 \poly\left(\frac{N_i^{1+1/(50\lambda_i)}}K+
             \frac{N_i^{.92}}H+N_i^{4.12-2\lambda_i}\right)
 \le\poly N_i^{-.02} .
\]
The same estimate holds for the inverse, $a(X)$ and
$\nabla_y(\bar f_i)^2$ by the identities used above.
\end{proof}

\begin{corollary}\label{cor:mollified}
For $t_i<U\le t_i+L_i$ the mollified flow satisfies
\eqref{eq:curvature}, \eqref{eq:bandlin}, \eqref{eq:rayinput}
and $\bar f_i\ge\delta_0^{1000}/64$ on $\mathcal D_2$.
\end{corollary}
\begin{proof}
Since $u_i(0)=0$, we have $DX_t(0)=0$. By \eqref{eq:bounds}
and \eqref{eq:mollification-error},
$\sym\bar\Pi\le(3/8+\poly N_i^{4.12-2\lambda_i})I\le I$.
For $y\in\mathcal D_2$, $\Gamma_i(y)\in\mathcal D_2\subset\mathcal D_4$.
Hence \ref{h:regular} and \eqref{eq:mollification-error} imply
\[
 \bar f_i(y)\ge f_i^0(y)-\poly N_i^{4.12-2\lambda_i}
 \ge\delta_0^{1000}/64 .
\]
Since $U-t_i\le L_i$, the total error in replacing the fields on
both sides of \eqref{eq:bandinput} is at most
$\poly N_i^{4.12-2\lambda_i}\|\mathbf v\|_2
\le\|DX\,\mathbf v\|_2/16$. This proves \eqref{eq:bandlin}.
By \eqref{eq:physorder} and the estimate for $X-X_i$, the change
in the left side of \eqref{eq:marker}, including the change of
particle position, is at most
\[
 \poly N_i^{4.12-2\lambda_i}
 (1+N_i^{1+1/(50\lambda_i)}/K)\le\delta_i^{10}/2 .
\]
Combining this with \ref{h:marker} proves \eqref{eq:rayinput}.
\end{proof}

\subsubsection{Localization of the principal oscillation}\label{sec:localization}
Let $\mathcal R$ denote a fixed enlargement of the rectangle supporting
$\chi$ in the $(r_y,z)$ plane, with all azimuths included.
By \eqref{eq:widths}, $\mathcal R\subset\mathcal D_1$. Its image stays
in $3<r<5$ since $\Gamma_i$ preserves $\mathcal D_1$,
$t_i+L_i\le1/4$ and $\|\bar u\|_\infty\le1/4+\poly N_i^{4.12-2\lambda_i}$.
By \eqref{eq:phase}, the radial component of $\nabla_y\phi$ on
$\mathcal R$ differs from its value at $y_*$ by the factor $r_y/4$,
while the axial component is constant. In particular,
$|\nabla_y\phi|\approx|DX(t_i,y_*)^T e_z|$. By \eqref{eq:k},
\eqref{eq:deform} and \eqref{eq:mollification-error},
\[
 |k|+|k|^{-1}+|\nabla_y\phi|+|\nabla_y\phi|^{-1}\le\poly
 \qquad\text{on }\mathcal R .
\]

Corollary~\ref{cor:mollified} and \eqref{eq:bounds} imply the
hypotheses of \S\ref{sec:wave} along $X(t,y_*)$, with $\poly$
as in \eqref{eq:slow}. In particular, \eqref{eq:geotest} implies
$G_i^{-1/2}\le\delta_i^2$. Lemma~\ref{lem:return} determines
$t_{i+1},\delta_{i+1}$ and $U$ with \eqref{eq:nesting}.
Since $G_i^{-1/20}\le(.4\delta_i)^2\le\delta_{i+1}^2$,
Proposition~\ref{prop:persistence} applies.

To compare the amplitudes on $\mathcal R$ with those at $y_*$,
we write \eqref{eq:ray} as $\dot h=\mathcal A h$, where
\[
 h=\binom{Z}{A},\qquad
 \mathcal A(t,y)=
 \begin{pmatrix}
 0&k_z\\
 r^2(\ell\cdot\nabla_y(\bar f_i)^2)/|k|^2&0
 \end{pmatrix},\qquad
 \mathcal A_*(t)=\mathcal A(t,y_*).
\]

\begin{lemma}
\label{lem:weighted}
Let $d_*$ be the weight of Lemma~\ref{lem:d}. For $p=2,\infty$,
let $\|\cdot\|$ denote $L^p(\mathcal R)$ or the norm
\eqref{eq:norms} on $\mathcal R$ with scales $K,H$, $d\ge0$ and
$0\le b\le\lambda_i+1$. For any pair $h$ of class $C^1$ in time
in this norm,
\begin{equation}\label{eq:weighted}
 \sup_{0\le t\le U}\frac{\|h(t)\|}{d_*(t)}
 \le\poly\left(\frac{\|h(0)\|}{d_*(0)}
  +\int_0^U\frac{\|(\dot h-\mathcal A h)(v)\|}{d_*(v)}\dd v\right).
\end{equation}
For the solution with data \eqref{eq:blaunch}, before multiplication
by $\chi\psi_m'$, the direction $n$ and the coefficients
$rAk$, $rZ$ and $rAk_r-2rZ\,n\cdot(D_{z,r}\bar u)n^\perp$
differ from their values at $y_*$ by at most $\poly N_i^{-.02}$
in cylindrical components.
\end{lemma}
\begin{proof}
By Lemma~\ref{lem:mollification-high}, \eqref{eq:k} and
\eqref{eq:phase}, uniformly for $0\le t\le U$,
\[
 |\mathcal A|_{d,b;\infty}^{K,H}\le\poly,\qquad
 \|\mathcal A-\mathcal A_*\|_{L^\infty(\mathcal R)}
 \le\poly N_i^{-.02}.
\]
Writing $F=\dot h-\mathcal A h$ and using the propagator of
Lemma~\ref{lem:d}, we obtain
\[
 h(t)=\mathcal S_*(t,0)h(0)+
 \int_0^t\mathcal S_*(t,v)
       \big[F+(\mathcal A-\mathcal A_*)h\big](v)\dd v .
\]
After division by $d_*(t)$, the last term involving $h$ contributes
at most
\[
 \poly N_i^{-.02}\sup_{0\le v\le U}
       \frac{\|h(v)\|_{L^p(\mathcal R)}}{d_*(v)} .
\]
By \eqref{eq:smallpoly} we can absorb this term on the left.
This proves \eqref{eq:weighted} in $L^p$.

For $D_{\alpha,l}=K^{-|\alpha|}H^{-l}\partial_y^\alpha\partial_z^l$,
the differentiated equation is
\[
 (\partial_t-\mathcal A)D_{\alpha,l}h
 =D_{\alpha,l}F+[D_{\alpha,l},\mathcal A]h .
\]
Every term of the commutator contains a scaled derivative of
$\mathcal A$ and a derivative of $h$ of order less than $|\alpha|+l$.
Since $d_*$ is independent of $y$, induction on $|\alpha|+l$ proves
the scaled estimate. Derivatives in the independent phase variable
$\zeta$ commute with the equation.

For the data \eqref{eq:blaunch}, let $h_*(t)=h(t,y_*)$.
The difference satisfies
\[
 (\partial_t-\mathcal A)(h-h_*)=(\mathcal A-\mathcal A_*)h_*,
 \qquad (h-h_*)(0)=0 .
\]
By \eqref{eq:normalized} and the estimates following it,
$|h_*(v)|\le\poly\,d_*(v)/d_*(t_{i+1})$.
Applying \eqref{eq:weighted} in $L^\infty$ and then \eqref{eq:weight},
we obtain
\[
 \|h(t)-h_*(t)\|_{L^\infty(\mathcal R)}
 \le\poly N_i^{-.02}\frac{d_*(t)}{d_*(t_{i+1})}
 \le\poly N_i^{-.02} .
\]
The same variation estimate holds for $r$, $k$, $n$ and
$D_{z,r}\bar u$ by \eqref{eq:k}, \eqref{eq:phase},
$D_x\bar u\circ X=DX_t(DX)^{-1}$ and Lemma~\ref{lem:mollification-high}.
Substitution in the three coefficients proves the last assertion.
\end{proof}

At $y_*$, the estimates following \eqref{eq:normalized} control
both coefficients through $\tau_i$, and Lemma~\ref{lem:return}
controls their signs thereafter. Lemma~\ref{lem:weighted} transfers
these estimates to $\mathcal R$. Writing $s_+=\max\{s,0\}$, we obtain
before applying the cutoff
\begin{equation}\label{eq:twosigns}
 \begin{aligned}
 (rAk_r)_++\big(rAk_r-2rZ\,n\cdot(D_{z,r}\bar u)n^\perp\big)_+
 &\le\poly\big(N_i^{-.02}+e^{-c/\sqrt{\delta_i}}\big),\\
 r|A|\,|k|+|rZ|&\le C G_{i+1},\\
 \big|rAk_r-2rZ\,n\cdot(D_{z,r}\bar u)n^\perp\big|
 &\le C(1+G_i)G_{i+1} .
 \end{aligned}
\end{equation}
On $[t_{i+1},U]$, Proposition~\ref{prop:persistence} and
Lemma~\ref{lem:weighted} also imply $|rZ|\le C\sqrt{G_{i+1}}$
throughout $\mathcal R$, with $C$ independent of $C_0$ once the
variation is at most one.

\subsubsection{The relative flow and the finite expansion}\label{sec:profiles}
For $\zeta\in\T$, denote the phase average and restriction by
\[
 \av v(t,y)=\frac1{2\pi}\int_\T v(t,y,\zeta)\dd\zeta,\qquad
 v^\sharp(t,y)=v(t,y,M\phi(y)).
\]
We take the average before restricting to $\zeta=M\phi(y)$. By the
chain rule,
$\nabla_y(v^\sharp)=(\nabla_y v+M\nabla_y\phi\,\partial_\zeta v)^\sharp$.

\smallskip\noindent\textbf{The relative flow in the original labels.}
Let $\Div_y V^\sharp=0$. To approximate $f^a\circ X$ by
$\bar f_i+\rho^\sharp$, we transport the initial value exactly along $X^a$,
\begin{equation}\label{eq:relative}
 \begin{aligned}
 \Psi_t&=V^\sharp(t,\Psi),& \Psi(0)&=\id,\\
 X^a&=X\circ\Psi,& f^a\circ X^a&=\bar f_i+\rho^\sharp(0).
 \end{aligned}
\end{equation}
Both maps preserve volume. At $x=X(t,y)$,
\begin{equation}\label{eq:accel}
 \begin{aligned}
 X_t^a\circ\Psi^{-1}-X_t&=DX\,V^\sharp,\\
 X^a_{tt}\circ\Psi^{-1}-X_{tt}
 &=DX\,\partial_t V^\sharp+2DX_t\,V^\sharp
                  +(V^\sharp\cdot\nabla_y)(DX\,V^\sharp).
 \end{aligned}
\end{equation}
We choose the profiles so that the coefficients of $\mathcal E_f$
and $\mathcal E_v$ through degree $J$ vanish in the equations
\begin{equation}\label{eq:sampledeqs}
 \begin{aligned}
 &\partial_t\rho^\sharp+V^\sharp\cdot\nabla_y(\bar f_i+\rho^\sharp)
          =\mathcal E_f,\\
 &(DX)^T\big[X^a_{tt}\circ\Psi^{-1}-X_{tt}
                   +a(X)(2\bar f_i+\rho^\sharp)\rho^\sharp\big]
                     -\mathcal E_v\in\ker\PP .
 \end{aligned}
\end{equation}
Integrating the first equation along $\Psi$, we obtain
\begin{equation}\label{eq:rooterr}
 (f^a\circ X-\bar f_i-\rho^\sharp)(t,\Psi(t,y))
 =-\int_0^t\mathcal E_f(v,\Psi(v,y))\dd v .
\end{equation}
By \eqref{eq:defR}, Lemma~\ref{lem:pull} and \eqref{eq:accel},
\begin{equation}\label{eq:resid}
 \begin{aligned}
 R_{X^a}=\PP\Big[(D\Psi)^T\Big(&R_X+\mathcal E_v\\
   &+(DX)^T a(X)\big((f^a\circ X)^2-(\bar f_i+\rho^\sharp)^2\big)
                                      \Big)\circ\Psi\Big].
 \end{aligned}
\end{equation}
Here $\Psi$ acts on the whole sum.

\smallskip\noindent\textbf{A divergence-free finite expansion.}
Take solenoidal means $W_j$ and mean-zero stream functions $s_j$.
On the annulus $\nabla_y\theta$ is single valued and curl free. Set
\begin{equation}\label{eq:profiles}
 \begin{aligned}
 V_j&=W_j'+\curl_y(-s_{j-1}\nabla_y\theta)
               +\ell\partial_\zeta s_j,\qquad 1\leq j\leq J,\\
 V_{J+1}&=\curl_y(-s_J\nabla_y\theta),\\
 V&=\sum_{j=1}^{J+1} M^{-j} V_j,\qquad
 \rho=\sum_{j=1}^J M^{-j}\rho_j .
 \end{aligned}
\end{equation}
Here $s_0=W_1=W_{J+1}=\av{\rho_1}=0$. The last curl completes the identity
\[
 V^\sharp=\sum_{j=1}^J M^{-j}
 \left[W_j'+M^{-1}\curl_y(-s_j^\sharp\nabla_y\theta)\right].
\]
Thus $\Div_y V^\sharp=0$. For $1\le j\le J$,
\begin{equation}\label{eq:divprofile}
 \begin{aligned}
 \nabla_y\phi\cdot V_1&=0,\qquad \Div_y V_{J+1}=0,\\
 \nabla_y\phi\cdot V_{j+1}&=\nabla_y\phi\cdot W_{j+1}'
                                      -\ell\cdot\nabla_y s_j,\\
 \Div_y V_j+\partial_\zeta(\nabla_y\phi\cdot V_{j+1})&=0 .
 \end{aligned}
\end{equation}
Here $\Div\ell=0$ and
$\nabla_y\phi\cdot\curl_y(-s_j\nabla_y\theta)=-\ell\cdot\nabla_y s_j$.

Write $(\cdot)_j$ for the coefficient of $M^{-j}$.
For $v=\sum_{l\ge1} M^{-l}v_l$, we expand
$V^\sharp\cdot\nabla_y v^\sharp$ before restriction.
Since $\nabla_y\phi\cdot V_1=0$, the term containing $v_j$ vanishes
and \eqref{eq:divprofile} yields
\begin{equation}\label{eq:fluxprofile}
 \begin{aligned}
 &\quad\big((V\cdot\nabla_y)v+M(\nabla_y\phi\cdot V)\partial_\zeta v\big)_j\\
 &=\Div_y(v\otimes V)_j
             +\partial_\zeta\big(v(\nabla_y\phi\cdot V)\big)_{j+1}\\
 &=\sum_{\substack{h+l=j\\ h,l\ge1}}
   \left[\Div_y(v_l\otimes V_h)
         +\partial_\zeta\big(v_l(\nabla_y\phi\cdot V_{h+1})\big)\right].
 \end{aligned}
\end{equation}
Here $\Div_y$ contracts the second index, $v\otimes V=vV$
for scalars and missing coefficients vanish.
The last sum contains $W_j'$ only under $\partial_\zeta$,
so its average uses only lower degrees.

\subsubsection{The equations at each order}\label{sec:solveprofiles}
Apply \eqref{eq:fluxprofile} to $\rho$ and $DX\,V$ in
\eqref{eq:sampledeqs}. At order $M^{-j}$, $1\le j\le J$, we impose
\begin{equation}\label{eq:rows}
 \begin{aligned}
 &\partial_t\rho_j+\nabla_y \bar f_i\cdot V_j
   +\Div_y(\rho V)_j+\partial_\zeta\big(\rho(\nabla_y\phi\cdot V)\big)_{j+1}=0,\\[2pt]
 &(DX)^T\Big[DX\,\partial_t V_j+2DX_t\,V_j
            +a(X)\big(2\bar f_i\rho_j+(\rho^2)_j\big)\\
 &\hspace{16mm}+\Div_y(DX\,V\otimes V)_j
            +\partial_\zeta\big((DX\,V)(\nabla_y\phi\cdot V)\big)_{j+1}\Big]\\
 &\hspace{8mm}{}+\nabla_y\phi\,\partial_\zeta\pi_j+\nabla_y\pi_{j-1}
       \in\ker\PP .
 \end{aligned}
\end{equation}
We require the vector in $\ker\PP$ to be independent of $\zeta$.
Since restriction need not preserve gradients, we cancel the oscillatory
part before projection by using the identity
\[
 \nabla_y\big(M^{-j-1}\pi_j^\sharp\big)
 =M^{-j}\nabla_y\phi\,(\partial_\zeta\pi_j)^\sharp
  +M^{-j-1}(\nabla_y\pi_j)^\sharp .
\]
We set $\av{\pi_j}=\pi_0=0$. Summing from $j=1$ to $J$ leaves
$M^{-J-1}(\nabla_y\pi_J)^\sharp$ at the next order.

\smallskip\noindent\textbf{The mean equation.}
For $2\le j\le J$ we set $\av{\rho_j}(0)=-\nabla_y\bar f_i\cdot W_j(0)$.
Since $\av{V_j}=W_j'$, integration of the averaged scalar equation
and projection of the averaged momentum equation yield
\begin{equation}\label{eq:meandef}
 \begin{aligned}
 \av{\rho_j}
   &=-\nabla_y \bar f_i\cdot W_j-\int_0^t\Div_y\av{(\rho V)_j}(v)\dd v,\\
 \LL W_j
   &=-\PP\Big[(DX)^T\Big(\Div_y\av{(DX\,V\otimes V)_j}\\
   &\hspace{14mm}+a(X)\Big[\av{(\rho^2)_j}
               -2\bar f_i\int_0^t\Div_y\av{(\rho V)_j}(v)\dd v\Big]\Big)\Big].
 \end{aligned}
\end{equation}
The term $-2\bar f_i\nabla_y\bar f_i\cdot W_j$ accounts for the
zeroth-order term of $\LL$. The forcing depends only on lower
degrees and includes $\av{\rho_1^2}$ at $j=2$.
By Corollary~\ref{cor:mollified} and \eqref{eq:smallpoly}, we can
choose $W_j$ as in Lemma~\ref{lem:mean}. In particular,
$\int_0^t\av{V_j}(v)\dd v=W_j(t)-W_j(0)$ at fixed labels.

\smallskip\noindent\textbf{The oscillatory equation.}
Let $\mathcal E_{f,j}$ and $\mathcal E_{v,j}$ denote the left sides of
\eqref{eq:rows} with $s_j=\pi_j=0$ and $\rho_j=\av{\rho_j}$. We define
\begin{equation}\label{eq:known}
 Z_j=\frac{|k|^2}{r^2}\partial_\zeta s_j,\qquad
 A_j=-2\bar f_i(\rho_j-\av{\rho_j}).
\end{equation}
We test the oscillatory part of the momentum equation against $\ell$
and multiply the scalar equation by $-2\bar f_i$.
Using $DX\,\ell\cdot a(X)=k_z$ and
$\partial_t(|k|^2/r^2)=2DX\,\ell\cdot DX_t\,\ell$, we obtain
\begin{equation}\label{eq:oscpair}
 \begin{aligned}
 \dot Z_j&=k_z A_j-\ell\cdot(\mathcal E_{v,j}-\av{\mathcal E_{v,j}}),\\
 \dot A_j&=\frac{r^2\,\ell\cdot\nabla_y(\bar f_i)^2}{|k|^2}Z_j
                   +2\bar f_i\mathcal E_{f,j}.
 \end{aligned}
\end{equation}
By \eqref{eq:meandef}, $\av{\mathcal E_{f,j}}=0$.
At $j=1$ the system reduces to \eqref{eq:ray}, so we take
$(Z_1,A_1)=\chi\psi_m(\zeta)(Z,A)$ with data for $(Z,A)$ as in
\eqref{eq:blaunch}. For $j>1$ we prescribe zero initial data.
Equation~\eqref{eq:known} then determines the oscillatory profiles.

\smallskip\noindent\textbf{Recovery of the pressure.}
In the momentum equation of \eqref{eq:rows} we set $\pi_j=0$ and
retain $\nabla_y\pi_{j-1}$. Let $F_j$ denote the oscillatory part
of the resulting left-hand side.
By \eqref{eq:oscpair}, $F_j$ is meridional and orthogonal to $\ell$.
It is therefore parallel to $\nabla_y\phi$, so we set
\[
 \partial_\zeta\pi_j=-\frac{\nabla_y\phi\cdot F_j}{|\nabla_y\phi|^2}.
\]
The mean-zero primitive has operator norm at most $4\pi$
in $L^\infty_\zeta$ with values in each spatial norm.
The oscillations remain supported in the original rectangle.
We divide only on $\mathcal R$, where $\bar f_i\ge\delta_0^{1000}/64$
and $|k|,|\nabla_y\phi|>0$, and extend the profiles by zero.

For $j>J$ use the full left sides of \eqref{eq:rows}, setting
missing coefficients to zero. Thus
\[
 (\mathcal E_f,\mathcal E_v)=
 \sum_{j=J+1}^{2J+2}M^{-j}(\mathcal E_{f,j},\mathcal E_{v,j})^\sharp,
\]
including $+\nabla_y\pi_J$ in $\mathcal E_{v,J+1}$.

Since $W_j'(0)=s_j(0)=0$, we have $V^\sharp(0)=X_t^a(0)=0$ and
\begin{equation}\label{eq:initialroot}
 \bar f_i+\rho^\sharp(0)=\bar f_i-\frac{\chi A(0)\psi_m(M\phi)}{2M \bar f_i}
               -\sum_{j=2}^J M^{-j} \nabla_y \bar f_i\cdot W_j(0) .
\end{equation}
By \eqref{eq:meandef}, $\av{\rho_j}$ stays supported in
$\operatorname{supp}\bar f_i$ even if $W_j$ extends beyond it.

\subsubsection{Estimates for the profiles and the residual}\label{sec:products}
At degree $j$ allow $s+12+6(J-j)$ derivatives each in space and
phase, and the factor
\begin{equation}\label{eq:cj}
 K^{\max\{0,5j/4-3/2\}}=
 \begin{cases}
  1,& j=1,\\
  K(K^{5/4})^{j-2},& j\ge2 .
 \end{cases}
\end{equation}
The exponent reflects the two product estimates below at fixed $t,\zeta$.

\begin{lemma}\label{lem:prod}
For $b\ge1$ and equivariant factors or their Cartesian derivatives,
\begin{equation}\label{eq:products}
 |uv|_{d,b;2}\le C_{d,b}\, |u|_{d+2,b;2}\,|v|_{d+2,b;2}
 \begin{cases}
 \sqrt{KH},&\text{one factor supported in a fixed annulus},\\
 K\sqrt H,&\text{in general}.
 \end{cases}
\end{equation}
\end{lemma}
\begin{proof}
On a $K^{-1}\times K^{-1}\times H^{-1}$ box, applying the
one-dimensional $H^1$ embedding in each variable yields
$\|v\|_\infty\le CK\sqrt H\,|v|_{2,1;2}$.
On the annulus, finite angular Fourier support controls the angular
supremum by the $L^2$ norm. Rescaling only $r_y,z$ then costs
$\sqrt{KH}$. In each term we estimate a factor with at most
$b-1$ extra axial derivatives in $L^\infty$ on the product support
and the other factor in $L^2$.
\end{proof}

\begin{proposition}[Estimates for the finite expansion]\leavevmode\label{prop:rows}
\interlinepenalty=10000 
Fix $1\le j\le J$, $\zeta\in\T$, $0\le l,d\le s+12+6(J-j)$.
Take $v=s_j,\rho_j-\av{\rho_j}$, their time derivatives or $\pi_j$.
The means vanish at $j=1$.
\begin{equation}\label{eq:profilebound}
 \begin{aligned}
 \sup_{0\le t\le U}\frac{d_*(t_{i+1})}{d_*(t)}
       |\partial_\zeta^l v(t,\cdot,\zeta)|_{d,\lambda_i+1;2}
      & \le\poly\frac{K^{\max\{0,5j/4-3/2\}}}{\sqrt{KH}},\\
 \sup_{[0,U]}|(W_j,W_j',W_j'',\av{\rho_j},
                       \partial_t\av{\rho_j})|_{d+2,\lambda_i+1;2}
       &\le\poly\frac{K^{5j/4-3/2}}{\sqrt{KH}},\\
 \sup_{[0,\tau_i]}|(W_j,W_j',W_j'',\av{\rho_j},
                       \partial_t\av{\rho_j})|_{d+2,1;2}
&\le\poly\frac{K^{5j/4-3/2}}{\sqrt{KH}}
           \big(N_i^{-.06\lambda_i}+e^{-c/\sqrt{\delta_i}}\big).
 \end{aligned}
\end{equation}
For the remainders in \eqref{eq:sampledeqs} we have
\begin{equation}\label{eq:samplederr}
 \begin{aligned}
 |(\mathcal E_v,\mathcal E_f)|_{s+1,0;2}^{M,M}
        &\le\poly\frac{K^{-1/4}}{M\sqrt{KH}}(K^{5/4}/M)^J,\\
 |(\mathcal E_v,\mathcal E_f)|_{s+1,0;\infty}^{M,M}
        &\le\poly\frac{K^{1/4}}M(K^{5/4}/M)^J .
 \end{aligned}
\end{equation}
\end{proposition}

\begin{proof}
At $j=1$ we apply \eqref{eq:weighted} with \eqref{eq:Fejer},
$|\chi|_{d,b;2}\le C_{d,b}/\sqrt{KH}$ and
$A(0)d_*(t_{i+1})/d_*(0)\le\poly$.
Since $\bar f_i$, $|k|$ and $|\nabla_y\phi|$ are bounded away from
zero on $\mathcal R$ by reciprocal polynomials, \eqref{eq:mollified-axial}
also holds there for $1/\bar f_i,1/|k|^2,1/|\nabla_y\phi|^2$.
Equations~\eqref{eq:known} and \eqref{eq:oscpair} and the normal
component of the momentum equation thus control all first-order
profiles. We proceed by induction on $j$.
\par\smallskip\noindent\textbf{Powers of $K$ in products.}
Denote the factor in \eqref{eq:cj} by $C_j$. Then
\[
 \frac{C_{h+l}}{C_h C_l}=
 \begin{cases}
 K & h=l=1,\\
 K^{5/4} & \min(h,l)=1<\max(h,l),\\
 K^{3/2} & h,l\ge2 .
 \end{cases}
\]
The ratio absorbs $K$ from divergence and, for two means
($h,l\ge2$), $\sqrt K$ from \eqref{eq:products}.
The magnetic force has no derivative. For the curl in $V_h$
use $K C_{h-1}\le C_h$.

In the fast flux of \eqref{eq:fluxprofile}, the term
$\ell\cdot\nabla_y s_h$ in \eqref{eq:divprofile} has the same
derivative cost. For $W_{h+1}'$, the ratio $C_{h+l}/(C_{h+1}C_l)$
equals $1$ for $l=1$ and $K^{1/4}$ otherwise. The other factor
carries $\partial_\zeta$, so the annular estimate suffices.

\smallskip\noindent\textbf{Derivative counts.}
For means at order $d+2$, divergence, \eqref{eq:products}
and curl require $d+2+1+2+1=d+6$ ordinary derivatives.
Only $\ell\partial_\zeta s_h$ requires a phase derivative.
Lemma~\ref{lem:mean} applies because for $b=\lambda_i+1$ we have
$d+2+b\le s+14+6J+b\le66\lambda_{i+1}+28<N_i$.

For oscillations at orders $(d,l)$, \eqref{eq:fluxprofile} needs
$(d+4,l+1)$ per factor for $\Div_y$ and $(d+3,l+2)$ for
$\partial_\zeta$. The new $W_j'$ needs only $(d+2,0)$.
Gradients of $\pi_{j-1},s_{j-1}$ need $(d+1,l)$.
These are available since $\max\{d+6,l+2\}\le s+12+6(J-j+1)$.

For pressure, \eqref{eq:weighted} and \eqref{eq:oscpair}
control $\partial_\zeta^l(Z_j,A_j)$ and its time derivative,
hence $\partial_\zeta^{l+1}(s_j,\dot s_j)$,
without differentiating the forcing in time.

\smallskip\noindent\textbf{Mean estimates.}
The source of $W_j$ and $\Div_y\av{(\rho V)_j}$ are bounded by
$\poly C_j/\sqrt{KH}$ at $(d+2,\lambda_i+1)$.
Through $\tau_i$ the $(d+2,1)$ bound has the extra factor
$(N_i^{-.06\lambda_i}+e^{-c/\sqrt{\delta_i}})^2$.
Mixed products average to zero. For two oscillatory factors we use
\eqref{eq:weight}, and for two means we use the induction hypothesis.
Time integration preserves these estimates. Since
$(H/N_i)^{\lambda_i}=N_i^{-.06\lambda_i}$, both estimates for the
means follow from \eqref{eq:earlysolve} and \eqref{eq:meandef}.

\smallskip\noindent\textbf{The oscillatory profiles.}
In each term we retain the weight $d_*(t)/d_*(t_{i+1})$ of one
oscillatory factor to cancel the denominator in \eqref{eq:weighted}.
We estimate the remaining weights by \eqref{eq:weight}. Taking
mean-zero primitives in $\zeta$ yields \eqref{eq:profilebound}.
Since the Fourier sums are finite, $W_j\in C_t^2$,
$s_j,\rho_j\in C_t^1$ and $\pi_j\in C_t^0$.

\smallskip\noindent\textbf{Restriction to the phase graph.}
Apply $H^1(\T)\hookrightarrow L^\infty(\T)$ before spatial integration,
\begin{equation}\label{eq:samplebound}
 \int_{\R^3}|v(y,M\phi(y))|^2\dd y
 \le C\int_{\R^3}\int_{\T}
             (|v(y,\zeta)|^2+|\partial_\zeta v(y,\zeta)|^2)
                \dd\zeta\dd y .
\end{equation}
Here $M^{-1}\nabla_y$ acts by
$M^{-1}\nabla_y+\nabla_y\phi\,\partial_\zeta$ with $K/M\le1$.
For $s+6$ derivatives, transport and pointwise estimates need
$s+6+4+2=s+12$ ordinary derivatives, one extra axial derivative
and, with \eqref{eq:samplebound}, $s+6+2+1$ phase derivatives.

At $J+1$, $K^{5/4}$ covers $\nabla_y\pi_J,V_{J+1},\partial_t V_{J+1}$.
At $2J+2$ only the slow quadratic velocity flux remains.
Thus the coefficients have size at most $\poly C_j/\sqrt{KH}$
in $L^2$ and $\poly C_j\sqrt K$ in $L^\infty$.
Since $M^{-j}C_j=M^{-1}K^{-1/4}(K^{5/4}/M)^{j-1}$ for $j\ge2$
and $K^{5/4}/M\le N_i^{-.098}$, summation proves \eqref{eq:samplederr}.
\end{proof}

\subsection{The new solution and its flow map}\label{sec:trial}
We control the phase along trajectories and the pressure
at fixed physical points.

\subsubsection{The trial flow map}\label{sec:trialmap}

\begin{lemma}\label{lem:relmap}
Let $\Psi$ be generated by $V^\sharp$ in \eqref{eq:profiles}.
On a fixed neighborhood of the wave support,
\begin{equation}\label{eq:phasecontrol}
 M\|\phi\circ \Psi-\phi\|_\infty+
        \|D_y(\phi\circ \Psi-\phi)\|_\infty\le\poly K/M.
\end{equation}
Globally $\|(\Psi-\id,\Psi_t)\|_\infty\le\poly(M^{-1}+K^{3/2}/M^2)$,
improved to $\poly/M$ on that neighborhood. Moreover
\begin{equation}\label{eq:mapbounds}
 \begin{aligned}
 \|D^j(\Psi,\Psi^{-1},\Psi_t)\|_\infty&\le\poly M^{j-1},
                      &&1\leq j\leq s+5,\\
 \|D^j(\Psi-\id,\Psi_t)\|_2&\le\poly M^{j-1}/\sqrt{KH},
                      &&0\leq j\leq s+3.
 \end{aligned}
\end{equation}
The displacement $\Psi-\id$ belongs to $C_t^2 H^{s+2}$.
\end{lemma}

\begin{proof}
On a fixed annulus, Proposition~\ref{prop:rows} and
Lemma~\ref{lem:prod} yield, in $C^{s+6}$ with respect to $(Ky,\zeta)$,
\[
 (V,\partial_t V)=M^{-1}(V_1,\partial_t V_1)+O(\poly K/M^2).
\]
Globally the means are $O(\poly K^{3/2}/M^2)$. By \eqref{eq:widths},
\begin{equation}\label{eq:meanspeed}
 K^{3/2}/M^2\le N_i^{-1.236},\qquad
 K^{5/2}/M^2\le N_i^{-.196}.
\end{equation}

For independent initial $y,\zeta$ solve
\begin{equation}\label{eq:extended}
 \frac{\dd}{\dd t}(Ky,\zeta)=
 \big(KV(t,y,\zeta),\,M\nabla_y\phi(y)\cdot V(t,y,\zeta)\big).
\end{equation}
Since $\nabla_y\phi\cdot V_1=0$, the vector field in
\eqref{eq:extended} is $O(\poly K/M)$ in $C^{s+6}$ on a larger
annulus. Differentiating the flow equation and using
$\exp(\poly K/M)\le2$, we obtain the same estimate for the scaled
displacement and its time derivative. For a lift of $\zeta$ to $\R$,
\eqref{eq:extended} implies $(\zeta-M\phi(y))'=0$. Thus
\begin{equation}\label{eq:graph}
 \begin{aligned}
 y(t)-y(0)&=O(\poly/M),\\
 \zeta(t)-\zeta(0)&=M\big(\phi(y(t))-\phi(y(0))\big)=O(\poly K/M).
 \end{aligned}
\end{equation}
These estimates include derivatives in the scaled initial data.
When $\zeta(0)=M\phi(y(0))$, we have $y(t)=\Psi(t,y(0))$.
Each derivative along this graph costs at most $\poly M$, which
proves \eqref{eq:phasecontrol} and the annular estimates.

By the global speed bound, trajectories meeting the wave stay
in the larger annulus, hence within $\poly/M$ of its support.
Elsewhere the mean velocity in $Ky$ is
$O(\poly K^{5/2}/M^2)$ in $C^{s+6}$. Thus for $1\le j\le s+5$,
$|D^j(\Psi-\id,\Psi_t)|\le\poly K^{j+3/2}/M^2\le\poly M^{j-1}$.
The cofactor formula for $(D\Psi)^{-1}$ and differentiation of
$\Psi\circ\Psi^{-1}=\id$ yield the estimates for the inverse.

For $0\le j\le s+3$, volume preservation and \eqref{eq:samplebound} imply
\[
 \|D^j\Psi_t\|_2
 \le\poly\sum_{l=0}^j M^{j-l}\|D^l V^\sharp\|_2
 \le\poly M^{j-1}/\sqrt{KH}.
\]
Integration from $\Psi(0)=\id$ yields the estimate for $\Psi-\id$.
By \eqref{eq:profilebound} and \eqref{eq:samplebound},
$\Psi_{tt}=(\partial_t V^\sharp+DV^\sharp V^\sharp)\circ\Psi
\in C_tH^{s+2}$.
\end{proof}

\smallskip\noindent\textbf{The transported scalar and the projected residual.}
For $\Gamma=\Psi,\Psi^{-1}$, $d\le s+1$ and $p=2,\infty$,
the chain rule and \eqref{eq:mapbounds} imply
\begin{equation}\label{eq:pullnorm}
 |v\circ\Gamma|_{d,0;p}^{M,M}+|(D\Gamma)^T(v\circ\Gamma)|_{d,0;p}^{M,M}\le\poly|v|_{d,0;p}^{M,M}.
\end{equation}
At order $j$, if $l$ derivatives fall on $v$, the map contributes
at most $\poly M^{j-l}$. Applying \eqref{eq:pullnorm} at both times
in \eqref{eq:rooterr} yields the estimates in \eqref{eq:samplederr}
for $f^a\circ X-\bar f_i-\rho^\sharp$. Since
$|f^a\circ X+\bar f_i+\rho^\sharp|_{s+1,0;\infty}^{M,M}\le\poly$
and $\|\PP\|_{2\to2}=1$, we deduce from \eqref{eq:resid} and
\eqref{eq:mollified-residual} that
\begin{equation}\label{eq:undilated}
 |R_{X^a}|_{s+1,0;2}^{M,M}\le
 \poly\left(N_i^{1-2\lambda_i}+\frac{K^{-1/4}}{M\sqrt{KH}}(K^{5/4}/M)^J\right).
\end{equation}

\subsubsection{The pressure and the leading terms at fixed physical points}\label{sec:pressure}
At $x=X(t,y)$ the trial label is $\Psi^{-1}(t,y)$.
Compare accelerations before projection by \eqref{eq:pi},
\begin{equation}\label{eq:trialpi}
 \begin{aligned}
 (\Pi^a-\bar\Pi)\circ X
 =-\Big[&D_y\big(X^a_{tt}\circ\Psi^{-1}-X_{tt}\big)
        +a(X)\otimes\nabla_y\big((f^a\circ X)^2-(\bar f_i)^2\big)\Big](DX)^{-1}.
 \end{aligned}
\end{equation}

\begin{lemma}\label{lem:leading}
Let $(Z,A)$ solve \eqref{eq:ray} with data \eqref{eq:blaunch}
before applying the cutoff. At $x=X(t,y)$, we have
\begin{equation}\label{eq:leading}
 \begin{aligned}
 D_x u^a-D_x\bar u
  &=\chi\psi_m'(M\phi)\,rZ\,\frac{k^\perp\otimes k}{|k|^2}
          +O(\poly N_i^{-.19}),\\
 g^a-\bar g
  &=\chi\psi_m'(M\phi)\,rA k+O(\poly N_i^{-.19}),\\
 \Pi^a-\bar\Pi
  &=\chi\psi_m'(M\phi)\left(rA k_r
         -2rZ\,\frac{k\cdot(D_{z,r}\bar u)k^\perp}{|k|^2}\right)
                       \frac{k\otimes k}{|k|^2}\\
  &\quad+O(\poly N_i^{-.19}).
 \end{aligned}
\end{equation}
\end{lemma}
\begin{proof}
On the rectangle let $b=rZk^\perp/|k|^2$. We evaluate
$D_{z,r}\bar u$ at $X(t,y)$. By \eqref{eq:Kidentity},
\eqref{eq:known} and \eqref{eq:accel},
\[
 \begin{pmatrix}
 DX\,V^\sharp\\
 (f^a\circ X)^2-(\bar f_i)^2\\
 X^a_{tt}\circ\Psi^{-1}-X_{tt}
 \end{pmatrix}
 =\frac{\chi\psi_m(M\phi)}{M}
 \begin{pmatrix} b\\-A\\ \dot b+(D_{z,r}\bar u)b\end{pmatrix}
 +\text{remainder}.
\]
Indeed, the amplitudes of $\partial_t(DX\,V^\sharp)$ and
$DX_t V^\sharp$ are $\dot b$ and $(D_{z,r}\bar u)b$, respectively.
By tangency, transport starts at degree two.
On the annulus \eqref{eq:products}, \eqref{eq:samplederr}
bound the remainder in $|\cdot|_{1,0;\infty}^{M,M}$ by
\[
 \poly\left(K/M^2+(K^{1/4}/M)(K^{5/4}/M)^J\right),
\]
including scalar transport. Slow and frame derivatives contribute
$O(\poly K/M)$. Since $\nabla_x(\phi\circ X^{-1})=k$ at $x=X(t,y)$,
phase differentiation yields the first two lines of \eqref{eq:leading}.

Here $b=Zw$ in the notation of \S\ref{sec:ray}. The identity
following \eqref{eq:YQ} reads
\[
 \big(a(X)A-\dot b-(D_{z,r}\bar u)b\big)\otimes k
 =\big(rAk_r-2k\cdot(D_{z,r}\bar u)b\big)\frac{k\otimes k}{|k|^2}.
\]
Substitution in \eqref{eq:trialpi} proves the third line of \eqref{eq:leading}.

Off the rectangle only means and the scalar transport error remain.
By \eqref{eq:meanspeed} the differentiated linear and quadratic
terms are $O(\poly K^{5/2}/M^2)$ and $O(\poly(K^{5/2}/M^2)^2)$.
The scalar stays supported in a fixed annulus by \eqref{eq:initialroot},
Lemma~\ref{lem:relmap} and \ref{h:regular}. Finally,
\[
 K^{5/2}/M^2\le N_i^{-.196},\quad K/M\le N_i^{-.358},\quad
 K^{1/4}(K^{5/4}/M)^J\le N_i^{-1.70}.\qedhere
\]
\end{proof}

Next we show one-sided estimates of the pressure before correction.

\begin{corollary}\label{cor:before}
The trial map satisfies $\sym\Pi^a\le I$. At fixed $x$,
$(g^a)^r-\bar g^r$ and $v\cdot(\Pi^a-\bar\Pi)v$ for $|v|=1$ are at most
\begin{equation}\label{eq:before}
 \poly(N_i^{-.02}+e^{-c/\sqrt{\delta_i}})
          +C(1+G_i)G_{i+1}/(m-1).
\end{equation}
\end{corollary}
\begin{proof}
Since $k\otimes k/|k|^2$ is an orthogonal projection, we apply
$\chi\psi_m'q\le\max\{q,0\}+|q|/(m-1)$ to the two coefficients in
\eqref{eq:twosigns} and use \eqref{eq:leading}. Including the factor
$2^{i+8}$ in $\poly_*$ in \eqref{eq:smallpoly} makes the first term
of \eqref{eq:before} and the mollification error each at most $2^{-i-8}$.
The same holds for the second term by $m-1\ge G_{i+1}^{16}/2$ and
\eqref{eq:geotest}. Thus $\sym\Pi^a\le(3/8+3\cdot2^{-i-8})I$.
\end{proof}

\subsubsection{Correction at finite regularity}\label{sec:correct}
In this subsection $f^0$ denotes the scalar carried by the trial flow $X$.
For $X^c=X\circ(\id+h)$, the determinant constraint determines
$(I-\PP)h$ and the momentum equation determines $\PP h$.
After dilation we need to control only derivatives of $(f^0)^2$.

\begin{proposition}\label{prop:correct}
Let $s\ge3$ be an integer. Take $X$ as in \S\ref{sec:linear}
with $X_t(0)=0$, $\det DX=1$, $X-\id\in C_t^2H^{s+2}$.
Assume \eqref{eq:curvature}, compact support of $f^0$
and $R_X\in C_tH^{s+1}$. Let $\mathfrak B\ge2$ bound
\[
 \begin{aligned}
 &DX,(DX)^{-1},DX_t,a(X),\nabla_y(f^0)^2
                         &&\text{in }C_tW^{s+3,\infty},\\
 &a                      &&\text{in }W^{s+3,\infty}.
 \end{aligned}
\]
If $C_s\mathfrak B^{21+24s}\|R_X\|_{C_tH^{s+1}}\le1$ for
$C_s$ sufficiently large, there is a bi-Lipschitz $S=\id+h$,
$h\in C_t^2H^s$, such that $X^c=X\circ S$ with \emph{unchanged
label scalar $f^0$} satisfies
\begin{equation}\label{eq:corrected}
 \begin{gathered}
 \det DS=1,\qquad R_{X^c}=0,\qquad h_t(0)=0,\quad h(U)=0,\\
 X^c_t(0)=0,\qquad X^c(U)=X(U),\\
 \sum_{j=0}^2 U^{j-2}\|\partial_t^j h\|_{C_tH^s}
        +\|\Pi^c-\Pi\|_{C_t L^\infty}
 \le C_s\mathfrak B^{12+12s}\|R_X\|_{C_tH^{s+1}} .
 \end{gathered}
\end{equation}
\end{proposition}

\smallskip\noindent\textbf{Composition and two projection estimates.}
If $\|h\|_{H^s}$ is small, then $\|Dh\|_\infty<1/2$.
The contraction mapping theorem applied to $y=x-h(y)$ provides a
global bi-Lipschitz inverse of $S$. Composition with $S^{\pm1}$ is
bounded on $H^j$, $0\le j\le s$, by change of variables and iteration of
\[
 D(v\circ S)=(Dv\circ S)DS,\qquad
 D(v\circ S^{-1})=((Dv)(DS)^{-1})\circ S^{-1}.
\]
Indeed, the Neumann series converges in the algebra $H^{s-1}$ for
the perturbation of the identity. Thus $(DS)^{\pm1}-I$ is small
in $H^{s-1}$, which acts on $H^l$, $0\le l\le s-1$, by interpolation.
Continuity for fixed $v$ follows by approximation, and
$\|S^{-1}-\id\|_{H^s}=\|h\circ S^{-1}\|_{H^s}\le C_s\|h\|_{H^s}$.

Since $(m\circ S)v=(m(v\circ S^{-1}))\circ S$,
$m\circ S$ has multiplier norm $\le C_s\|m\|_{W^{s,\infty}}$ on $H^s$.
Integrating along the segment joining $S_1=\id+h_1$ and
$S_2=\id+h_2$, we obtain
\begin{equation}\label{eq:translation}
 \begin{aligned}
 \|m\circ S_2-m\circ S_1\|_{H^s}
    &\le C_s\|Dm\|_{W^{s,\infty}}\|h_2-h_1\|_{H^s},\\
 \|R_X\circ S_2-R_X\circ S_1\|_{H^s}
    &\le C_s\|R_X\|_{H^{s+1}}\|h_2-h_1\|_{H^s}.
 \end{aligned}
\end{equation}
Splitting the Fourier integral at $|\xi|=1$ and applying
Plancherel's identity, we obtain
\begin{equation}\label{eq:divcurl}
 \begin{aligned}
 \|(I-\PP)v\|_{H^s}&\le C_s(\|v\|_2+\|\Div v\|_{H^{s-1}}),\\
 \|\PP v\|_{H^s}&\le C_s(\|v\|_2+\|\curl v\|_{H^{s-1}}).
 \end{aligned}
\end{equation}
Since $\curl((Dh)^Tv)=\sum_j\nabla v_j\times\nabla h_j$,
\begin{equation}\label{eq:curlprod}
 \|\PP[(Dh)^Tv]\|_{H^s}\le C_s\|h\|_{H^s}\|v\|_{H^s},
\end{equation}
by the algebra property of $H^{s-1}$.

\smallskip\noindent\textbf{The determinant equation.}
Integrating 
$\partial_\theta\det(I+\theta Dh)=\Div(\cof(I+\theta Dh)^T h)$
from $0$ to $1$, we see that $\det DS=1$ is equivalent to
\begin{equation}\label{eq:det}
 (I-\PP)h=-(I-\PP)\int_0^1
     \big[\cof(I+\theta Dh)-I\big]^T h\dd\theta .
\end{equation}

On the subspace of $C_t^2H^s$ defined by $h_t(0)=h(U)=0$,
let $\|h\|_*=\|h_{tt}\|_{C_tH^s}$. Integration yields
$\|\partial_t^j h\|_{C_tH^s}\le U^{2-j}\|h\|_*$ for $0\le j\le2$.
The right side of \eqref{eq:det} preserves both endpoint conditions.
By Piola's identity, the integrand and its divergence consist of
terms of degree $p=2,3$ in $h,Dh$. After two time derivatives, each
term retains a factor $U^{2p-2}$. Hence \eqref{eq:divcurl} and the
algebra property of $H^{s-1}$ imply a Lipschitz constant of at most
$C_s U^2\rho$ on $\|h\|_*\le\rho\le1$.

\begin{proof}[Proof of Proposition~\ref{prop:correct}]
Differentiating $X^c=X\circ S$ twice in time, we obtain
\begin{equation}\label{eq:Jh}
 X^c_{tt}-X_{tt}\circ S=(DX\circ S)h_{tt}
       +2(DX_t\circ S)h_t+(D^2X\circ S)[h_t,h_t].
\end{equation}
Keeping $f^0$ fixed and eliminating gradients by \eqref{eq:pull},
we find that
\begin{equation}\label{eq:RJ}
 \begin{aligned}
 R_{X^c}
 &=\PP\big[(DS)^T(R_X\circ S)\big]\\
 &\quad+\PP\Big[(DS)^T(DX\circ S)^T
     \Big\{X^c_{tt}-X_{tt}\circ S
+a(X^c)\big((f^0)^2-(f^0\circ S)^2\big)\Big\}\Big].
 \end{aligned}
\end{equation}
Denoting $S-\id$ by $h$, we use
\[
 (f^0)^2-(f^0\circ S)^2
 =-\int_0^1\big(\nabla_y(f^0)^2\circ(\id+\theta h)\big)\cdot h\dd\theta
\]
to identify the linear part of the second projection as $\LL h$.
For $S_j=\id+h_j$ with $\|h_j\|_*$ small we have
\begin{equation}\label{eq:Nh}
 \begin{aligned}
 &\quad\|R_{X\circ S_1}-R_{X\circ S_2}-\LL(h_1-h_2)\|_{C_tH^s}\\
 &\le C_s\mathfrak B^3
   \left(\|R_X\|_{C_tH^{s+1}}+
             \max_{j=1,2}\|\partial_t^2 h_j\|_{C_tH^s}\right)
             \|\partial_t^2(h_1-h_2)\|_{C_tH^s}.
 \end{aligned}
\end{equation}

We decompose $(DS)^T=I+(Dh)^T$. By \eqref{eq:translation} and
\eqref{eq:curlprod}, the first projection has Lipschitz constant
at most $C_s\|R_X\|_{C_tH^{s+1}}$.
In the second projection, the coefficient of $h,h_t,h_{tt}$ or
$[h_t,h_t]$ contains at most three translated factors, with combined
multiplier norm and Lipschitz constant at most $C_s\mathfrak B^3$.
After subtracting $\LL h$, each term contains at least two factors
that vanish at $h=0$, including differences of coefficients.
Applying \eqref{eq:curlprod} to the terms with $(Dh)^T$ avoids a
loss of derivatives and proves \eqref{eq:Nh}.

Starting with $h_0=0$, solve
\begin{equation}\label{eq:fixedpt}
 \begin{aligned}
 (I-\PP)h_{n+1}
    &=-(I-\PP)\int_0^1
     \big[\cof(I+\theta Dh_n)-I\big]^T h_n\dd\theta ,\\
 \LL h_{n+1}&=\LL h_n-R_{X\circ(\id+h_n)} .
 \end{aligned}
\end{equation}
Subtracting $\LL((I-\PP)h_{n+1})$ from the second equation
reduces it to the problem in Lemma~\ref{lem:linear} for
$\PP h_{n+1}$ with the same endpoint conditions.

Let $E=\|R_X\|_{C_tH^{s+1}}$. By \eqref{eq:inverse} with $K=H=1$,
$\rho=2\|h_1\|_*\le C_s\mathfrak B^{9+12s}E$.
Since $\|\LL h\|_{C_tH^s}\le C_s\mathfrak B^3\|h\|_*$, the determinant
estimate, \eqref{eq:Nh} and \eqref{eq:inverse} imply that the
Lipschitz constant of the iteration on $\|h\|_*\le\rho$ is at most
\[
 C_s\mathfrak B^{12+12s}(\rho+E)
 \le C_s'\mathfrak B^{21+24s}E\le\tfrac12 .
\]
Since $\|h_1\|_*=\rho/2$, this is a contraction of the closed
$\rho$-ball into itself. Its fixed point satisfies $\det DS=1$,
$R_{X^c}=0$ and the endpoint conditions. Uniqueness preserves equivariance.

Comparing the tensors at the same physical point in \eqref{eq:pi},
we obtain
\begin{equation}\label{eq:finaltensor}
 \begin{aligned}
 (\Pi^c-\Pi)\circ X^c
 &=-D_y\Big[X^c_{tt}-X_{tt}\circ S
 +a(X^c)\big((f^0)^2-(f^0\circ S)^2\big)\Big](DX^c)^{-1}\\
 &\quad+\big((f^0)^2-(f^0\circ S)^2\big)Da(X^c).
 \end{aligned}
\end{equation}
By \eqref{eq:Jh}, the integral formula for the scalar difference
and $H^s\hookrightarrow W^{1,\infty}$, the bracket has
$C_tW^{1,\infty}$ norm at most $C_s\mathfrak B^2\|h\|_*$.
Here $a(X^c)=(a\circ X)\circ S$. Since
$\|(DX^c)^{-1}\|_\infty\le2\mathfrak B$, the tensor difference is
at most $C_s\mathfrak B^3\rho$ in $C_tL^\infty$. Substituting the
estimate for $\rho$ proves \eqref{eq:corrected}.
\end{proof}

\subsubsection{Dilation and correction of the trial flow}\label{sec:dilated}
For $X^a=X\circ\Psi$ the scalar $f^0$ of Proposition~\ref{prop:correct}
is $\bar f_i+\rho^\sharp(0)$ before dilation. We dilate space and
labels by $M$ and keep time fixed. The resulting map, force
coefficient and scalar are
\[
 y\longmapsto M X^a(t,y/M),\qquad x\longmapsto a(x/M),\qquad
 y\longmapsto\sqrt M\,\big(\bar f_i+\rho^\sharp(0)\big)(y/M).
\]
Acceleration and force scale by $M$, leaving $DX^a,\Pi^a$ unchanged
at corresponding points. Since the projection has degree zero,
the residual becomes $M R_{X^a}(t,\cdot/M)$, with a further factor
$M^{3/2}$ in $L^2$ from the change of volume. Using
$K^{-1/4}/\sqrt{KH}=N_i^{-1.25}$ in \eqref{eq:undilated}, we obtain
\begin{equation}\label{eq:dilated}
 \|M R_{X^a}(t,\cdot/M)\|_{C_tH^{s+1}}
 \le\poly N_i^{-1.25}M^{3/2}(K^{5/4}/M)^J .
\end{equation}
Indeed, since $J\le2.5\lambda_i+3$, the ratio of the mollification
term to the wave term in \eqref{eq:undilated} satisfies
\[
 M N_i^{2.25-2\lambda_i}(M/K^{5/4})^J
 \le N_i^{3.652-2\lambda_i+.102J}
 \le N_i^{3.958-1.745\lambda_i}\le N_i^{-10}.
\]

\begin{lemma}\label{lem:dilated}
Proposition~\ref{prop:correct} applies after dilation with
$\mathfrak B\le\poly$. In original coordinates the correction $S$
and $X^c=X^a\circ S$ satisfy
\begin{equation}\label{eq:corrsize}
 \begin{gathered}
 R_{X^c}=0,\qquad \det DS=1,\qquad S_t(0)=0,\qquad S(U)=\id,\\
 M^{5/2}\sum_{l=0}^2 U^{l-2}
           |\partial_t^l(S-\id)|_{s,0;2}^{M,M}
           +\|\Pi^c-\Pi^a\|_{C_tL^\infty}
   \le\poly N_i^{-1.25}M^{3/2}(K^{5/4}/M)^J .
 \end{gathered}
\end{equation}
\end{lemma}
\begin{proof}
By \eqref{eq:accel} and Lemma~\ref{lem:relmap}, estimating one
factor in each product in $L^2$ yields $X^a-\id\in C_t^2H^{s+2}$.
We also have $X_t^a(0)=0$, $\det DX^a=1$ and $\sym\Pi^a\le I$.

By \eqref{eq:slowhigh} and \eqref{eq:mapbounds},
$DX^a=(DX\circ\Psi)D\Psi$, its cofactor and $a(X^a)$ have scaled
derivatives through $s+3$ bounded by $\poly$.
For $DX_t^a$ the term $(D^2X\circ\Psi)[\Psi_t]D\Psi$ uses
\[
 K|\Psi_t|_{s+3,0;\infty}^{M,M}\le\poly(K/M+K^{5/2}/M^2)\le\poly.
\]
Interpolation between $L^\infty$ and $W^{s+5,\infty}$ implies
$\Psi-\id,\Psi_t\in C_tW^{s+4,\infty}$ and hence continuity of these multipliers.

For $1\le j\le s+4$, differentiating the three terms of
\eqref{eq:initialroot} yields
\[
 \begin{aligned}
 \|D_y^j\big[(\bar f_i+\rho^\sharp(0))(y/M)\big]\|_\infty
 &\le\poly\left(\frac{K^{j-1}}{M^j}+\frac1M
        +\frac{K^{3/2}}{M^2}(K/M)^j\right)\\
 &\le\frac{\poly}{M}\left(2+K^{5/2}/M^2\right)\le\poly/M .
 \end{aligned}
\]
Every derivative of positive order of the square contains at least
one differentiated factor. Its $M^{-1}$ cancels the factor $M$ in
the dilated square, so the gradient has $W^{s+3,\infty}$ norm
at most $\poly$. Since $J\ge20$, the right side of \eqref{eq:dilated}
is largest at $M=N_i^{1.398}$, where
\[
 N_i^{-1.25}M^{3/2}(K^{5/4}/M)^J
 \le N_i^{-1.25+1.398(3/2)-.098J}\le N_i^{-1.113}.
\]
Hence \eqref{eq:smallpoly} ensures the smallness required by
Proposition~\ref{prop:correct}. Returning to the original coordinates
with $\|M(S-\id)(t,\cdot/M)\|_{H^s}\approx
M^{5/2}|S-\id|_{s,0;2}^{M,M}$ proves \eqref{eq:corrsize}.
\end{proof}

\subsubsection{Relabeling and derivative estimates}\label{sec:reset}
Making the phase radial reduces the axial scale from $M$ to $K$
for the trial fields. The correction still uses $M$.

\smallskip\noindent\textbf{Choice of the new coordinates.}
Choose the angle of $\Gamma_{i+1}$ so that on $\mathcal D_2$,
\begin{equation}\label{eq:radial}
 \begin{aligned}
 \phi\circ\Gamma_i^{-1}\circ\Gamma_{i+1}&=\kappa\sigma(r_y),\\
 |\kappa|&=\sqrt{(\partial_z X^z(t_i,y_*))^2+
                         (\partial_{r_y}X^z(t_i,y_*))^2/16}.
 \end{aligned}
\end{equation}
Indeed $Q=\Gamma_i^{-1}\circ\Gamma_{i+1}$ rotates $(z,\sigma)$
on $\mathcal D_2$. Choose the angle so its transpose sends the
coefficients of \eqref{eq:phase} to $(0,\kappa)$.
Since $X^c(0)=\Gamma_i\circ S(0)$, relabel by $S(0)^{-1}\circ Q$,
\begin{equation}\label{eq:reset}
 \begin{aligned}
 X_{i+1}(t)&=X^a(t)\circ S(t)\circ S(0)^{-1}
                         \circ\Gamma_i^{-1}\circ\Gamma_{i+1},\\
 f_{i+1}^0&=(\bar f_i+\rho^\sharp(0))\circ S(0)^{-1}
                         \circ\Gamma_i^{-1}\circ\Gamma_{i+1}.
 \end{aligned}
\end{equation}
Thus $X_{i+1}(0)=\Gamma_{i+1}$, $(X_{i+1})_t(0)=0$ and
by \eqref{eq:pull}, \eqref{eq:defR}, $R_{X_{i+1}}=0$, $\Pi_{i+1}=\Pi^c$.
The rotation cancels in
$f_{i+1}(0)=(\bar f_i+\rho^\sharp(0))\circ S(0)^{-1}\circ\Gamma_i^{-1}$,
so the correction may change $f_{i+1}(0,y_*)$.

\begin{lemma}[Derivative estimates for the trial map]\label{lem:trialorders}
For each $v$ among
\[
 \begin{gathered}
 D(X^a\circ\Gamma_i^{-1}\circ\Gamma_{i+1})-I,\qquad
 D(X_t^a\circ\Gamma_i^{-1}\circ\Gamma_{i+1}),\\
 \nabla_y\big((\bar f_i+\rho^\sharp(0))\circ\Gamma_i^{-1}\circ\Gamma_{i+1}\big)
 \end{gathered}
\]
we have, for $p=2,\infty$,
\begin{equation}\label{eq:trialaxial}
 \begin{aligned}
 \|D^j v\|_p&\le\poly M^j,\qquad 0\leq j\leq 50\lambda_{i+1},\\
 \|\partial_z^{\lambda_{i+1}+1}v\|_\infty
     &\le\poly K^{\lambda_{i+1}+1}.
 \end{aligned}
\end{equation}
\end{lemma}
\begin{proof}
The ordinary $L^\infty$ estimates follow from Lemma~\ref{lem:dilated}.
For $L^2$ we use \eqref{eq:slowhigh}, \eqref{eq:mapbounds} and
$DX^a-I=((DX-I)\circ\Psi)D\Psi+(D\Psi-I)$ at scale $M$.
After time differentiation, the term containing $D^2X$ is controlled by
$K|\Psi_t|_{50\lambda_{i+1},0;2}^{M,M}\le\poly K/(M\sqrt{KH})$.
In the gradient of \eqref{eq:initialroot}, the oscillation and the mean
contribute at most $\poly/\sqrt{KH}$ and $\poly K^2/(M^2\sqrt{KH})$,
respectively. The chart $Q$ has bounded derivatives and equals
$\id$ off $\mathcal D_3$.

For axial derivatives use \eqref{eq:extended} before restriction,
with $DX^a$ denoting the matrix
\begin{equation}\label{eq:unsampled}
 DX(t,y(t))\left[D_{y(0)}y(t)+M\partial_{\zeta(0)}y(t)
                              \otimes\nabla_y\phi(y(0))\right].
\end{equation}
By \eqref{eq:graph}, $M\partial_{\zeta(0)}y(t)=O(\poly)$ and
$D_{y(0)}y(t)-I=O(\poly K/M)$ through order $\lambda_{i+1}+1$
in $(Ky(0),\zeta(0))$, also after one time derivative.
For $DX(t,y(t))$ we use \eqref{eq:slowhigh} and
$K|\dot y|\le\poly K/M$. In \eqref{eq:initialroot}, phase differentiation
cancels $M^{-1}$ and the mean gradient is $O(\poly K^{5/2}/M^2)$.

We now substitute $y(0)=Q(y)$, $\zeta(0)=M\phi(Q(y))$ and multiply
\eqref{eq:unsampled} by $DQ$ on the right.
By Lemma~\ref{lem:relmap}, phase dependence is confined to
$\mathcal D_2$. There $\zeta(0)=M\kappa\sigma(r_y)$, so each
$\partial_z$ acts at fixed phase and costs at most a factor $K$,
also for the scalar gradient. These are ordinary derivatives in
\eqref{eq:slowhigh} and \eqref{eq:profilebound}, even when the order
increases. Outside $\mathcal D_2$ we use the estimate
$\poly K^{j+3/2}/M^2$ for the mean at order $j$.
\end{proof}

\smallskip\noindent\textbf{Derivative estimates for the correction.}
Let $F=S(t)\circ S(0)^{-1}$. Applying the composition estimates of
\S\ref{sec:correct} to
$F-\id=(S(t)-\id)\circ S(0)^{-1}+S(0)^{-1}-\id$ in dilated labels
and scaling back by \eqref{eq:corrsize}, we obtain
\begin{equation}\label{eq:Tcorr}
 \begin{aligned}
 &\quad M^{5/2}\left(|S(0)^{-1}-\id|_{s,0;2}^{M,M}
  +\sum_{l=0}^2|\partial_t^l(S(t)\circ S(0)^{-1}-\id)|_{s,0;2}^{M,M}\right)\\
 &\le\poly N_i^{-1.25}M^{3/2}(K^{5/4}/M)^J .
 \end{aligned}
\end{equation}

\begin{lemma}\label{lem:corraxial}
Pair the trial fields $v$ of Lemma~\ref{lem:trialorders} respectively
with the corrected fields $w$
\[
 DX_{i+1}-I,\qquad (DX_{i+1})_t,\qquad\nabla_y f_{i+1}^0 .
\]
For $0\le j\le50\lambda_{i+1}$,
\begin{equation}\label{eq:triplechange}
 \|D^j(w-v)\|_\infty+M^{3/2}\|D^j(w-v)\|_2
 \le\poly M^j N_i^{-1.25}M^{3/2}(K^{5/4}/M)^J .
\end{equation}
Consequently, for $p=2,\infty$,
\begin{equation}\label{eq:axialprice}
 \begin{aligned}
 M^{-50\lambda_{i+1}-1}\|D^{50\lambda_{i+1}}w\|_p
    &\le\poly/M,\\
 M^{-.92(\lambda_{i+1}+1)}\|\partial_z^{\lambda_{i+1}+1}w\|_\infty
    &\le\poly\Big[(K/M^{.92})^{\lambda_{i+1}+1}\\
    &\quad+N_i^{-1.25}M^{3/2+.08(\lambda_{i+1}+1)}(K^{5/4}/M)^J\Big].
 \end{aligned}
\end{equation}

\end{lemma}
\begin{proof}
Before composition with $Q$, the corrected gradients are
\[
 (DX^a\circ F)DF,\qquad
 \partial_t[(DX^a\circ F)DF],\qquad
 (D(S(0)^{-1}))^T\big[\nabla_y(\bar f_i+\rho^\sharp(0))\circ S(0)^{-1}\big].
\]
In dilated labels, we subtract the corresponding expressions with
$S=\id$. The shifts are controlled by \eqref{eq:translation} at
order $s-1$. The remaining terms contain derivatives of the
displacements in \eqref{eq:Tcorr}. In particular, $D^2X^a$ contributes
the factor $M$ in $M F_t(t,\cdot/M)$. By Lemma~\ref{lem:dilated},
the differences in $C_tH^{s-1}$ satisfy the estimate in \eqref{eq:Tcorr}.

Since $s-1-50\lambda_{i+1}=9$, Sobolev embedding applies.
Returning to the original scale contributes $M^j$ for $j$ derivatives
and $M^{-3/2}$ in $L^2$. Composition with $Q$ then proves
\eqref{eq:triplechange}. Combining Lemma~\ref{lem:trialorders} with
the estimate $N_i^{-1.113}$ after \eqref{eq:dilated} yields \eqref{eq:axialprice}.

Differentiating \eqref{eq:reset} twice in time uses at most two
spatial derivatives of $X^a$. Since $X^a-\id\in C_t^2H^{s+2}$,
\eqref{eq:Tcorr} implies $X_{i+1}-\id\in C_t^2H^s$ and $f_{i+1}^0\in H^s$.
\end{proof}

\begin{remark}
A $C^1$ estimate alone cannot yield \eqref{eq:trialaxial}.
The perturbation $M^{-1-\alpha}\sin(Mz)$ of $\sigma(r_y)$ is
$O(M^{-\alpha})$ in $C^1$. At $r_y=4$, Taylor expansion in
$C^{\lambda_{i+1}+1}(\T)$ with respect to the variable $Mz$ yields
\[
 M^{-.92(\lambda_{i+1}+1)}\|\partial_z^{\lambda_{i+1}+1}\sin(M^{-\alpha}\sin(Mz))\|_\infty
 =M^{.08(\lambda_{i+1}+1)-\alpha}\big(1+O(M^{-2\alpha})\big).
\]
This diverges for $0<\alpha<.08(\lambda_{i+1}+1)$.
\end{remark}

\subsubsection{Differences at fixed physical positions}\label{sec:comparison}
For trajectories we use the same physical starting point.

\begin{lemma}\label{lem:physical}
For $3\le d\le3+\lfloor .03(\lambda_i-8)\rfloor$, we have
\begin{equation}\label{eq:physical}
 \begin{aligned}
 &\quad\|(u_{i+1}-u_i,f_{i+1}-f_i,B_{i+1}-B_i)\|_{C([0,\tau_i];H^d)}\\
 &\le\poly\Bigg[N_i^{2.06-\lambda_i}K^{d-1}
      +\frac{K^{d+1}}{M^2\sqrt{KH}}
                        \big(N_i^{-.06\lambda_i}+e^{-c/\sqrt{\delta_i}}\big)\\
 &\hspace{24mm}+\frac{M^{d-1}}{\sqrt{KH}}e^{-c/\sqrt{\delta_i}}
          +N_i^{-1.25}M^{d-1}(K^{5/4}/M)^J\Bigg],
 \end{aligned}
\end{equation}
and on the whole interval $[0,U]$,
\begin{equation}\label{eq:physicalfull}
 \begin{aligned}
 &\|(u_{i+1}-u_i,f_{i+1}-f_i,B_{i+1}-B_i)\|_{H^1}
       \le\poly N_i^{-.99},\\
 &\|(u_{i+1}-u_i,f_{i+1}-f_i,B_{i+1}-B_i)\|_\infty
+\|X_{i+1}\circ\Gamma_{i+1}^{-1}-X_i\circ\Gamma_i^{-1}\|_\infty
       \le\poly N_i^{-1.236}.
 \end{aligned}
\end{equation}
\end{lemma}
\begin{proof}
We estimate the contributions of mollification, the profiles and
the correction separately.

\smallskip\noindent\textbf{Mollification.}
For $v=(\bar u-u_i,\bar f-f_i)$, interpolation using
\eqref{eq:mollification-error}, \eqref{eq:physorder} and \eqref{eq:slowhigh} yields
\[
 \|v\|_{H^d}\le\|v\|_{H^1}^{1/2}\|v\|_{H^{2d-1}}^{1/2}
 \le\poly N_i^{2.06-\lambda_i}K^{d-1},
\]
since $2d-2\le50\lambda_i$ and each physical gradient on $\bar f$
acts by $(DX)^{-T}\nabla_y$.

\smallskip\noindent\textbf{The profiles.}
For $L\ge K$, \eqref{eq:slowhigh} and volume preservation imply
$\|v\circ X^{-1}\|_{H^d}\le\poly L^d|v|_{d,0;2}^{L,L}$.
For $(DX\,V^\sharp,\rho^\sharp)$, through $\tau_i$ the scaled
norms of means ($L=K$) and oscillations ($L=M$) are bounded by
\[
 \poly\frac{K}{M^2\sqrt{KH}}\big(N_i^{-.06\lambda_i}
          +e^{-c/\sqrt{\delta_i}}\big),\qquad
 \poly\frac{e^{-c/\sqrt{\delta_i}}}{M\sqrt{KH}}
\]
by \eqref{eq:profilebound}, \eqref{eq:samplebound} and \eqref{eq:weight}.
The means start at degree two with ratio $K^{5/4}/M$.
By \eqref{eq:pullnorm} the transport error satisfies \eqref{eq:samplederr}.
We estimate its physical $H^d$ norm at $L=M$ using
$K^{-1/4}/\sqrt{KH}=N_i^{-1.25}$.

\smallskip\noindent\textbf{The correction.}
At $x=X^c(t,y)=X^a(t,S(t,y))$,
\begin{equation}\label{eq:physicalcorrection}
 \begin{aligned}
 (u_{i+1}-u^a)\circ X^c&=(DX^a\circ S)S_t,\\
 (f_{i+1}-f^a)\circ X^c&=\bar f_i+\rho^\sharp(0)
                         -(\bar f_i+\rho^\sharp(0))\circ S .
 \end{aligned}
\end{equation}
With $E=N_i^{-1.25}M^{3/2}(K^{5/4}/M)^J\le N_i^{-1.113}$,
the dilated right sides are bounded by $\poly E/M$ in $H^d$ by
\eqref{eq:translation}, \eqref{eq:corrsize} and Lemma~\ref{lem:dilated}.
To compose with $(X^c)^{-1}=S^{-1}\circ(X^a)^{-1}$, we use
\S\ref{sec:correct} and the estimates for the volume-preserving
map $(X^a)^{-1}$. Scaling back to physical coordinates, we
obtain on $[0,U]$ for $v=(u_{i+1}-u^a,f_{i+1}-f^a)$,
\[
 \|v\|_{H^d}\le\poly M^{d-5/2}E,\qquad
 M\|v\|_\infty+\|\nabla v\|_\infty\le\poly E.
\]

By \eqref{eq:initialroot},
$\Gamma_i(\operatorname{supp}(\bar f_i+\rho^\sharp(0)))$ lies within
$K^{-1}$ of $\operatorname{supp} f_i(0)$. Since $X^c=X\circ\Psi\circ S$,
\[
 |X^c(t,y)-\Gamma_i(y)|
 \le U\|\bar u\|_\infty+\|D\Gamma_i\|_\infty
   \big(\|\Psi-\id\|_\infty+\|S-\id\|_\infty\big)<\tfrac18
\]
by \eqref{eq:mollification-error}, Lemma~\ref{lem:relmap} and \eqref{eq:corrsize}.
At $t=0$ the shift is at most $\|D\Gamma_i\|_\infty\|S(0)-\id\|_\infty
\le\poly E/M<K^{-1}$. Together with mollification this enlarges the
initial support by at most $2K^{-1}$. The same argument with
$S=\id$ applies to $X^a$. Multiplication by $(-x_2,x_1,0)$ with
a fixed annular cutoff transfers the scalar estimates to $B$.

On $[0,U]$ the corresponding $H^1$ bound is
\[
 \poly\left(N_i^{4.12-2\lambda_i}+\frac{K^2}{M^2\sqrt{KH}}
       +\frac1{\sqrt{KH}}+N_i^{-1.25}(K^{5/4}/M)^J\right)
 \le\poly N_i^{-.99}.
\]
For trajectories, \eqref{eq:reset} leaves $X\circ\Psi\circ F\circ\Gamma_i^{-1}$.
By \eqref{eq:mollification-error}, Lemma~\ref{lem:relmap},
\eqref{eq:samplederr} and \eqref{eq:Tcorr}, fields and trajectories
change uniformly by at most
\[
 \poly\big(N_i^{4.12-2\lambda_i}+M^{-1}+K^{3/2}/M^2+E/M\big)
 \le\poly N_i^{-1.236}.
\]
At $y_*$ the annular estimate yields
$|X_{i+1}(t,y_*)-X(t,y_*)|\le\poly/M$.
\end{proof}

\subsubsection{The phase in the new labels}\label{sec:phasecontrol}
By \eqref{eq:reset}, $X^{-1}\circ X_{i+1}=\Psi\circ F\circ Q$.
Lemma~\ref{lem:relmap} and \eqref{eq:Tcorr} imply that the shifted
support of $\chi$ lies in $\mathcal D_2$. Near this support,
\[
 \phi\circ X^{-1}\circ X_{i+1}-\kappa\sigma
 =(\phi\circ\Psi-\phi)\circ F\circ Q
        +(\phi\circ F-\phi)\circ Q .
\]
The first term is controlled by \eqref{eq:phasecontrol} and the
uniform estimate for $D(F\circ Q)$. For the second we use
$\|D^j\phi\|_\infty\le\poly$ for $j=1,2$ and
$M\|F-\id\|_\infty+\|DF-I\|_\infty\le\poly N_i^{-1.113}$.
This proves \eqref{eq:phaseerror}.

Both charts fix $y_*$. The remaining shift of at most $\poly/M$
keeps the label where $\chi=1$. Since $\sigma(4)=0$,
\eqref{eq:Fejer2} and \eqref{eq:phaseerror} imply
\[
 \left|\psi_m'\big(M(\phi\circ X^{-1}\circ X_{i+1})(y_*)\big)-1\right|
 \le\poly(K/M+N_i^{-1.113}).
\]
By \eqref{eq:slowhigh} the shift changes the mollified gradients by
at most $\poly K/M$. The coefficients and direction vary by at most
$\poly N_i^{-.02}$ by Lemma~\ref{lem:weighted}.
Thus at $X_{i+1}(t,y_*)$ we may evaluate \eqref{eq:YQ} at $y_*$
with $\chi\psi_m'=1$ up to an error of order $\poly N_i^{-.02}$.

\subsubsection{Completion of the perturbation theorem}\label{sec:powers}\label{sec:exponents}

\begin{proof}[Proof of Theorem~\ref{thm:step}]
The nesting \eqref{eq:nesting} follows from \S\ref{sec:localization}.
By Lemma~\ref{lem:dilated} and \eqref{eq:reset}, the new flow
preserves volume, starts from rest and satisfies $R_{X_{i+1}}=0$
with the regularity in Lemma~\ref{lem:corraxial}. Since $a=x_h$ on
the magnetic support by Lemma~\ref{lem:physical}, Lemma~\ref{lem:pull}
and \eqref{eq:reduction} imply \eqref{eq:mhd}. The chart and phase
satisfy \eqref{eq:radial} and \eqref{eq:phaseerror} by
\S\S\ref{sec:reset} and~\ref{sec:phasecontrol}.

\smallskip\noindent\textbf{The leading terms and one-sided estimates.}
At fixed $x$, mollification and correction change $D_xu,g,\Pi$
by at most $\poly N_i^{4.12-2\lambda_i}$ and $\poly N_i^{-1.113}$,
respectively, by \eqref{eq:mollification-error}, \eqref{eq:corrsize}
and the estimates after \eqref{eq:physicalcorrection}.
Here we differentiate $f^2$ on the annulus and use $\Pi_{i+1}=\Pi^c$.
Combining these errors with \eqref{eq:leading} proves \eqref{eq:exactleading}.
By Corollary~\ref{cor:before} the common upper estimate for the
increments in \eqref{eq:onesided} is
\begin{equation}\label{eq:onesidedcost}
 \poly\big(N_i^{4.12-2\lambda_i}+N_i^{-.02}
                 +e^{-c/\sqrt{\delta_i}}+N_i^{-1.113}\big)
             +C(1+G_i)G_{i+1}/(m-1).
\end{equation}
As in Corollary~\ref{cor:before}, \eqref{eq:geotest}
and \eqref{eq:smallpoly} bound this by $2^{-i-4}$.

By \eqref{eq:initialroot} and \eqref{eq:reset} the initial support
enlarges by at most $K^{-1}+\poly N_i^{-1.113}/M\le2N_i^{-1.04}$.

\smallskip\noindent\textbf{Frequency exponents at fixed order.}
Let $x=\lambda_i-8$. Since $d\le3+.03x$,
$K^{d-3}\le N_i^{.0312x}$. Using $(KH)^{-1/2}=N_i^{-.99}$,
$M\ge N_i^{1.398}$ and $e^{-c/\sqrt{\delta_i}}\le N_i^{-20\lambda_i}$,
we estimate the first two terms of \eqref{eq:physical} by
\[
 \begin{aligned}
 N_i^{2.06-\lambda_i}K^{d-1}
 &=N_i^{4.14-\lambda_i}K^{d-3}\le N_i^{-3.86-.9688x},\\
 N_i^{-.99-.06\lambda_i}K^{d+1}M^{-2}
 &\le N_i^{.374-.06\lambda_i}K^{d-3}\le N_i^{-.106-.0288x}.
 \end{aligned}
\]
For the oscillation, $M\le N_i^{1.402}$ yields
$N_i^{-.99+1.402(2+.03x)-20\lambda_i}\le N_i^{-158}$.

The trial term in \eqref{eq:axialprice} is $\le N_i^{-.24616(\lambda_{i+1}+1)}$.
For $0\le l\le.08(\lambda_{i+1}+1)$, $3/2+l-J<0$.
Thus both corrections are largest at the lower endpoint of $M$,
\[
 \begin{aligned}
 N_i^{-1.25}M^{3/2+l}(K^{5/4}/M)^J
 &=N_i^{-1.25+1.30J}M^{3/2+l-J}\\
 &\le N_i^{.847-.098J+1.398l}
 \le N_i^{-1.113-.245(\lambda_{i+1}-8)+1.398l}.
 \end{aligned}
\]
Substituting $l=.08(\lambda_{i+1}+1)$ and $l=d-5/2$, respectively, we obtain
\begin{equation}\label{eq:powers}
 \begin{aligned}
 N_i^{-1.25}M^{3/2+.08(\lambda_{i+1}+1)}(K^{5/4}/M)^J
 &\le N_i^{-.10644-.13316(\lambda_{i+1}-8)},\\
 N_i^{-1.25}M^{d-1}(K^{5/4}/M)^J
 &\le N_i^{-.414-.20306(\lambda_i-8)} .
 \end{aligned}
\end{equation}

The limiting exponents come from the early mean ($-.106$)
and the axial correction ($-.10644$). By \eqref{eq:smallpoly},
the combined prefactor costs at most $N_i^{.001}$, so the left side
of \eqref{eq:jointcost} is at most $N_i^{-.105}$.
The first row of \eqref{eq:axialprice} sums to at most $\poly/M<1$,
which proves \eqref{eq:high}. In \eqref{eq:physicalfull}, the same
loss leads to exponents $-.989$ and $-1.235$, proving \eqref{eq:fulllow}.

At fixed orders we choose $\poly_*$ to dominate the combined
polynomial factors and $c$ below all decay constants. Both choices
are independent of the input solution.
\end{proof}

\begin{remark}[Truncation at degree twenty]
For $\lambda_i=\lambda_{i+1}=8$ and $M=N_i^{1.398}$, the condition
$.847-.098J+1.398l+.001\le-.10$ is equivalent to
\[
 J\ge\left\lceil\frac{.948+1.398l}{.098}\right\rceil
 =\begin{cases}
  17,& l=.5\quad\text{for the early error},\\
  20,& l=.72\quad\text{for the axial correction}.
 \end{cases}
\]
Thus the axial correction determines $J$.
\end{remark}

\section{The inductive construction}\label{sec:induct}

\subsection{Parameters and induction hypotheses}\label{sec:retain}
Fix $0<\delta_0\ll1$. Choose sizes and frequencies by
\begin{equation}\label{eq:scales}
 \begin{gathered}
 t_0=0,\qquad G_i=\delta_0^{-400(1.1)^i},
 \qquad G_{i+1}=G_i^{11/10},\\
 N_0=\big\lceil\exp((\log\delta_0)^2)\big\rceil,\qquad
 N_i^{1.398}\le N_{i+1}\le N_i^{1.402}.
 \end{gathered}
\end{equation}
We start with $\lambda_0=8$ and apply \eqref{eq:orders}.
The returns determine $t_{i+1},\delta_{i+1}$ by \eqref{eq:return}.

Besides \ref{h:regular}--\ref{h:band}, we track initial support and
positivity relative to the background $\bar f(0)$ of \S\ref{sec:seed}.
For a fixed polynomial $\poly$ in $\delta_0^{-1}$ require
\begin{equation}\label{eq:margins}
 \begin{aligned}
 &\|f_0(0)-\bar f(0)\|_\infty
   +\sum_{j<i}\|f_{j+1}(0)-f_j(0)\|_\infty
\le\frac{\poly}{N_0}+\sum_{j<i}N_j^{-1.23}
            <\frac{\delta_0^{1000}}{32},\\[2pt]
 &\sup_{x\in\operatorname{supp} f_i(0)}\dist(x,\mathcal D_8)
   \le\poly N_0^{-19.5}+2\sum_{j<i}N_j^{-1.04}<1/8 .
 \end{aligned}
\end{equation}
This neighborhood lies in $\{3.5<r<4.5,\ |z|<1/2\}$.

\begin{proposition}\label{prop:transition}
For some $\delta_0>0$ and integers $\lambda_i\to\infty$ with
$\lambda_0=8$, $\lambda_{i+1}-\lambda_i\in\{0,1\}$, there are solutions $(u_i,B_i)$ on $[0,t_i+L_i]$ satisfying
\ref{h:regular}--\ref{h:band} and \eqref{eq:margins}.
At every step Theorem~\ref{thm:step} produces the next solution $(u_{i+1},B_{i+1})$ with
\eqref{eq:nesting} and \eqref{eq:exactleading}--\eqref{eq:jointcost}.
\end{proposition}

We prove the proposition in Sections~\ref{sec:seed}--\ref{sec:schedule}.
In \S\ref{sec:limit} we use convergence through $\tau_i$ to prove
divergence of the vorticity integral.

\subsection{The background solution and the first wave}\label{sec:seed}
Use \S\ref{sec:iterative} with different widths and terminal
conditions. Bars now denote the background.

\subsubsection{The background solution}
Take the smooth axisymmetric cutoff $b$ of \S\ref{sec:iteration},
supported in $\mathcal D_8$ and equal to one near
$\overline{\mathcal D_6}$. With $c_*=\delta_0^{1000}/16$, set
\begin{equation}\label{eq:pedestal}
 \bar u(0)=0,\qquad \bar f(0)=c_* b,\qquad
 0\le\bar f(0)\le c_*,\qquad \bar f(0)=c_*\quad\text{on }\mathcal D_6.
\end{equation}

Compact support and positivity at $y_*$ imply
$\partial_z(\bar f(0)^2)\not\equiv0$, so \eqref{eq:current}
generates vorticity from rest.

\begin{lemma}\label{lem:pedestal}
For small $\delta_0$ the background exists on $[0,1/4]$
and satisfies at each required order $d$
\[
 \sup_{[0,1/4]}\big(\|\bar u\|_{H^d}+\|\bar f^2\|_{H^d}
                 +\|\nabla\bar P\|_{H^{d-1}}\big)\le C_d\delta_0^{2000}.
\]
The flow from $\id$ satisfies $X-\id=O(\delta_0^{2000})$
at low orders.
\end{lemma}
\begin{proof}
Let $\varepsilon=\delta_0^{1000}$. We apply Lemma~\ref{lem:local}
in $H^{d+1}$ for sufficiently large $d\ge4$ to the fixed data
$(0,r\bar f(0)e_\theta/\varepsilon)$. On a fixed short interval
the support stays in $3<r<5$ and $f=B^\theta/r$ is bounded in $H^{d+1}$.
The projected equations control $u_t,\nabla P$ in $H^d$, so
$\|u(t)\|_{H^d}\le C_dt$.
Hence
\[
 (\bar u,\bar f,\bar P)(t)
 =(\varepsilon u,\varepsilon f,\varepsilon^2P)(\varepsilon t)
\]
satisfies the asserted estimates for small $\varepsilon$.
The estimate for $X-\id$ follows by integrating $X_t=\bar u\circ X$.
\end{proof}

\subsubsection{The phase and amplitude of the first wave}
For the first wave use the identity chart and $c_*b$ in place of
$\bar f_i$ in the formulas of \S\S\ref{sec:wave}--\ref{sec:iterative}.
Take $K=H=1$ and a smooth axisymmetric cutoff $0\le\chi\le1$
supported in $\mathcal D_1$ and equal to one near $y_*$. Take
\begin{equation}\label{eq:seedlaunch}
 \phi=-\delta_0 z-\frac{\nu_{0,r}}4\sigma(r_y),\qquad
 A(0)=G_0/4,\qquad m=\lceil G_0^{16}\rceil,\qquad M=N_0 .
\end{equation}
We extend $\phi$ as in \eqref{eq:phase}. On $\mathcal D_2$,
$\nabla_y(c_*b)=0$ and $\nabla_y\phi\ne0$. Thus before applying the
cutoff, \eqref{eq:ray} reduces to $A=G_0/4$ and
$Z(t)=A\int_0^t k_z(v)\dd v$. For $X=\id$ we have
$k=(-\delta_0,-\nu_{0,r}r_y/4)$, so at $y_*$ we obtain
\begin{equation}\label{eq:seedrest}
 \begin{gathered}
 rAk=-G_0\nu_0,\qquad rZ=-tG_0\delta_0,\\
 rZ\,\frac{k^\perp\otimes k}{|k|^2}
       =-tG_0\delta_0\,\nu_0^\perp\otimes\nu_0 .
 \end{gathered}
\end{equation}
For the evolving background, Lemma~\ref{lem:pedestal} implies
$k-\nabla_y\phi=O(\delta_0^{2000})$ and $rZ=O(tG_0\delta_0)$.
On the enlarged support the pressure coefficient divided by $A$ is
\[
 r k_r-\frac{2rZ}{A}\frac{k\cdot(D_{z,r}\bar u)k^\perp}{|k|^2}
 =-\frac{\nu_{0,r}r_y^2}4+O(\delta_0^{2000})<0 .
\]
At $y_*$, $rAk/G_0,k/|k|$ differ from $-\nu_0$ by
$O(\delta_0^{2000})$, and $|rZ+tG_0\delta_0|\le CtG_0\delta_0^{2000}$.
Since $t\sqrt{G_0}\le3/(\delta_0\sqrt{\nu_{0,r}})$ on $[0,L_0]$,
the error in \eqref{eq:marker} including the background is at most
\begin{equation}\label{eq:seederror}
 C(1+\delta_0^{-1})\delta_0^{2000}=O(\delta_0^{1999})<\delta_0^{10}/4 .
\end{equation}
On the support, $|rZ|\le C\sqrt{G_0}$ and $r\approx1$. Thus by
\eqref{eq:YQ} the leading increments of $\nabla u$ and $\nabla(f^2)$
are at most $C\sqrt{G_0}$ and $CG_0$, respectively.

\subsubsection{The first stage solution}\label{sec:firstexact}
We apply the profile estimates before substituting \eqref{eq:widths},
with $U=L_0$, $M=N_0$, $K=H=1$, $s=410$ and $J=20$.
Here $\poly$ depends only on $\delta_0^{-1}$.
Lemma~\ref{lem:pedestal} ensures \eqref{eq:curvature}.
Since no early gain is needed, we impose $W_j(U)=0$ using
Lemma~\ref{lem:linear} without \ref{h:band}.
On the wave support $\nabla_y(c_*b)=0$, so we integrate
\eqref{eq:oscpair} first for $A_j$ and then for $Z_j$.
This proves the first two estimates in \eqref{eq:profilebound}
with nine axial derivatives and no weight.

Since $R_X=0$, \eqref{eq:samplederr} and \eqref{eq:resid} imply
\[
 \begin{aligned}
 |R_{X^a}|_{s+1,0;2}^{N_0,N_0}&\le\poly N_0^{-21},\\
 \|N_0R_{X^a}(t,\cdot/N_0)\|_{C_tH^{s+1}}
 &\le\poly N_0^{5/2}N_0^{-21}=\poly N_0^{-18.5}.
 \end{aligned}
\]
The differentiated remainders in \eqref{eq:leading} are
$O(\poly/N_0)$. Using the pressure sign, \eqref{eq:Fejer} and
Lemma~\ref{lem:pedestal}, we obtain
\[
 \sym\Pi^a\le(C\delta_0^{2000}+CG_0/(m-1)+\poly/N_0)I\le I/8 .
\]
The multiplier estimates in the proof of Lemma~\ref{lem:dilated}
apply here with $K=1$. By Proposition~\ref{prop:correct}, the scaled
correction and the tensor error are at most $\poly N_0^{-18.5}\le1/8$.
Hence $\sym\Pi^c\le I/4$. In \eqref{eq:reset} we choose $\Gamma_0$
so that $\phi\circ\Gamma_0$ is radial on $\mathcal D_2$.

At $y_*$ the label and rapid phase shifts are $O(\poly/N_0)$
as in \eqref{eq:graph} and \eqref{eq:phaseerror}.
Since $\chi=1$, $\psi_m'=1+O(\poly/N_0)$ and the first derivatives
of the coefficients are bounded by $\poly$, it follows from
\eqref{eq:seederror} that the error in \eqref{eq:marker} is at most
$C(1+\delta_0^{-1})\delta_0^{2000}+\poly/N_0\le\delta_0^{10}/2$.

In \eqref{eq:axialprice} the ratios are at most
$\poly(1+N_0^{-18.5})/N_0$ and $\poly(N_0^{-8.28}+N_0^{-17.78})$,
both below one. By \eqref{eq:profilebound} and \eqref{eq:physicalcorrection},
\begin{align*}
 \|u_0\|_{H^1}+\|f_0(0)\|_2+\|f_0(0)\|_{W^{1,\infty}}&\le\poly,\\
 \|f_0(0)-\bar f(0)\|_\infty+\|u_0-\bar u\|_\infty&\le\poly/N_0,\\
 \|S(0)-\id\|_\infty&\le\poly N_0^{-19.5}.
\end{align*}
Thus $\|u_0\|_\infty\le C\delta_0^{2000}+\poly/N_0\le1/8$.
By \eqref{eq:initialroot} the initial support lies within
$\|S(0)-\id\|_\infty$ of $\mathcal D_8$. This proves \eqref{eq:margins}.
Transport moves the support by at most $L_0/8$.
The amplitude and pressure estimates imply \eqref{eq:bounds} for
large $C_0$.
The polynomial in \ref{h:low} allows
$|\nabla_x f_0(0,y_*)|\approx G_0/\delta_0^{1000}$ by \eqref{eq:marker}.

This proves \ref{h:regular}--\ref{h:der} at stage zero.
We check \ref{h:band} for all perturbations together.

\subsection{The inductive step}\label{sec:close}
Assume \ref{h:regular}--\ref{h:band} and \eqref{eq:margins}
at stage $i$. We enlarge $\poly_*$ to cover the estimates below.
Under \eqref{eq:geotest} and \eqref{eq:smallpoly},
Theorem~\ref{thm:step} provides the equations, regularity and
\ref{h:der} at stage $i+1$.

\subsubsection{Support and low-order estimates}\label{sec:support}
The initial support enlarges by at most $2N_i^{-1.04}$.
The smoothing kernel changes sign, so we use \eqref{eq:fulllow}
to estimate each initial scalar increment by $N_i^{-1.23}$.
Thus \eqref{eq:margins} preserves half the background value
on $\mathcal D_4$. Theorem~\ref{thm:step} controls the transported support.

Summing \eqref{eq:onesided} controls the pressure.
By \eqref{eq:twosigns}, Proposition~\ref{prop:persistence}
and Lemma~\ref{lem:weighted}, we have $r|A|\,|k|+|rZ|\le CG_{i+1}$ on $[0,U]$
and $|rZ|\le C\sqrt{G_{i+1}}$ on $[t_{i+1},U]$, with absolute $C$.
It follows from \eqref{eq:exactleading} that
\begin{align*}
 \sup_{[0,U]}\frac{\|\nabla u_{i+1}\|_\infty+\|\nabla(f_{i+1}^2)\|_\infty}{G_{i+1}}
 &\le C+C_0G_i^{-1/10}+\poly N_i^{-.19},\\
 \sup_{[t_{i+1},U]}\frac{\|\nabla u_{i+1}\|_\infty}{\sqrt{G_{i+1}}}
 &\le C+C_0G_i^{-1/20}+\poly N_i^{-.19}.
\end{align*}
We choose $C_0$ larger than twice the absolute constants here and
for the first wave, and then choose $\delta_0$ sufficiently small.
This proves \eqref{eq:bounds}. Lemma~\ref{lem:forcebound} then
implies \eqref{eq:deform} without the new band estimate.

\subsubsection{The shear at the reference particle}\label{sec:checkshear}
At $X_{i+1}(t,y_*)$, \eqref{eq:phaseerror} allows us to use the
values at $y_*$ in \eqref{eq:exactleading}. On $[t_{i+1},U]$ the
old gradients $D_xu_i/\sqrt{G_{i+1}}$ and $g_i/G_{i+1}$ are
$O(G_i^{-1/20})$ and $O(G_i^{-1/10})$, respectively.
Since the two signs in the tensor product cancel,
Proposition~\ref{prop:persistence} implies that the left side of
\eqref{eq:marker} at stage $i+1$ is at most
\begin{equation}\label{eq:actualmarker}
 CG_i^{-1/20}/\delta_{i+1}^2+\poly(N_i^{-.02}+K/M+N_i^{-1.113}+N_i^{4.12-2\lambda_i})
                  \le\delta_{i+1}^{10}/2 .
\end{equation}
The first term is at most $\delta_{i+1}^{10}/4$ by
$\delta_{i+1}\ge .4\delta_i$ and \eqref{eq:geotest}.
For the other terms we include $4/(.4\delta_i)^{10}$ in $\poly_*$
and apply \eqref{eq:smallpoly}. The estimate includes the old shear,
which persists at the new return.

\subsubsection{Radial averaging in the new labels}

\begin{lemma}\label{lem:radial}
Let $\mathbf v\in L^2$ be divergence free with $|\xi_z|,|j|\le M$
in cylindrical components. For $M\ge1$, $\kappa\ne0$ and $m\ge2$,
on any fixed annulus $r_y\approx1$,
\begin{equation}\label{eq:radav}
 \|\psi_m'(M\kappa\sigma(r_y))\mathbf v_r\|_{L^2(r_y\approx1)}^2
 \le \frac{C}{m-1}\left(1+\frac1{|\kappa|}\right)\|\mathbf v\|_2^2 .
\end{equation}
The constant depends only on the annulus. For axial and angular
cutoffs $M'\ge1$, the factor $1/|\kappa|$ is replaced by $M'/(M|\kappa|)$.
\end{lemma}
\begin{proof}
Set $v=\eta\mathbf v_r$ with $\eta$ a smooth radial cutoff
equal to one on the annulus and supported in a larger one. With $r=r_y$,
\[
 \partial_r\mathbf v_r=-\mathbf v_r/r-\partial_z\mathbf v_z
                    -r^{-1}\partial_\theta\mathbf v_\theta .
\]
Thus $\|\partial_\sigma v\|_2\le CM\|\mathbf v\|_2$
by $\partial_\sigma=r^{-1}\partial_r$.
By \eqref{eq:Fejer2}, each of $(\psi_m')^2$ and its mean has integral at
most $2\pi/(m-1)$ over a period. The primitive of their difference that
vanishes at zero is therefore periodic and bounded by $2\pi/(m-1)$.
Integrating by parts in $\dd\sigma=r\dd r$, we obtain
\[
 \|\psi_m'(M\kappa\sigma)v\|_2^2
 \le\frac1{m-1}\left(\|v\|_2^2+
 \frac{4\pi}{M|\kappa|}\|v\|_2\|\partial_\sigma v\|_2\right),
\]
as required.
\end{proof}

\begin{lemma}\label{lem:bandout}
The corrected position $X_{i+1}$ satisfies \ref{h:band} at stage $i+1$.
\end{lemma}
\begin{proof}
For admissible $\mathbf v\ne0$ set $w=DX_{i+1}\mathbf v$.
In \eqref{eq:bandinput} use $D_xu_{i+1}w$ and
$\nabla_x(f_{i+1}^2)\cdot w$ at $X_{i+1}$. After weighting and
division by $\|w\|_2$, the old fields contribute at most
\[
 C(L_{i+1}\sqrt{G_i}+L_{i+1}^2G_i)
 \le C\left(G_i^{-1/20}/\delta_{i+1}
              +G_i^{-1/10}/\delta_{i+1}^2\right)
\]
since $[t_{i+1},U]\subset[t_i,t_i+L_i]$.
The error in \eqref{eq:exactleading} contributes at most $\poly N_i^{-.19}$.
Both leading terms act on $k\cdot w/|k|$ with coefficients bounded
by $CG_{i+1}|\psi_m'|$. On the shifted support, at
$X^{-1}\circ X_{i+1}$,
\[
 \frac{k}{|k|}\cdot DX_{i+1}\,\mathbf v
 =\frac{\nabla_y(\phi\circ X^{-1}\circ X_{i+1})\cdot\mathbf v}{|k|}
 =\frac{\kappa r_y\mathbf v_r}{|k|}
  +\frac{\nabla_y(\phi\circ X^{-1}\circ X_{i+1}-\kappa\sigma)\cdot\mathbf v}{|k|}.
\]
By \eqref{eq:Fejer2} and \eqref{eq:phaseerror}, replacing the slope by
$\psi_m'(M\kappa\sigma)$ and omitting the last term introduces
normalized error $O(\poly(K/M+N_i^{-1.113}))$.

For the radial term we use the estimate
\[
 |\kappa|^{-1}+\frac{|\kappa|r_y}{|k|}
          +\|(DX_{i+1})^{-1}\|_\infty\le C G_{i+1}.
\]
Indeed, $k(t_i,y_*)=e_z$ and $|\kappa|\approx|\nabla_y\phi|=|(DX)^Tk|$,
so the estimate follows from \eqref{eq:deform} at both stages.
Since the time weights are at most one, Lemma~\ref{lem:radial}
controls the radial contribution by
\begin{equation}\label{eq:bandgain}
 C G_{i+1}\cdot G_{i+1}\cdot\sqrt{G_{i+1}/(m-1)}\cdot G_{i+1}
             \le C G_{i+1}^{-9/2}.
\end{equation}
The four factors account for the amplitude, the radial coefficient,
the averaging estimate and $\|\mathbf v\|_2/\|w\|_2$, respectively.
Since $m\ge G_{i+1}^{16}$, the total contribution, including the errors,
is at most $1/16$ for sufficiently small $\delta_0$.
\end{proof}

\smallskip\noindent\textbf{The frequency estimate for the first wave.}
We repeat the argument with $M=N_0$ and the background of \S\ref{sec:seed}.
Lemma~\ref{lem:forcebound} implies $\|(DX_0)^{-1}\|_\infty\le C(1+G_0)$
independently of \ref{h:band}, and $|\kappa|^{-1}+|\kappa|r_y/|k|\le C$
by \eqref{eq:seedlaunch}. The errors in the phase and the leading terms
are $O(\poly/N_0)$. Hence Lemma~\ref{lem:pedestal} and \eqref{eq:bandgain}
control the ratio in \eqref{eq:bandinput} by
$C\delta_0^{2000}+CG_0^{-9/2}+\poly/N_0\le1/16$.

\begin{remark}
To see why the angular cutoff is necessary, take $\kappa=1$.
By \eqref{eq:Fejer2}, $\psi_m'(M\sigma(r))\ge3/4$ on $|r-4|<c/(Mm)$.
Take $\mathbf v_r$ to be a fixed smooth bump rescaled to this interval
times $\cos(j\theta)$, $j\ge1$ an integer, and a nonzero
$L^2(\R_z)$ function with $|\xi_z|\le1$. Set
\[
 \mathbf v_\theta=\frac1{j^2}\partial_\theta\partial_r(r\mathbf v_r),
 \qquad \mathbf v_z=0.
\]
This field is solenoidal since $\partial_\theta^2\mathbf v_r=-j^2\mathbf v_r$,
and $\|\mathbf v_\theta\|_2\le C(Mm/j)\|\mathbf v_r\|_2$.
For $j\gg Mm$ the left side of \eqref{eq:radav} is comparable
to $\|\mathbf v\|_2^2$.
\end{remark}

\subsection{Uniform choice of parameters}\label{sec:schedule}
Fix $C_0$ as above and add one unit to the polynomial in \ref{h:low}
for the first wave. Choose parameters uniformly over finite sequences
of admissible returns.

\subsubsection{Geometric estimates}\label{sec:geometric}
By Lemma~\ref{lem:return},
$\delta_{j+1}/\delta_j=1/2+O(\delta_j^2)\in[.4,.6]$, so
\[
 \left|\log\frac{2^i\delta_i}{\delta_0}\right|
 \le\sum_{j<i}\left|\log\frac{2\delta_{j+1}}{\delta_j}\right|
 \le C\sum_{j<i}\delta_j^2\le C\delta_0^2 .
\]
Together with \eqref{eq:scales} this yields
\begin{equation}\label{eq:growth}
 \begin{gathered}
 \delta_i=\delta_0\,2^{-i}\exp(O(\delta_0^2)),\qquad
 \log G_i=400(1.1)^i\log(1/\delta_0),\\
 (1.398)^i(\log\delta_0)^2\le\log N_i
              \le(1.402)^i\big((\log\delta_0)^2+1\big).
 \end{gathered}
\end{equation}
Since $(1.1)^i\ge1+i/10$,
\[
 G_i^{-1/20}\delta_{i+1}^{-12}
 \le C\delta_0^8(2^{12}\delta_0^2)^i=o(1)
 \quad\text{uniformly in }i,\quad\delta_0\to0.
\]
This also holds with $.4\delta_i$ in place of $\delta_{i+1}$.
Moreover $G_i^{-1/2}\le\delta_i^2$ and $L_0\le1/4$.

\subsubsection{Uniformity at fixed orders}\label{sec:uniform}
Lemma~\ref{lem:forcebound} uses \ref{h:regular} only for finiteness.
Its quantitative estimates depend on \ref{h:low} and \ref{h:der}.
The $6j+l$ derivatives in \eqref{eq:mollified-axial} fall on mollified fields.

The propagator $DX(t)(DX(v))^{-1}$ is $O(\poly)$ and the central
weight cancels in \eqref{eq:weighted}. The propagators for
$X_i^{-1}\circ X$, the independent phase and the exterior mean
are bounded by two since their exponents
\[
 \poly N_i^{4.12-2\lambda_i},\qquad
 \poly K/M,\qquad \poly K^{5/2}/M^2
\]
have powers of $N_i$ at most $-11.88,-.358,-.196$, respectively.

By Lemma~\ref{lem:dilated}, the correction requires only
$\poly N_i^{-1.25}M^{3/2}(K^{5/4}/M)^J\le1$.
Since $m-1\ge G_{i+1}^{16}/2$, the last term in \eqref{eq:before}
and \eqref{eq:bandgain} are at most $CG_{i+1}^{-14}$ and
$CG_{i+1}^{-9/2}$. By \eqref{eq:growth} both vanish uniformly as
$\delta_0\to0$.
Thus \eqref{eq:geotest} suffices for \eqref{eq:actualmarker}
and \eqref{eq:bandinput} together with \eqref{eq:smallpoly}.

\subsubsection{Increasing the differentiation order}
\label{sec:raise}
For each integer $q\ge8$, we sum $\poly_*$ over the admissible pairs
with $\lambda_{i+1}\le q$. We include $2^{i+8}$, $4/(.4\delta_i)^{10}$,
the factors needed for absorption in \eqref{eq:weighted} and those
in the estimates for $D_xg_i$, $D_x^2u_i$ and the error in
\eqref{eq:exactleading} used in \S\ref{sec:limit}.
By \eqref{eq:growth} and $10(1.1)^i\ge10+i$,
\[
 2^i\le\delta_i^{-1}\le 2^{i+1}\delta_0^{-1}
 \le\delta_0^{-(i+2)}\le G_i^{1/40},\qquad G_{i+1}=G_i^{11/10}.
\]
Thus the sum is at most $G_i^{C_q}$ for fixed data.
Let $c_q>0$ be the smallest decay constant.
For \eqref{eq:smallpoly} it suffices that
\[
 \begin{aligned}
 \frac{C_q\log G_i}{\log N_i}
 &\le\frac{400C_q}{\log(1/\delta_0)}
                   \left(\frac{1.1}{1.398}\right)^i\le .001,\\
 20q\sqrt{\delta_i}\log N_i
 &\le20q\sqrt{2\delta_0}\big(1+(\log\delta_0)^2\big)
                   \left(\frac{1.402}{\sqrt2}\right)^i\le c_q,\\
 \log N_i&\ge(1.398)^i(\log\delta_0)^2>\log(66q+28).
 \end{aligned}
\]
Since $1.1<1.398$ and $1.402<\sqrt2$, these tests hold for all
large $i$ at fixed $q$, uniformly over the returns. We choose $\delta_0$
small enough for the tests at $q=8$, $i=0$, the geometric estimates,
the sums below and the first wave. Before constructing the returns,
we choose integers $0=I_8<I_9<\cdots$ so that the tests hold
for $i\ge I_q$. Then
\[
 \lambda_0=8,\qquad\lambda_{i+1}=\max\{q:I_q\le i\}
\]
satisfies \eqref{eq:smallpoly} and tends to infinity in steps of
at most one. At $i=I_9$, the input in \eqref{eq:high} has $400$ ordinary
and nine axial derivatives. Mollification supplies the additional
derivatives required for $s=460$ and $J=23$. By \eqref{eq:jointcost},
the output has ten axial derivatives in the new labels.

\subsubsection{Summation and completion of the induction}\label{sec:sums}
For each $a\in\{.10,.98,1.04,1.23\}$,
\[
 \sum_{j\ge i}N_j^{-a}
 \le\frac{N_i^{-a}}{1-N_i^{-.398a}}\le2N_i^{-a}.
\]
By \eqref{eq:fulllow}, \eqref{eq:jointcost} and
$H^3\hookrightarrow W^{1,\infty}$, total increases in speed,
$H^1$ norms and initial $W^{1,\infty}$ scalar norm are at most
$2N_0^{-1.23}$, $2N_0^{-.98}$ and $CN_0^{-.10}$, within \ref{h:low}.
The support and scalar errors in \eqref{eq:margins} satisfy
\[
 \poly N_0^{-19.5}+4N_0^{-1.04}<\tfrac18,\qquad
 \poly/N_0+2N_0^{-1.23}<\delta_0^{1000}/32 .
\]
Indeed $N_0\ge\exp((\log\delta_0)^2)$ dominates every fixed power
of $\delta_0^{-1}$.

\begin{proof}[Proof of Proposition~\ref{prop:transition}]
Sections~\ref{sec:seed} and~\ref{sec:close} establish
\ref{h:regular}--\ref{h:band} and \eqref{eq:margins} at $i=0$.
Suppose they hold at stage $i$. By \eqref{eq:geotest} and
\eqref{eq:smallpoly}, we may apply Theorem~\ref{thm:step} to construct
the next solution on the nested interval in \eqref{eq:nesting}.
Section~\ref{sec:close} and the sums above then establish all the
hypotheses and \eqref{eq:margins} at stage $i+1$.
\end{proof}

\subsection{Proof of Theorem~\ref*{thm:main}}\label{sec:limit}
\leavevmode\par\nobreak
\begin{proof}[Initial data]
Fix the sequence of Proposition~\ref{prop:transition}.
Since $\lambda_i\to\infty$, \eqref{eq:jointcost} makes the tail of
$f_i(0)$ Cauchy in every $H^d$. By \eqref{eq:margins} the supports
lie in a common compact set off the axis. Thus
\[
 u(0)=0,\qquad f(0)=\lim_{i\to\infty}f_i(0)\in C_c^\infty(\R^3),
 \qquad B(0)=rf(0)e_\theta .
\]
In particular $f(0,y_*)\ge\delta_0^{1000}/32$ by \eqref{eq:margins}.

\subsubsection{Part (i). Smooth solution}\label{sec:convergence}
By \eqref{eq:nesting}, $t_i\to T<\infty$ with
\begin{equation}\label{eq:T}
 0<T,\qquad .66L_i\le T-t_i\le .67\sum_{j\ge i}L_j
                      \le \tfrac87(.67)L_i<L_i.
\end{equation}
Each stage extends past $T$. Since $t_i<\tau_i<t_{i+1}$,
the intervals $[0,\tau_i]$ exhaust $[0,T)$. Summing \eqref{eq:jointcost}
on these intervals, we obtain a common limit satisfying, for each
fixed $d\ge3$ and all sufficiently large $i$,
\[
 \|(u-u_i,f-f_i,B-B_i)\|_{C([0,\tau_i];H^d)}
 \le\sum_{j\ge i}N_j^{-.10}\le2N_i^{-.10}.
\]
Pass to the limit in the integral equations in the algebra $H^{d-1}$.
For $F=af^2+u\cdot\nabla u$ we obtain
\[
 u_t=-\PP_x F,\qquad \nabla P=-(I-\PP_x)F,\qquad f_t=-u\cdot\nabla f .
\]
We normalize $P$ by $P(t,0)=0$. Since $d$ is arbitrary, repeated
differentiation in time proves smoothness on $[0,T)\times\R^3$.
The symmetries persist. Since $T\|u\|_\infty\le1/16$,
\eqref{eq:margins} keeps the support in $\{3<r<5,\ |z|<1\}$,
where $a=x_h$. This proves \eqref{eq:axisym}, hence \eqref{eq:mhd}
with $B=f(-x_2,x_1,0)$.
Uniqueness and energy conservation follow from Lemma~\ref{lem:local}.

\subsubsection{Energy and the terminal data}\label{sec:trace}
By summing \eqref{eq:fulllow}, we obtain convergence in
$C([0,T];H^1\cap L^\infty)$. By transport and \eqref{eq:deform},
$\|\nabla f_i\|_\infty\le\|(DX_i)^{-1}\|_\infty
\|\nabla_y f_i^0\|_\infty\le C(1+G_i)$.
The same estimate holds for $\nabla B_i$ and $\nabla u_i$ by the
support condition and \ref{h:low}. For $0<\alpha<1$, interpolation
with \eqref{eq:fulllow} yields
\begin{equation}\label{eq:terminal}
 \|(u_{i+1}-u_i,f_{i+1}-f_i,B_{i+1}-B_i)\|_{C([0,T];C^\alpha)}
 \le C_\alpha N_i^{-1.23(1-\alpha)}(1+G_{i+1})^\alpha
\end{equation}
which is summable since $\log G_{i+1}=o(\log N_i)$ by \eqref{eq:growth}.

\subsubsection{Part (ii). The reference trajectory}\label{sec:path}
By \eqref{eq:fulllow}, the maps $X_i\circ\Gamma_i^{-1}$ converge uniformly
on $[0,T]$. The integral equation identifies the limit before $T$
with the flow of $u$. Denote the limiting position by $x_\infty=x_*(T)=(r_\infty,0,z_\infty)$.
Since $\Gamma_i(y_*)=y_*$,
\begin{equation}\label{eq:postail}
 \sup_{0\le t\le T}|x_*(t)-X_i(t,y_*)|
 \le\sum_{j\ge i}N_j^{-1.23}\le2N_i^{-1.23}.
\end{equation}

Differentiate $g_i=-2rf_i\nabla_{z,r}f_i$ on the annulus.
By \eqref{eq:physorder}, \eqref{eq:smallpoly} and $50\lambda_i\ge400$,
\[
 \|D_xg_i\|_\infty+\|D_x^2u_i\|_\infty
 \le\poly N_i^{1+1/(50\lambda_i)}\le N_i^{1.0035}.
\]
The shift in \eqref{eq:postail} changes $g_i,D_xu_i$ by at most
$2N_i^{-.2265}$. By \eqref{eq:marker},
$g_i^r(t,x_*(t))\le-3G_i/4$ on $[t_i,T]$ for large $i$.
For each fixed $(t,x)$ with $t<T$, we sum \eqref{eq:onesided}
and use $C^1$ convergence to obtain
\[
 g^r(t,x)\le g_i^r(t,x)+\sum_{j\ge i}2^{-j-4}
           =g_i^r(t,x)+2^{-i-3}.
\]
In particular,
\begin{equation}\label{eq:persist}
 g^r(t,x_*(t))\le -G_i/2,\qquad t_i\leq t<T.
\end{equation}
Transport preserves $f(t,x_*(t))=f(0,y_*)>0$. Thus by \eqref{eq:current},
\begin{equation}\label{eq:blowup}
 j^z(t,x_*(t))\ge 2f(0,y_*)+\frac{G_i}{4f(0,y_*)},\qquad t_i\leq t<T.
\end{equation}

\subsubsection{The joint limit and noncontinuation}\label{sec:circle}
The speed estimate implies $3<r_\infty<5$. Fix a large $i$.
By continuity up to $T$ and axisymmetry, $g_i^r$ tends
uniformly to $g_i^r(T,x_\infty)$ as $(t,x)$ approaches
$\{T\}\times\mathcal C_*$. Applying the preceding pointwise estimate,
as in~\cite[Section~8]{BCH}, we obtain
\[
 \limsup_{\substack{t\to T\\\dist(x,\mathcal C_*)\to0}}g^r(t,x)
 \le g_i^r(T,x_\infty)+2^{-i-3}\le-\tfrac34 G_i+2^{-i-3}.
\]
Now let $i\to\infty$. Then $g^r\to-\infty$ in the joint limit.
By transport, \eqref{eq:terminal} and symmetry,
$f\to f(T,x_\infty)=f(0,y_*)>0$.
Thus $j^z=2f-g^r/(2f)\to+\infty$, proving \eqref{eq:joint}
and excluding smooth continuation. Moreover,
\begin{equation}\label{eq:quotient}
 \lim_{h\to0}\frac{B^\theta(T,z_\infty,r_\infty+h)-
                     B^\theta(T,z_\infty,r_\infty)}{h}=+\infty
\end{equation}
in the extended sense. Indeed $\partial_r B^\theta=j^z-f\ge L$ near $(T,x_\infty)$
for any prescribed $L$. Apply the mean value theorem at $t<T$,
then take $t\to T$ at fixed small $h\ne0$ by \eqref{eq:terminal}.

\subsubsection{Part (iii). Divergence of both integrals}\label{sec:vorticity}
By \eqref{eq:blowup} and \eqref{eq:T},
\[
 \int_{t_i}^T\|\mathbf j(t)\|_\infty\dd t
 \ge \frac{G_i(T-t_i)}{4f(0,y_*)}\ge c\sqrt{G_i}/\delta_i\to\infty.
\]
To estimate the vorticity, we first apply \eqref{eq:jointcost} and
Sobolev embedding on $[0,\tau_i]$ to obtain
\[
 \|u-u_i\|_{C^1}+\|f-f_i\|_{C^1}\le CN_i^{-.10},\qquad
 \|g-g_i\|_\infty\le C(1+G_i)N_i^{-.10}=o(1).
\]
Since $(\nu_i^\perp\otimes\nu_i)_{rz}-(\nu_i^\perp\otimes\nu_i)_{zr}=1$,
we deduce from \eqref{eq:marker} and the shift estimate following
\eqref{eq:postail} that, on $[t_i,\tau_i]$,
\begin{equation}\label{eq:vorticity}
 \begin{aligned}
 \omega^\theta(t,x_*(t))&=-G_i\delta_i(t-t_i)
                  +O(\delta_i^{10}\sqrt{G_i})+o(1),\\
 g^z(t,x_*(t))&=-G_i\delta_i+O(G_i\delta_i^{10})+o(1).
 \end{aligned}
\end{equation}
Integrate the first line using $\tau_i-t_i=(\delta_iG_i)^{-1/2}$.
For $0\le\beta\le1$,
\begin{equation}\label{eq:vortint}
 \int_{t_i+\beta(\tau_i-t_i)}^{\tau_i}
      |\omega^\theta(t,x_*(t))|\dd t
   =\frac{1-\beta^2}{2}+O(\delta_i^{19/2})+o(1).
\end{equation}
Take $\beta=0$. Since the intervals are disjoint, for large $i_0$
\[
 \int_0^T\|\omega(t)\|_\infty\dd t
 \ge\sum_{i\ge i_0}\int_{t_i}^{\tau_i}|\omega^\theta(t,x_*(t))|\dd t
 \ge\sum_{i\ge i_0}\tfrac14=\infty .
\]
It completes the proof of Theorem~\ref{thm:main}.
\end{proof}

\section*{AI declaration}
The construction in the current manuscript was inspired by the first author's earlier joint work \cite{DQS} on norm inflation phenomena for the MHD system and recent work \cite{DaiIPM} on finite-time blowup for for 2D IPM equation. The first author wrote the first draft in handwritten notes. ChatGPT 6.2 and 6.3 were used to type the notes into LaTeX and check estimates. The figures in the manuscript were also generated with the assistance of ChatGPT 6.2 and 6.3.

\renewcommand{\bibliofont}{\fontsize{9.4}{10.65}\selectfont}

\end{document}